\pdfoutput=1
\documentclass[11pt,reqno,oneside]{amsart}

\usepackage[T1]{fontenc}
\usepackage{lmodern}
\usepackage{amsmath,amssymb,mathtools}
\usepackage{microtype}
\usepackage[a4paper,textwidth=486pt,textheight=744pt,centering,headsep=16pt]{geometry}
\usepackage{booktabs,array}
\usepackage{needspace}
\usepackage{xcolor}
\usepackage{tikz}
\definecolor{linkink}{HTML}{164F65}
\usepackage[unicode,bookmarksnumbered,breaklinks,colorlinks,
  linkcolor=linkink,urlcolor=linkink,citecolor=linkink]{hyperref}
\usepackage{bookmark}
\bookmarksetup{open,openlevel=2}

\theoremstyle{plain}
\newtheorem{maintheorem}{Theorem}
\renewcommand{\themaintheorem}{\Alph{maintheorem}}
\makeatletter
\newcommand{\mainbookmark}[1]{%
  \bookmark[level=3,dest=\@currentHref]{Theorem \themaintheorem. #1}}
\newcommand{\corbookmark}[1]{%
  \bookmark[level=3,dest=\@currentHref]{Corollary \thetheorem. #1}}
\makeatother
\newtheorem{theorem}{Theorem}[section]
\newtheorem{proposition}[theorem]{Proposition}
\newtheorem{lemma}[theorem]{Lemma}
\newtheorem{corollary}[theorem]{Corollary}
\theoremstyle{definition}

\theoremstyle{remark}
\newtheorem{remark}[theorem]{Remark}
\theoremstyle{plain}
\numberwithin{equation}{section}

\makeatletter
\renewcommand{\part}{\@startsection{part}{0}%
  \z@{1.5\linespacing\@plus.5\linespacing}{.6\linespacing}%
  {\normalfont\large\bfseries\centering}}
\makeatother
\AddToHook{cmd/part/before}{\Needspace{14\baselineskip}}

\newcommand{\Thm}[1]{Theorem~\ref{thm:#1}}
\newcommand{\Prop}[1]{Proposition~\ref{prop:#1}}
\newcommand{\Sec}[1]{Section~\ref{sec:#1}}
\newcommand{\Sects}[2]{Sections~\ref{sec:#1}--\ref{sec:#2}}
\newcommand{\Subsec}[1]{Section~\ref{subsec:#1}}
\AddToHook{cmd/section/before}{\Needspace{6\baselineskip}}
\AddToHook{cmd/subsection/before}{\Needspace{5\baselineskip}}
\AddToHook{env/lemma/before}{\Needspace{4\baselineskip}}
\AddToHook{env/proposition/before}{\Needspace{4\baselineskip}}
\AddToHook{env/corollary/before}{\Needspace{4\baselineskip}}
\AddToHook{env/remark/before}{\Needspace{4\baselineskip}}

\newcommand{\R}{\mathbb{R}}
\newcommand{\C}{\mathbb{C}}
\newcommand{\Z}{\mathbb{Z}}
\newcommand{\Q}{\mathbb{Q}}
\newcommand{\N}{\mathbb{N}}
\newcommand{\T}{\mathbb{T}}
\newcommand{\sphere}{S^3}
\newcommand{\dd}{\mathrm{d}}
\newcommand{\id}{\mathrm{id}}
\newcommand{\eps}{\varepsilon}
\newcommand{\interior}[1]{{#1}^{\circ}}
\DeclareMathOperator{\tr}{tr}
\DeclareMathOperator{\sgn}{sgn}
\DeclareMathOperator{\Fix}{Fix}
\DeclareMathOperator{\CZ}{CZ}
\DeclareMathOperator{\Spec}{Spec}
\DeclareMathOperator{\Ell}{Ell}
\DeclareMathOperator{\supp}{supp}
\DeclareMathOperator{\lk}{lk}
\DeclarePairedDelimiter{\floor}{\lfloor}{\rfloor}

\newcommand{\ambient}{\lambda_0}
\newcommand{\stdform}{\lambda_{\mathrm{std}}}
\newcommand{\Reeb}{R_\alpha}
\newcommand{\flow}{\varphi}
\newcommand{\liftflow}{\widehat{\varphi}}
\newcommand{\period}[1]{T_{#1}}
\newcommand{\returnmatrix}[1]{\Psi_{#1}}

\newcommand{\orbits}{\mathcal{P}}
\newcommand{\ellset}{\mathcal{E}}
\newcommand{\posset}{\mathcal{H}_{+}}
\newcommand{\negset}{\mathcal{H}_{-}}
\newcommand{\Hp}{H_{+}}
\newcommand{\Hm}{H_{-}}
\newcommand{\NE}{N_{E}}
\newcommand{\Npos}{N_{H_{+}}}
\newcommand{\Nneg}{N_{H_{-}}}
\newcommand{\Ntot}{N_{\mathrm{tot}}}
\newcommand{\poscount}{X}
\newcommand{\othercount}{Y}
\newcommand{\goodpos}{a}
\newcommand{\goodother}{b}
\newcommand{\leadcoef}{A_{\Sigma}}
\newcommand{\Dy}{\mathcal D}
\newcommand{\pageint}{\interior{S}}
\newcommand{\taumin}{\tau_-}
\newcommand{\taumax}{\tau_+}
\newcommand{\CH}{\mathrm{CH}}
\newcommand{\Jcyl}{\widetilde{J}}

\title[Closed characteristics on star-shaped hypersurfaces]{%
  Classification and optimal growth of closed\\
  characteristics on star-shaped hypersurfaces in \texorpdfstring{$\R^4$}{R4}}
\author{Xijun Hu}
\address{School of Mathematics, Shandong University, Jinan 250100, P. R. China; State Key Laboratory of Cryptography and Digital Economy Security, Shandong University, Jinan 250100, P. R. China}
\email{xjhu@sdu.edu.cn}
\thanks{Xijun Hu was partially supported by the National Natural Science
Foundation of China (Grant No.~12521001) and the Taishan Scholars Climbing
Program of Shandong Province (Grant No.~TSPD20240802).}
\author{Jungang Li}
\address{School of Mathematics, Shandong University, Jinan 250100, P. R. China}
\email{Lijungang@mail.sdu.edu.cn}
\author{Li Wu}
\address{School of Mathematics, Shandong University, Jinan 250100, P. R. China}
\email{vvvli@sdu.edu.cn}
\thanks{Li Wu was partially supported by the National Natural Science
Foundation of China (Grant No.~12171281).}
\date{}
\hypersetup{
  pdftitle={Classification and optimal growth of closed characteristics on star-shaped hypersurfaces in R4},
  pdfsubject={Closed characteristics, transverse stability and orbit growth},
  pdfauthor={Xijun Hu, Jungang Li, and Li Wu},
  pdfkeywords={Reeb flow, star-shaped hypersurface, Birkhoff section, orbit growth, Alexander polynomial}
}

\begin{document}
\begin{abstract}
We classify the possible numbers of elliptic, positive hyperbolic
and negative hyperbolic simple closed characteristics on strictly
star-shaped $C^2$ hypersurfaces in $\R^4$ with all iterates
nondegenerate. Either there are exactly two simple orbits, both
irrationally elliptic, or infinitely many simple orbits are positive
hyperbolic and at least one other type occurs infinitely often.
Every admissible triple is realized on a strongly convex hypersurface.

We count simple orbits of period at most $T$ by the local fixed
point index of the first transverse return ($-1$ for positive
hyperbolic orbits and $+1$ for the other two types). If a third
simple orbit exists, both counts grow at least quadratically and
have the same upper and the same lower growth exponents.
Both admit exponential lower bounds if
the exterior of some finite link of simple orbits has positive
simplicial volume. The quadratic bounds are simultaneously sharp.
Arbitrarily close to any ellipsoid we construct smooth, centrally
symmetric, strongly convex hypersurfaces on which both counts have
the form $aT^2+o(T)$ with the same arbitrarily small $a>0$.

On convex boundaries every simple orbit bounds a global surface
of section, and every shortest orbit is an unknot of
Conley--Zehnder index three. Counts by transverse type and linking
vector, together with boundary contributions from hyperbolic
components, determine the Alexander polynomials of knots and links.
Positive minimum entropy in the monodromy class of a single orbit
yields exponential lower bounds for both period counts.
\end{abstract}
\maketitle

\setlength{\abovedisplayskip}{5pt plus 2pt minus 2pt}
\setlength{\belowdisplayskip}{5pt plus 2pt minus 2pt}
\setlength{\abovedisplayshortskip}{1pt plus 2pt}
\setlength{\belowdisplayshortskip}{3pt plus 2pt minus 1pt}
\setlength{\jot}{2pt}

\section{Introduction}\label{sec:intro}

An irrational ellipsoid in $\R^4$ carries exactly two simple closed
characteristics, both irrationally elliptic. On a smooth star-shaped
hypersurface in $\R^4$, a third simple orbit forces infinitely many
\cite{HWZ,CHHLtwo,CHHL}. Which transverse types must then occur
infinitely often, and how fast must their counts grow?

We answer these questions for strictly star-shaped $C^2$
hypersurfaces in $\R^4$ with all iterates nondegenerate. The first
transverse return has local fixed point index $-1$ on positive
hyperbolic orbits and $+1$ on elliptic and negative hyperbolic
orbits. Whenever a third simple orbit exists, the count for each
sign grows at least quadratically with the period bound
(\Thm{quadratic}), forcing infinitely many positive hyperbolic
orbits while allowing either type of index $+1$ to be absent; every
combination permitted by this restriction already occurs on a
strongly convex hypersurface (Theorems~\ref{thm:classification}
and~\ref{thm:realization}).

Our arguments use the Lefschetz formula for a return map in two
ways. On a global surface of section, uniform bounds on return
times allow us to pass from cycle lengths to periods and compare
the growth of the two counts (\Thm{exponents}). On a convex
boundary any simple orbit $K$ can be taken as the entire binding,
so that the cycle length of every other simple orbit $Q$ equals
$\lk(Q,K)$; the counts by transverse type at each linking level,
together with the boundary corrections, then determine the Alexander
polynomial of $K$, and positive minimum entropy in its monodromy
class yields exponential lower bounds for both period counts
(\Thm{linking} and Corollary~\ref{cor:alex}).

Both quadratic lower bounds are sharp near any ellipsoid
(\Thm{sharpness}): we construct smooth, centrally symmetric,
strongly convex examples on which both counts grow as $aT^2+o(T)$
with arbitrarily small $a>0$ and, once the two axes are omitted,
differ by at most two at every period cutoff. At a fixed linking
level, by contrast, the signed count can depend on the choice of
binding even for two orbits of the same transverse knot type
(Corollary~\ref{cor:torus}).

\subsection{Classification and realization}\label{subsec:classification}
Let $\Sigma$ be a hypersurface strictly star-shaped about the origin,
\[
 \Sigma=\{r(z)z:z\in\sphere\},\qquad
 r\in C^2(\sphere,(0,\infty)),\qquad \sphere\subset\C^2=\R^4 .
\]
We study the Reeb flow on $\Sigma$ defined by the restriction of
$\ambient=\frac12\sum_{j=1}^2(x_j\,\dd y_j-y_j\,\dd x_j)$,
where $z_j=x_j+i y_j$. Let $\orbits$ be the set of simple closed
Reeb orbits, counted by geometric image. For $\gamma\in\orbits$,
write $\period{\gamma}$ for its least period and
$\returnmatrix{\gamma}$ for its linearized transverse return over
that period. Unless otherwise stated, we assume that
\begin{equation}\label{eq:nd}
 \det(I-\returnmatrix{\gamma}^{\,j})\ne0
 \qquad(\gamma\in\orbits,\ j=1,2,\ldots).
\end{equation}
Let $\ellset,\posset,\negset$ denote the sets of irrationally
elliptic, positive hyperbolic and negative hyperbolic simple orbits,
respectively, and let $E,\Hp,\Hm$ be their cardinalities, with
$\infty$ denoting countable infinity. Any additional convexity or
symmetry hypotheses will be stated explicitly.

\begin{maintheorem}[Classification]\label{thm:classification}
\mainbookmark{Classification}
The possible triples $(E,\Hp,\Hm)$ are precisely
\begin{equation}\label{eq:list}
 (2,0,0),\qquad (m,\infty,\infty),\qquad
 (\infty,\infty,n),\qquad (\infty,\infty,\infty),
\end{equation}
where $m,n$ range independently over the nonnegative integers.
\end{maintheorem}

We call $\Sigma$ \emph{convex} if it bounds a convex body and
\emph{strongly convex} if its second fundamental form with respect
to the outward normal is positive definite. Even strong convexity
imposes no further restriction on \eqref{eq:list}.

\begin{maintheorem}[Strongly convex realizations]\label{thm:realization}
\mainbookmark{Strongly convex realizations}
Every triple in \eqref{eq:list} occurs on a strongly convex $C^2$
hypersurface satisfying \eqref{eq:nd}. The first, third and fourth
families admit $C^\infty$ realizations.
\end{maintheorem}

We prove necessity in \Thm{classification} in \Subsec{necessary}.
The constructions in \Sects{elliptic}{realization} give
\Thm{realization} and complete the classification in
\Subsec{sufficient}.

\subsection{Growth and comparison by index sign}\label{subsec:growth}
Let $\NE(T),\Npos(T),\Nneg(T)$ count simple orbits of the three
types with $\period{\gamma}\le T$. Grouping them by the
\emph{index sign} $\sgn\det(I-\returnmatrix{\gamma})$, we write
\begin{equation}\label{eq:groups}
 \poscount(T)=\Npos(T),\qquad \othercount(T)=\NE(T)+\Nneg(T),\qquad
 \Ntot(T)=\poscount(T)+\othercount(T).
\end{equation}
Thus $X$ counts orbits of index $-1$ and $Y$ those of index $+1$.
Only negative hyperbolic orbits change sign under iteration,
doing so on every even traversal.

\begin{maintheorem}[Quadratic lower bounds]\label{thm:quadratic}
\mainbookmark{Quadratic lower bounds}
If $\#\orbits\ge3$, there are $c_\Sigma,T_0>0$ such that
\begin{equation}\label{eq:quadratic}
 \min\{\poscount(T),\othercount(T)\}\ge c_\Sigma T^2\qquad(T\ge T_0).
\end{equation}
\end{maintheorem}

For $\#\orbits\ge3$ this forces $\Hp=\infty$ and $E+\Hm=\infty$,
giving the restrictions in \Thm{classification}. In this case,
if either $E$ or $\Hm$ is finite, the other summand in $Y$ alone
grows at least quadratically.
Both counts admit exponential lower bounds when the exterior of
some finite link of simple orbits has positive simplicial volume,
for instance if one orbit is a hyperbolic knot (\Prop{volume}).

To compare $X$ and $Y$, \Thm{exponents} allows a fixed dilation
of the cutoff. The correction $\Nneg(T/2)$ accounts for second
traversals. Summing $Y(t)-\Nneg(t/2)$ over $t=T,T/2,T/4,\ldots$
counts each negative hyperbolic orbit up to period $T$ just once.

For a count $U$, let $d_+(U)$ and $d_-(U)$ denote the limsup and
liminf, respectively, of $\log(1+U(T))/\log T$ as $T\to\infty$, and
put
\[
 \Dy U(T)=\sum_{j\ge0}U(2^{-j}T),\qquad Z=\Nneg+\Dy\NE .
\]
These locally finite sums satisfy
\[
 \Dy X(T)-\Dy X(T/2)=X(T),\qquad
 Z(T)-Z(T/2)=Y(T)-\Nneg(T/2).
\]

\begin{maintheorem}[Growth comparison]\label{thm:exponents}
\mainbookmark{Growth comparison}
Assume that $\orbits$ is infinite. Then
$d_\pm(X)=d_\pm(Y)=d_\pm(\Ntot)\ge2$, allowing infinity.

\textup{(i) Unweighted counts.}
There are constants $K\ge1$ and $C>0$ such that for every $T>0$,
\begin{align}
 \Dy X(T)&\le Z(KT),\qquad Z(T)\le\Dy X(KT),\label{eq:two-dyadic}\\
 X(T)&\le C Y(KT),\qquad Y(T)-\Nneg(T/2)\le C X(KT),\label{eq:period-window}\\
 \Ntot(T)&\le C\log(2+T)\min\{X(KT),Y(KT)\}.\label{eq:time-comparison}
\end{align}
After changing the constants, one can omit the logarithm in
\eqref{eq:time-comparison} if and only if there are $a>1$ and
$0<\theta<1$ such that
\begin{equation}\label{eq:no-log}
 \Nneg(T)\le\theta Y(aT)\qquad(T\text{ sufficiently large}).
\end{equation}
This holds in particular if $\Nneg(T)=O(T^2+\NE(bT))$ for some
$b>0$, or if $\limsup_{T\to\infty}Y(T/2)/Y(T)<1$; when $E<\infty$,
\eqref{eq:no-log} is equivalent to $\Dy X(T)=O(X(bT))$ for some
$b>0$.

\textup{(ii) Weighted counts.}
Let $w$ be a positive nonincreasing function on $(0,\infty)$ with
$0<c\le w(2t)/w(t)\le\theta<1$ for all sufficiently large $t$, and
let a subscript $w$ assign weight $w(\period{\gamma})$ to each orbit.
With $K$ as in \textup{(i)}, there is a constant $C_w>0$ such that
\begin{equation}\label{eq:weighted-comparison}
 N_{\mathrm{tot},w}(T)\le C_w\min\{X_w(KT),Y_w(KT)\}\qquad(T>0).
\end{equation}
In particular, for every $p>0$ the two series obtained by weighting
the orbits in $X$ and $Y$ by $\period{\gamma}^{-p}$ converge or
diverge together, even at a finite critical exponent.

\textup{(iii) Common growth bounds.}
If $G$ is eventually positive and nondecreasing with
\begin{equation}\label{eq:doubling}
       1<c_0\le G(2T)/G(T)\le C_0<\infty\qquad(T\text{ large}),
\end{equation}
then each of the bounds $O(G)$, $o(G)$ and $\Theta(G)$ transfers
from any one of $X,Y,\Ntot$ to the other two.
\end{maintheorem}
Here $\Theta(G)$ means that the ratio to $G$ is eventually bounded
above and away from zero. Examples include $G(T)=T^p(\log T)^\beta$
for $p>0$ and $\beta\in\R$.

To interpret \eqref{eq:two-dyadic}, form two lists of periods: in
the first, include $2^jT_\gamma$ for each $\gamma\in\posset$ and
$j\ge0$; in the second, do the same for $\gamma\in\ellset$ and add
a single copy of $T_\gamma$ for each $\gamma\in\negset$. Sorted in
nondecreasing order with multiplicities, entries in the same
position differ by a factor of at most $K$.

\subsection{Sharpness near ellipsoids}\label{subsec:sharp-intro}
How close can $X(T)$ and $Y(T)$ be at the same cutoff?
In \Thm{sharpness} we pair each nonaxial elliptic orbit with a
positive hyperbolic orbit of the same transverse knot type.
A pair contributes to the discrepancy precisely when the cutoff
includes just one of its two periods.

When $\Sigma=-\Sigma$, we call a simple orbit \emph{invariant} if
the antipodal map preserves its image and \emph{exchanged}
otherwise. Its \emph{lifting degree} $d$ is the number of traversals
of the underlying simple quotient orbit needed to close a lift, so
$d=1$ for exchanged orbits and $d=2$ for invariant ones. Let
$N_{\sigma,d}(T)$ count simple orbits of type $\sigma$ and lifting
degree $d$ with period at most $T$, counting exchanged orbits
individually unless we explicitly count pairs.

\begin{maintheorem}[Sharpness near ellipsoids]\label{thm:sharpness}
\mainbookmark{Sharpness near ellipsoids}
Fix $A,B,L_0,\delta>0$ and a locally bounded measurable function
$w\colon[0,\infty)\to[0,\infty)$. In every $C^\infty$ neighborhood
of the ellipsoid $\pi|z_1|^2/A+\pi|z_2|^2/B=1$ in radial coordinates
there is a smooth, centrally symmetric, strongly convex graph
satisfying \eqref{eq:nd} with $\Hm=0$ and the following properties.

\textup{(i) Periods and pairing.}
The two axial orbits are elliptic with periods $A$ and $B$,
respectively. If $A/B\notin\Q$, every nonaxial period exceeds
$L_0$. The nonaxial simple periods, one per antipodal class, are
algebraically independent over $\Q(A,B)$; in particular, two
distinct simple orbits have irrational period ratio unless they are
the two axes or form an exchanged pair.

The nonaxial orbits admit an antipodally equivariant pairing in
which each pair consists of an elliptic orbit $K_{\rm e}$ and a
positive hyperbolic orbit $K_+$ of the same transverse knot type and
lifting degree $d$. Writing $T_{\rm e},T_+$ for their least periods
and $\CZ$ for the Conley--Zehnder index in the global frame
\eqref{eq:frame}, we have
\[
 \CZ(K_{\rm e})-\CZ(K_+)=\sgn(T_{\rm e}-T_+).
\]

\textup{(ii) Counting pairs.}
Set $\nu=\sgn(T_+-T_{\rm e})$, so $\nu=1$ when the elliptic orbit
has the shorter period, and let $C_{d,\nu}(T)$ count pairs upstairs
of lifting degree $d$ and sign $\nu$ with both periods at most $T$.
For $d=1,2$ and $\nu=\pm1$ there are constants $A_{d,\nu}>0$ such
that, with $A_d=\sum_\nu A_{d,\nu}$,
\begin{equation}\label{eq:asymptotic}
 C_{d,\nu}(T)=A_{d,\nu}T^2+o(T),\qquad
 N_{\sigma,d}(T)=A_dT^2+o(T)\quad(\sigma\in\{E,\Hp\})
\end{equation}
as $T\to\infty$. Moreover, $A_1+A_2<\delta$ and
$4<A_{1,\nu}/A_{2,\nu}<4+\delta$ for each $\nu$, whence
$4<A_1/A_2<4+\delta$.

\textup{(iii) Discrepancy at a fixed cutoff.}
Put
\[
 D_d(T)=N_{E,d}(T)-N_{H_+,d}(T)
 -\mathbf1_{\{d=2\}}(\mathbf1_{\{T\ge A\}}+\mathbf1_{\{T\ge B\}}),
 \qquad D=D_1+D_2 .
\]
For each choice of sign,
\begin{align}
 \limsup_{T\to\infty}(\pm D_d(T))&=2/d,\qquad
 \limsup_{T\to\infty}(\pm D(T))=\sup_{T>0}|D(T)|=2,\label{eq:signed-limits}\\
 \int_0^\infty(1+w(T))&\sum_{d=1}^2|D_d(T)|\,\dd T<\delta .
 \label{eq:pair-error}
\end{align}
Restricting the nonaxial counts to any set of transverse knot types
cannot increase $|D_d(T)|$ or $|D(T)|$. For each $d$, the pairs of
lifting degree $d$ with both periods at most $T$ realize
$\Theta(T^2)$ distinct nontrivial positive torus knot types.
\end{maintheorem}

Summing \eqref{eq:asymptotic} over the two lifting degrees gives
$X(T)=\leadcoef T^2+o(T)$ and $Y(T)=\leadcoef T^2+o(T)$ with
$0<\leadcoef=A_1+A_2<\delta$. The comparison is sharper still at
individual cutoffs. By integrality and \eqref{eq:pair-error},
after removing the axes the two counts agree in each lifting
degree outside a set of $T$ of measure less than $\delta$.

\subsection{Global sections and linking numbers}\label{subsec:linking}
To count by linking number, take a simple orbit $K$ as the entire
boundary of a global section. Under the hypotheses of
\Thm{linking} this is possible for every $K$. Each other simple
orbit $Q$ meets the page $\lk(Q,K)$ times in one circuit.

Orient the radial sphere by the contact volume and each orbit by
the flow. We call $K$ the \emph{core} and $k=\lk(Q,K)$ the
\emph{level} of $Q\ne K$. Let $E_k,P_k,M_k$ count the elliptic,
positive hyperbolic and negative hyperbolic simple orbits at level
$k$, respectively, with counts at nonintegral indices understood as
zero. Write $g_K$ for the Seifert genus of $K$ and $r_K$ for its
transverse rotation in turns per circuit in the zero-linking framing.
Applying M\"obius inversion to the Lefschetz numbers on the return
page leads to the homological contribution
\begin{equation}\label{eq:homological}
 c_k(A)=\frac1k\sum_{j\mid k}\mu_{\rm M}(k/j)(1-\tr A^j)
 \qquad(k\ge1),
\end{equation}
where $\mu_{\rm M}$ is the M\"obius function and $A$ is a square
matrix. For a disk page the
homological term vanishes above level one.
Part~\textup{(iii)} refines the count in this case by recording
linking with a second orbit. Part~\textup{(iv)} treats the
antipodal quotient.

\Needspace{9\baselineskip}
\begin{maintheorem}[Linking with any simple orbit]\label{thm:linking}
\mainbookmark{Linking with any simple orbit}
Assume \eqref{eq:nd}. Suppose that $\Sigma$ is convex, or that it
is dynamically convex ($\CZ\ge3$ for every traversal in a global
frame) and either smooth or subject to the angular bound in
\Subsec{common-box}.

\textup{(i) Sections and periods.}
Every simple orbit $K$ is a fibered knot with
$\operatorname{sl}(K)=2g_K-1$ and $r_K>0$, and bounds an embedded
$C^1$ global surface of section $S$ of genus $g_K$ whose lift to the
real blow-up is transverse to the flow up to the boundary. The level
$k=\lk(Q,K)$ and period $T_Q$ satisfy
\begin{equation}\label{eq:link-period}
 k\ge1,\qquad c_K k\le T_Q\le C_K k\qquad(Q\ne K)
\end{equation}
for constants $c_K,C_K>0$ depending only on $K$ and the graph.
These bounds persist with the same constants for the continuation
of $K$ and every other simple orbit on any sufficiently $C^2$-close
graph, where every level relative to the continued core is finite
whenever \eqref{eq:nd} holds. Likewise, every nonempty finite link
of simple orbits bounds a positive global surface of section
transverse to the flow up to the blown-up boundary.

\textup{(ii) The signed count at each level.}
Let $g$ be the return map on the lifted page $S$ and put
$A_K=g_*|_{H_1(S;\Q)}$. For each integer $k\ge1$,
\begin{equation}\label{eq:link-general}
 E_k+M_k-P_k=M_{k/2}+s_k+c_k(A_K),\qquad
 s_k=\begin{cases}
 0 & K\in\ellset,\\
 \mathbf1_{\{k=2r_K\}} & K\in\negset,\\
 2\mathbf1_{\{k=r_K\}} & K\in\posset ,
 \end{cases}
\end{equation}
where $M_{k/2}$ accounts for the sign change on even traversals,
$s_k$ for stable boundary cycles and $c_k(A_K)$ for the action on
homology.

For an unknot $c_k(A_K)=\mathbf1_{\{k=1\}}$. If also $\CZ(K)=3$,
then $K$ is elliptic or negative hyperbolic and
\begin{equation}\label{eq:link-full}
 E_k+M_k-P_k=M_{k/2}+(1+\epsilon_K)\mathbf1_{\{k=1\}},
 \qquad \epsilon_K=\mathbf1_{\{K\in\negset\}}.
\end{equation}
On a convex graph every shortest orbit is an unknot of index three;
for these two conclusions alone it suffices that the first
transverse return of the chosen shortest orbit be nondegenerate
(\Prop{systole}).

\textup{(iii) Linking with an unknotted core.}
Suppose $K$ is unknotted and $\#\orbits\ge3$. Every level-one orbit
$Q$ forms a positive Hopf link with $K$. For each such $Q$, define
the closed interval
\begin{equation}\label{eq:disk-rot}
 I_{K,Q}=\overline{\operatorname{conv}}\left(
 \left\{1/r_K,r_Q,T_Q/T_K\right\}\cup
 \left\{\frac{\lk(P,Q)}{\lk(P,K)}:P\ne K,Q\right\}\right).
\end{equation}
For every reduced fraction
$m/k\in\interior{I_{K,Q}}\setminus\{1/r_K,r_Q\}$ with $k>0$, both
index signs occur, and occur equally often, among the simple orbits
$P\ne K,Q$ with $(\lk(P,K),\lk(P,Q))=(k,m)$.

Let $\mathcal R_k^\pm$ be the sets of ratios $\lk(P,Q)/k$ realized
by simple orbits $P\ne K,Q$ at level $k$ with local fixed point
index $\pm1$, respectively. For every $k\ge1$ and every subinterval
$J\subseteq I_{K,Q}$,
\begin{equation}\label{eq:common-ratios}
 \#(J\cap\mathcal R_k^+\cap\mathcal R_k^-)
 \ \ge\ |J|\phi(k)-2^{\omega(k)}-2 ,
\end{equation}
where $\phi$ is Euler's totient function and $\omega(k)$ counts
the distinct prime divisors of $k$. If $|I_{K,Q}|>0$, the common
ratios approach the whole interval in Hausdorff distance with
error $O(2^{\omega(k)}/\phi(k))$ as $k\to\infty$. If $I_{K,Q}$
is a singleton, both sets equal it at every sufficiently large
nonempty level. In particular,
\[
 \liminf_{k\to\infty}\frac{\min\{P_k,E_k+M_k\}}{\phi(k)}
       \ge |I_{K,Q}|.
\]

There is a constant $b_K>0$ such that
\begin{equation}\label{eq:level-lower}
              \min\{P_k,E_k+M_k\}\ge b_K\phi(k)
\end{equation}
for all sufficiently large even $k$, and likewise for all
sufficiently large odd $k$ unless every odd level above one is
empty. In this exceptional case $K$ is positive hyperbolic with
$r_K=2$, the unique level-one orbit $Q$ is negative hyperbolic, and
\[
 r_Q=\tfrac12,\qquad T_K=2T_Q,\qquad
 \lk(P,K)=2\lk(P,Q)\quad(P\ne K,Q).
\]
This exception occurs on smooth strongly convex graphs arbitrarily
$C^\infty$ close to $\partial\Ell(2\pi,\pi)$ (\Prop{odd-gap}), but
cannot occur if $\CZ(K)=3$. If $r_K=1/2$ and $M_1>0$, then
\eqref{eq:level-lower} holds with $b_K=1/2$ for every $k\ge3$.

\textup{(iv) The antipodal quotient.}
Suppose $\Sigma=-\Sigma$, and let $K$ be an invariant core of
arbitrary genus. One can choose $S$ so that the quotient return map
$f$ satisfies $f^2=g$.
Define the level $n$ of each other simple quotient orbit to be the
least period of its interior $f$-cycle: odd $n$ corresponds to one
invariant lift at level $k=n$, and even $n$ to two exchanged lifts
at level $k=n/2$. Writing $\bar e_n,\bar p_n,\bar h_n$ for the
elliptic, positive hyperbolic and negative hyperbolic quotient
counts at level $n$, and setting $B_K=f_*|_{H_1(S;\Q)}$, we have
\begin{equation}\label{eq:link-identity}
 \bar e_n+\bar h_n-\bar p_n=\bar h_{n/2}+\bar s_n+c_n(B_K),\qquad
 \bar s_n=\begin{cases}
 0 & K\in\ellset,\\
 2\mathbf1_{\{n=r_K\}} & K\in\posset,\ r_K\text{ odd},\\
 \mathbf1_{\{n=2r_K\}} & K\in\posset,\ r_K\text{ even}.
 \end{cases}
\end{equation}
If $K$ is unknotted and $\#\orbits\ge3$, one can choose $b_K>0$
so that \eqref{eq:level-lower} holds for all sufficiently large $k$
and
\begin{equation}\label{eq:link-count}
 \min\{\bar p_n,\bar e_n+\bar h_n\}\ge b_K\phi(n)
       \qquad(n\text{ sufficiently large})
\end{equation}
holds with the same constant.
\end{maintheorem}

The sign change on even traversals of a negative hyperbolic
orbit accounts for both $M_{k/2}$ in \eqref{eq:link-general}
and $\Nneg(T/2)$ in \Thm{exponents}. At odd levels only the
boundary and homological terms remain on the right of
\eqref{eq:link-general}. For an unknotted core of index three,
\eqref{eq:link-full} gives $P_k=E_k+M_k$ at every odd level
$k>1$. If, in addition, all orbits are hyperbolic, then
\begin{equation}\label{eq:link-half}
 M_k\ge P_k\ge\tfrac12\phi(k)\quad(k\ge3),\qquad
 M_{2^j}=2+\sum_{i=0}^j P_{2^i}\quad(j\ge0).
\end{equation}
On a centrally symmetric convex graph with $E=1$, the unique
elliptic orbit is shortest. Taking it as the core, we find that
$M_1=P_1+1$ is positive and even and that every level $2^j$
contains a negative hyperbolic pair.

\subsection{Alexander polynomials and monodromy entropy}\label{subsec:alex-intro}
The homological terms in \eqref{eq:link-general} determine the
Alexander polynomial of $K$, and any root off the unit circle gives
exponential lower bounds for both period counts. More generally,
positive minimum entropy in the monodromy class suffices, even
when all roots have modulus one.

\begin{corollary}[Alexander polynomial and monodromy entropy]\label{cor:alex}
\corbookmark{Alexander polynomial and monodromy entropy}
Under the hypotheses on $\Sigma$ in \Thm{linking}, fix a simple
orbit $K$ and normalize its Alexander polynomial by
$\Delta_K\in\Z[t]$ and $\Delta_K(0)=1$. As formal power series,
\begin{equation}\label{eq:alex}
 \prod_{k\ge1}(1-t^k)^{P_k-E_k+s_k}(1+t^k)^{M_k}
 =\frac{\det(I-tA_K)}{1-t}=\frac{\Delta_K(t)}{1-t}.
\end{equation}

Let $h(K)$ be the minimum topological entropy among homeomorphisms
of $S$ freely isotopic to the return map $g$, with no additional
marked points. If $h(K)>0$, then for some $c>0$ and with the same
$C_K$ as in \eqref{eq:link-period},
\begin{equation}\label{eq:alex-growth}
 \min\{X(T),Y(T)\}\ge \frac{c}{T}\exp\!\left(\frac{h(K)T}{C_K}\right)
 \qquad(T\text{ sufficiently large}).
\end{equation}
In particular, if the largest root modulus of $\Delta_K$ is
$R>1$, then $h(K)\ge\log R$ and both counts are at least
$cR^{T/C_K}/T$ for all sufficiently large $T$.

The polynomial $\Delta_K$ is a product of cyclotomic polynomials
(possibly empty) if and only if
\begin{equation}\label{eq:eventual}
 E_k+M_k-P_k=M_{k/2}\qquad(k\text{ sufficiently large}),
\end{equation}
in which case \eqref{eq:eventual} holds for every
$k>\max\{1,6g_K^2,\max\supp s\}$, with $\max\varnothing=0$.

If $\liminf_{T\to\infty}T^{-1}\log(1+\min\{X(T),Y(T)\})=0$,
then $h(K)=0$ for every core $K$ and \eqref{eq:eventual} holds
with a threshold that may depend on $K$. In particular, on the
graphs of \Thm{sharpness}, each fixed core satisfies $E_k=P_k$ for all
sufficiently large $k$.
\end{corollary}

For a link of two or more simple orbits, \Prop{multi} gives the
multivariable analogue of \eqref{eq:alex}.

The threshold for $E_k=P_k$ in Corollary~\ref{cor:alex}
cannot be uniform in the choice of core $K$.
In \Thm{sharpness} the two members of each pair have the same
Alexander polynomial but different boundary corrections.
Their values of $E_k-P_k$ differ by two at their mutual linking
number and agree elsewhere. For pairs of type $T(m,n)$ selected
in Corollary~\ref{cor:torus}, this linking number is $mn$ and
is unbounded as the core varies.

\subsection{Central symmetry}\label{subsec:symmetric-intro}
On a centrally symmetric convex boundary, a shortest orbit
supplies an invariant elliptic orbit and negative hyperbolic
orbits occur in exchanged pairs. Both facts restrict \eqref{eq:list}.

\begin{corollary}[Central symmetry]\label{cor:symmetric}
\corbookmark{Central symmetry}
Suppose $\Sigma=-\Sigma$ is convex. Every shortest orbit is
invariant and irrationally elliptic, and every negative hyperbolic
orbit has a distinct antipodal partner of the same period. The
possible triples $(E,\Hp,\Hm)$ are precisely
\[
 (2,0,0),\qquad(m,\infty,\infty)\ (m\ge1),\qquad
 (\infty,\infty,2j)\ (j\ge0),\qquad(\infty,\infty,\infty)
\]
for integers $m,j$, with the same regularity as in \Thm{realization}.

If $E<\infty$, write $E=a+2b$, where $a$ counts invariant elliptic
orbits and $b$ counts exchanged pairs of elliptic orbits. If
$\#\orbits=2$, then $(a,b)=(2,0)$; otherwise every integer pair
$a\ge1$, $b\ge0$ occurs. When $E<\infty$ and $\#\orbits\ge3$, the
counts of invariant positive hyperbolic orbits, exchanged positive
hyperbolic orbits and exchanged negative hyperbolic orbits each grow
at least quadratically with the period bound.

In the last family we can choose a smooth, strongly convex graph
arbitrarily $C^\infty$ close to any ellipsoid while preserving
both axial periods $A,B$. For infinitely many values of $\tau$,
the antipodal quotient carries three simple nonaxial orbits of
least period $\tau$, one of each transverse type. On the graph
itself, each of the five possible combinations of symmetry and
transverse type is realized at no fewer than $cT$ distinct least
periods in $(0,T]$ for some $c>0$ and all sufficiently large $T$.
If $A/B\notin\Q$, we may also require every nonaxial period
to exceed any prescribed bound (\Prop{three}).
\end{corollary}

\subsection{Relation to earlier results}\label{subsec:literature}
\emph{Finiteness and ellipticity.}
Hu and Long \cite[Theorem~1.1]{HL} proved that for $n\ge2$ every
compact strictly star-shaped $C^3$ hypersurface in $\R^{2n}$ with
all iterates nondegenerate carries at least two geometrically
distinct closed characteristics. They combined Viterbo's
$S^1$-equivariant homology for star-shaped Hamiltonian systems
with Long's iteration theory for the Maslov-type index.

In $\R^4$ our starting point is the two-or-infinity dichotomy
of Hofer, Wysocki and Zehnder \cite{HWZ} for smooth strictly
convex hypersurfaces. Cristofaro-Gardiner, Hryniewicz, Hutchings
and Liu \cite[Corollary~1.3]{CHHLtwo}, \cite[Theorem~1.2]{CHHL}
extended it to smooth star-shaped hypersurfaces even without
\eqref{eq:nd}. In the finite case both simple orbits are
irrationally elliptic. For earlier ellipticity results see
\cite[Theorem~1.4 and discussion]{WHL} under strict convexity
and \cite[Theorem~1.4]{LL} under central symmetry.

For symmetric problems the dual action has been used to study
elliptic orbits in \cite{DDE,Arnaud}. For smooth strictly convex
centrally symmetric bodies, Akopyan and Karasev
\cite[Corollary~2.2]{AK} proved that every action minimizer is
centrally symmetric. Lemma~\ref{lem:shortest} examines the spectrum
of the half-period map in every even dimension. Without symmetry,
Abbondandolo, Edtmair and Kang \cite[Theorem~1]{AEK} proved that
every shortest orbit on a smooth uniformly convex three-sphere
bounds a disk-like global section. To study a chosen minimizer
on a $C^2$ convex boundary, Lemma~\ref{lem:select} isolates it
assuming only that its first transverse return is nondegenerate.

\emph{Positive hyperbolicity and hyperbolic examples.}
In the infinite-orbit regime, Asaoka and Shibata
\cite[Theorem~1.1 and Corollary~1.16]{ASdisk} proved the existence
of infinitely many positive hyperbolic orbits for nondegenerate
dynamically convex Reeb flows on $\sphere$, and obtained the same
conclusion on closed connected three-manifolds when stable and
unstable manifolds meet transversely \cite[Theorem~1.1]{AS}. Without
transversality, Shibata \cite[Theorem~1.1]{ShPH} proved the
existence of at least one positive hyperbolic orbit. Shibata
\cite[Theorem~1.1]{Shibata} constructed strongly convex $C^2$
hypersurfaces in $\R^4$ with no elliptic orbits. Y.~Wang
\cite[Theorem~A(i)]{YW} constructed such examples with transverse
homoclinic orbits in every $\R^{2n}$, $n\ge2$.
For strictly star-shaped $C^2$ hypersurfaces in $\R^4$ satisfying
\eqref{eq:nd}, Theorems~\ref{thm:classification}
and~\ref{thm:realization} give the full range of the three counts.

\emph{Growth and optimality.}
For reversible Finsler metrics on $S^2$, Albach proved that the
lower growth exponent of closed geodesics is at least two, recorded
Hryniewicz's analogous conjecture for three-dimensional Reeb flows
with more than two simple orbits, and asked whether the quadratic
rate is sharp \cite[Theorem~1.1 and Conjecture~1.7]{Albach}. For a
disk-like section on the tight three-sphere, Liu and Salom\~ao
\cite[Theorem~7.1 and Corollary~7.3]{LS} obtained a quadratic lower
bound under a formal symmetry or resonance condition on the binding
together with a volume-rotation discrepancy. On smooth closed
three-manifolds, Cristofaro-Gardiner and Edtmair \cite{CE}
constructed Birkhoff sections with bounded return times and related
zero topological entropy to the topology of orbit-link exteriors
\cite[Corollary~5]{CE}. Peng \cite[Theorems~A and~B]{Peng} stated a
fibration theorem and a quadratic lower bound for the total count
beyond the two-orbit case, allowing degeneracies. We adapt the
approach of \cite{CE} to $C^1$ Reeb fields via weak limits of
positive integral currents, obtaining the point-constrained currents
in the symplectization directly from $\mathbb{CP}^2$
\cite{Gromov,Halt}, and we use the finite-marking and annular-cover
strategy of \cite[Sections~10--11]{Peng} to handle the two index
signs; our proofs are logically independent of the main theorems of
\cite{CE,Peng}. Under \eqref{eq:nd},
\Thm{quadratic} gives a quadratic lower bound for each index sign
on a $C^2$ radial three-sphere with at least three simple orbits,
and \Prop{volume} gives an explicit lower exponential rate for each
sign whenever a finite link exterior has positive simplicial volume.
\Thm{sharpness} proves optimality for star-shaped hypersurfaces.
The analogous question for reversible Finsler metrics remains open.

\emph{Prescribed boundary and linking.}
Hryniewicz and Salom\~ao \cite[Theorems~1.1--1.3]{HS} proved
right-handedness for smooth strongly convex boundaries as well as
positive linking, fiberedness and existence of global sections with
prescribed binding on smooth dynamically convex three-spheres. We
apply their one-box closing argument to approximations with a common
radius to construct sections directly for the limiting $C^1$ Reeb
field. Combining interior Lefschetz factors \cite{Spano} with
blown-up boundary indices yields the level identities. For the
growth bound \eqref{eq:alex-growth} we combine a direct satellite
decomposition (compare \cite{BHSat}) with the monodromy of fibered
strongly quasipositive knots \cite{BHS,Hayden} to compare
homological eigenvalues with monodromy entropy.

\subsection{Proof strategy and organization}\label{subsec:organization}
\emph{Part~\ref{part:growth} (\Sects{preliminaries}{growth}).}
In \Sec{sections} we embed long pieces of the symplectization in
the projective plane, where a holomorphic current of degree $d$
can pass through $d(d+3)/2$ prescribed points with an energy bound
linear in $d$. Counting intersections with projected currents yields
a circle-valued phase; modifying it near the short orbits, extending
it to the real blow-up and averaging a primitive lift in time makes
the time needed for one turn bounded above and away from zero.

In \Sec{surface} the return map settles the finite case, while in
the infinite case we mark finitely many cycles following \cite{Peng}.
For a multitwist, annular covers and Lefschetz inversion give
quadratic lower bounds for both signs, whereas a pseudo-Anosov piece
gives an exponential lower bound for the total count. To separate
the signs, \Sec{action} compares good covers of opposite
Conley--Zehnder parity via filtered transfer \cite{GH,GU}, and the
exponential bound survives the passage back to simple orbits in
\Sec{growth}, where summing the index formula over dyadic scales in
cycle length proves \Thm{exponents}.

\emph{Part~\ref{part:geometry} (\Sects{shortest}{alex}).}
In \Sec{shortest} we use the dual action to isolate a shortest
orbit with nondegenerate first return, after which smooth
approximation determines its knot type and index. For a prescribed
binding in \Sec{linking} we close arcs in a common flow box
following \cite{HS} and average a phase representing the linking
class.

To obtain \eqref{eq:alex-growth} in \Sec{alex}, we compare
$e^{h(K)}$ with the spectral radius $R$ of $A_K$ on a page of
positive genus. When $R<e^{h(K)}$, the fixed point lower bound
dominates the homological traces; when $R=e^{h(K)}>1$, induction on
the fiber genus excludes $+R$ as an eigenvalue so that the traces
themselves give lower bounds for both signs.

\emph{Part~\ref{part:realization} (\Sects{elliptic}{sharpness}).}
In \Sec{elliptic} we realize finite elliptic counts using marked
disk cycles for $m\ge1$, and in \Sec{negative} successive
splittings add elliptic and positive hyperbolic pairs while
preserving a prescribed number of negative hyperbolic orbits. The
period estimate in Lemma~\ref{lem:pendulum} then serves two
purposes: a single shear in \Sec{realization} produces triples of
simple orbits of equal period in the antipodal quotient, while for
\Thm{sharpness} we return to successive splittings in
\Sec{sharpness}, using the estimate away from the saddle and
averaging over a parameter near it to control the lattice count.
The Alexander identity then distinguishes the two members of each
pair at a single linking level.

\part{Classification and growth on star-shaped hypersurfaces}\label{part:growth}

We count simple orbits by least period, return cycles by length
and good covers by action. We first relate these counts and study
how a finite list of returns behaves under perturbation.


\section{Preliminaries and counting conventions}\label{sec:preliminaries}

\subsection{Radial identification and returns}\label{subsec:radial}
For $\stdform=\ambient|_{\sphere}$ and $F_r(z)=r(z)z$ we have
\begin{equation}\label{eq:radial}
 \alpha=F_r^*\ambient=r^2\stdform,\qquad
 \xi_z=\ker\alpha_z=\{w\in\C^2:\langle z,w\rangle=0\}.
\end{equation}
Indeed, $\ambient|_z(w)=\operatorname{Im}\langle z,w\rangle/2$
with the product linear in $w$. The radial term drops out, and
$\dd\alpha(w,iw)=r^2|w|^2$ on $\xi$. Thus $\xi$ has the global symplectic frame
\begin{equation}\label{eq:frame}
 v(z)=(-\bar z_2,\bar z_1),\qquad
 \mathfrak t_r(z)=\big(v(z)/r(z),iv(z)/r(z)\big).
\end{equation}
Action equals Reeb time since $\alpha(\Reeb)=1$.

\begin{lemma}[Flow estimates]\label{lem:flow}
On a closed three-manifold, $C^2$ convergence of contact forms
implies $C^1$ convergence of their Reeb fields and of their flows
on compact time intervals. All forms sufficiently close to a given
one share a positive lower bound $T_{\min}$ on their periods.
\end{lemma}
\begin{proof}
The identity $\iota_{R_\eta}(\eta\wedge\dd\eta)=\dd\eta$ implies
convergence of the fields, and the variational equation implies
convergence of the flows. Covering the manifold by finitely many
flow boxes in each of which one coordinate increases strictly for
all nearby fields, and shrinking the boxes while retaining a cover,
we obtain from a common speed bound a positive lower bound on the
time needed to leave each original box from its smaller subbox.
\end{proof}

By Cartan's formula the flow preserves $\eta,\dd\eta$. For
$\flow^t=\flow_\alpha^t$ and $x\in\gamma$ we represent
$\returnmatrix{\gamma}$ by $\dd(\flow^{\period{\gamma}})_x|_{\xi_x}$.

\begin{lemma}[Transverse returns]\label{lem:transverse}
If $\flow_\eta^p x=x$, $p>0$, a $C^1$ transverse disk $D$ containing
$x$ in its interior admits a unique local return branch
$F(y)=\flow_\eta^{s(y)}y$ with $s(x)=p$ and $s$ near $p$.
Both $s$ and $F$ are $C^1$, and
\begin{equation}\label{eq:branch}
 F^*(\eta|_D)=\eta|_D+\dd s,\qquad
 F^*((\dd\eta)|_D)=(\dd\eta)|_D .
\end{equation}
Projection along $R_\eta$ conjugates $\dd F_x$ to
$\dd(\flow_\eta^p)_x|_{\ker\eta_x}$.
\end{lemma}
\begin{proof}
Apply the implicit function theorem to a defining function of $D$
along the flow at $(x,p)$. In
$\dd F_y=\dd(\flow_\eta^{s(y)})_y+R_\eta(F(y))\,\dd s_y$,
the last term pairs with $\eta$ to give $\dd s_y$ and lies in
$\ker\dd\eta$. Flow invariance gives \eqref{eq:branch}.
The projection $w\mapsto w-\eta(w)R_\eta$ commutes with the
linearized flow and annihilates the last term.
\end{proof}

\subsection{Continuation at bounded periods}\label{subsec:windows}
Fix $D>0$; we impose no nondegeneracy condition on traversals of
period greater than $D$. With $\N=\{1,2,\ldots\}$ put
\[
 \mathcal L_D(\eta)=
 \{(\gamma,j):\gamma\in\orbits(\eta),\ j\in\N,\ j\period{\gamma}\le D\},
 \quad
 \Spec(\eta)=\{j\period{\gamma}:\gamma\in\orbits(\eta),\ j\in\N\}.
\]
Here $\orbits(\eta)$ consists of simple geometric orbits.
Call $\eta$ \emph{nondegenerate through $D$} if \eqref{eq:nd} holds
for all listed pairs.

\begin{lemma}[Local continuation]\label{lem:local}
Let $x\in\gamma$ have least period $P$ with
$\det(I-\returnmatrix{\gamma}^{\,j})\ne0$ for a fixed integer $j\ge1$.
On a transverse disk at $x$, every sufficiently close $C^2$ form
$\beta$ has unique return pairs near $(x,P)$ and $(x,jP)$, given
respectively by $(x_\beta,P_\beta)$ and $(x_\beta,jP_\beta)$, where
both vary continuously with $\beta$ and $P_\beta$ is least. Nearby
returns off the disk agree up to small time shifts.
\end{lemma}
\begin{proof}
At $(x,mP)$ for $m=1,j$, differentiate $\flow_\eta^t y-y$ in disk
and time coordinates. Since a vector fixed after one turn is also
fixed after $j$ turns, transverse projection shows that the map
$(w,a)\mapsto(\dd(\flow_\eta^{mP})_x-I)w+aR_\eta(x)$ is invertible,
so the implicit function theorem with continuous parameters
(Lemma~\ref{lem:flow}) produces unique continuous return pairs near
$(x,P)$ and $(x,jP)$. A shorter least period $P_\beta/k$ along
$\beta\to\eta$ would have bounded $k\ge2$ by Lemma~\ref{lem:flow},
yielding a return at $P/k$ in the limit. Uniqueness identifies the
multiple, and transversality accounts for nearby returns off the disk
up to small time shifts.
\end{proof}

\begin{proposition}[A fixed period bound]\label{prop:window}
If $\eta$ is nondegenerate through $D$, then $\mathcal L_D(\eta)$
is finite. Its simple orbits have distinct simple continuations
$\gamma_\beta$ for all sufficiently $C^2$-close forms $\beta$, and
\begin{equation}\label{eq:window}
 \mathcal L_D(\beta)=
 \{(\gamma_\beta,j):(\gamma,j)\in\mathcal L_D(\eta),\
                         jT_{\gamma_\beta}\le D\}.
\end{equation}
All continued pairs remain nondegenerate. The correspondence is
bijective if $D\notin\Spec(\eta)$ or all listed periods stay fixed.
\end{proposition}
\begin{proof}
By compactness and Lemma~\ref{lem:flow}, any sequence of returns
of period at most $D$ for $\beta_i\to\eta$ has a subsequence
converging to a return $(x,jP)$ of $\eta$, where $P$ is the least
period of $x$ and $0<jP\le D$. Along this subsequence,
Lemma~\ref{lem:local} determines both the orbit and its multiplicity
for all large $i$. Taking $\beta_i=\eta$ rules out an infinite
sequence of distinct pairs.

Continue this finite list using one transverse disk per orbit.
The parametrizations and linearized returns vary continuously, so
the orbits remain disjoint and the listed returns nondegenerate.
Any extra pair for arbitrarily close forms would give a sequence
as above, contradicting local uniqueness after a time shift to
the chosen disk.
\end{proof}

\begin{corollary}[Exhaustion by fixed lists]\label{cor:exhaustion}
Suppose $\eta_i$ is nondegenerate through $D_i\to\infty$.
If $\eta_\infty$ belongs to each continuation neighborhood of
\Prop{window} and agrees with $\eta_i$ to first order on its listed
orbits, then $\mathcal L_{D_i}(\eta_\infty)=\mathcal L_{D_i}(\eta_i)$
for all $i$, and $\eta_\infty$ satisfies \eqref{eq:nd}.
\end{corollary}
\begin{proof}
The identical first jets fix the field on the orbits, so local
uniqueness fixes the continuations with their periods. Apply
\eqref{eq:window} and exhaust all finite periods. Equal second
jets also preserve the variational equations.
\end{proof}

\subsection{Types, indices and good covers}\label{subsec:types}
Under \eqref{eq:nd} the local index of a $j$th return is
$\iota_j(\gamma)=\sgn\det(I-\returnmatrix{\gamma}^{\,j})$
by Lemma~\ref{lem:transverse} and the local degree formula.
Use \eqref{eq:frame} along the whole traversal, with counterclockwise
rotation positive \cite[formula~(3.2)]{Hech}.
A cover is \emph{bad} if its multiplicity is even and its
Conley--Zehnder index has parity opposite to that of the underlying
simple orbit \cite[Lemma~2.1, footnote~3]{GU}. All other covers
are \emph{good}.

\begin{lemma}[Signs and parity]\label{lem:parity}
For every $j\ge1$,
$(-1)^{\CZ_{\mathfrak t_r}(\gamma^j)+1}=\iota_j(\gamma)$.
The signs and good covers are as follows.
\begin{center}
\upshape
\begin{tabular*}{.96\linewidth}{@{\extracolsep{\fill}}lcccc@{}}
\toprule
Simple type & $\tr\returnmatrix{\gamma}$ & $\iota_{2j-1}$ & $\iota_{2j}$ &
Good covers \\
\midrule
Irrationally elliptic & $(-2,2)$ & $+1$ & $+1$ & all \\
Positive hyperbolic & $(2,\infty)$ & $-1$ & $-1$ & all \\
Negative hyperbolic & $(-\infty,-2)$ & $+1$ & $-1$ & odd \\
\bottomrule
\end{tabular*}
\end{center}
\end{lemma}
\begin{proof}
For $M\in\mathrm{SL}(2,\R)$ we have $\det(I-M)=2-\tr M$, while
\eqref{eq:nd} excludes roots of unity and in particular $\pm1$.
Real reciprocal multipliers become positive on every even iterate
and retain their sign on odd iterates. For a hyperbolic path the
planar Conley--Zehnder index counts the signed half-turns of an
eigenvector, whereas for an elliptic path with lifted rotation
$\theta$ in turns it equals $2\floor{\theta}+1$, yielding the table.
\end{proof}

For a centrally symmetric graph $\Sigma=-\Sigma$, the antipodal
involution preserves $\ambient$ and commutes with the Reeb flow.
Since it acts freely on $\Sigma$, on any invariant simple orbit it
acts by half the least period, so the orbit covers a simple orbit
in the quotient $\sphere/\{\pm1\}$ twice. Its transverse return is
therefore conjugate to $P_0^2$ for a quotient return
$P_0\in{\rm SL}(2,\R)$. Because $\tr(P_0^2)=(\tr P_0)^2-2\ge-2$,
no invariant simple orbit can be negative hyperbolic; every
negative hyperbolic orbit has a distinct antipodal partner of the
same period, and $\Nneg(T)$ is even at every cutoff.

\subsection{Smooth approximation and stability}\label{subsec:approx}
\begin{lemma}[Approximation]\label{lem:approx}
There are smooth $r_\nu>0$ converging to $r$ in $C^2$ with
$\alpha_\nu=r_\nu^2\stdform$ satisfying \eqref{eq:nd}.
\end{lemma}
\begin{proof}
Smooth $r$ to $s_\nu>0$ in $C^2$. By the bumpy contact form
theorem \cite[Proposition~A.1]{CM} applied to $s_\nu^2\stdform$
with a small flow box fixed, take smooth $b_\nu\to0$ in $C^2$
so $r_\nu=e^{b_\nu/2}s_\nu$ gives \eqref{eq:nd}.
\end{proof}

\begin{lemma}[Framed orbits and indices]\label{lem:framed}
For $r'$ sufficiently close to $r$ in $C^2$, the continuations of
the simple orbits in $\mathcal L_D(\alpha)$ form an isotopic oriented
link with normal framings from \eqref{eq:frame}. Each listed
traversal retains its trace interval in Lemma~\ref{lem:parity}
and its Conley--Zehnder index, even if its new period exceeds $D$.
\end{lemma}
\begin{proof}
Continue along $(1-s)r+sr'$ using \Prop{window} and the disks of
Lemma~\ref{lem:local}. Because the normalized parametrizations vary
in $C^1$ and $\xi$ projects isomorphically to the normal bundle, we
obtain a framed isotopy, with small push-offs staying disjoint since
limiting short chords are tangent. In these frames the linearizations
over each rescaled traversal form a homotopy of symplectic paths
starting at $I$. The original endpoint traces avoid $\pm2$ by
\eqref{eq:nd} applied also to the doubled traversals. For a small
perturbation each trace stays in its interval, so homotopy invariance
gives the index assertion.
\end{proof}

A trace in $(-2,2)$ guarantees ellipticity. Irrationality for the
approximating forms follows from \eqref{eq:nd} for those forms.

\subsection{Counting simple orbits, covers and cycles}\label{subsec:three-counts}
Together, $X$ and $Y$ count each simple orbit once. In
\Sec{action} we also need its good covers. By Lemma~\ref{lem:parity},
the counts of good covers of even and odd Conley--Zehnder index are,
respectively,
\begin{equation}\label{eq:good}
 \goodpos(T)=\sum_{j\ge1}\poscount(T/j),\qquad
 \goodother(T)=\sum_{j\ge1}\big(\othercount(T/j)-\Nneg(T/(2j))\big).
\end{equation}

\begin{lemma}[Counting traversals]\label{lem:counts}
The spectrum is locally finite and $\orbits$ is at most countable.
All counts in \eqref{eq:groups}, \eqref{eq:good} and by simple type
are finite and right-continuous. For $(U,V)=(\poscount,\goodpos)$
or $(\othercount,\goodother)$,
\[
 U(T)\le\sum_{j\ge1,\ j\ {\rm odd}} U(T/j)
       \le V(T)\le\sum_{j\ge1}U(T/j)
       \le \floor*{T/T_{\min}}\,U(T).
\]
\end{lemma}
\begin{proof}
Apply \Prop{window} at integer bounds and use closed cutoffs.
Lemma~\ref{lem:parity} excludes exactly the even negative hyperbolic
covers from \eqref{eq:good}, and $U(T/j)=0$ for $j>T/T_{\min}$.
\end{proof}

\begin{lemma}[Cycles and fixed points]\label{lem:cycles}
Let $f$ be the first return map on the interior of an embedded
$C^1$ section, with positive $C^1$ return time $\tau$. Its cycles
correspond to simple orbits that meet the interior finitely many
times and at least once. An $n$-cycle gives
$\period{\gamma}=\sum_{k=0}^{n-1}\tau(f^kx)$. Its $n$ points are
fixed by $f^\ell$ precisely when $\ell=jn$, in which case the
derivative at each point is conjugate to $\returnmatrix{\gamma}^{\,j}$.
This holds even for degenerate returns.
\end{lemma}
\begin{proof}
First returns list the intersection points in cyclic order. Continuity of the
summed time identifies $f^{jn}$ with the local branch of
Lemma~\ref{lem:transverse} at $j\period{\gamma}$.
\end{proof}

\subsection{Scaling and ellipsoids}\label{subsec:scaling}
If $F^*\eta'=K\eta$ for a $C^2$ diffeomorphism and $K>0$ constant,
the Reeb equations give $F_*R_\eta=K R_{\eta'}$. Thus least periods
scale by $K$ and transverse returns are conjugate. In particular
$z\mapsto\sqrt K z$ multiplies $\ambient$ by $K$. Write
\[
 \Ell(A,B)=\left\{z\in\C^2:
     \frac{\pi|z_1|^2}{A}+\frac{\pi|z_2|^2}{B}\le1\right\},\qquad A,B>0 .
\]
\begin{lemma}[Axis orbits]\label{lem:axes}
If $A/B\notin\Q$, the only simple orbits on $\partial\Ell(A,B)$
are the two axes $\gamma_1,\gamma_2$ of periods $A,B$, respectively.
Both are irrationally elliptic, with framed indices
\[
 \CZ_{\mathfrak t_r}(\gamma_1^j)=2j+2\floor{jA/B}+1,\qquad
 \CZ_{\mathfrak t_r}(\gamma_2^j)=2j+2\floor{jB/A}+1 .
\]
In particular $\goodpos=0$ and $\goodother(T)=\floor{T/A}+\floor{T/B}$.
\end{lemma}
\begin{proof}
The Reeb flow rotates the two coordinates at $1/A$ and $1/B$
turns per unit time, respectively, as follows by direct substitution,
and commutes with radial identification; irrationality of $A/B$
excludes mixed periodic orbits. Over $j$ turns of the first axis the
transverse coordinate rotates by $jA/B$ and the frame by $-j$, so
interchanging coordinates for the second axis and applying
Lemma~\ref{lem:parity} and its proof gives the stated indices.
\end{proof}


\section{A global surface of section at low regularity}\label{sec:sections}

To compare orbit periods with cycle lengths we need the return
time bounded above and away from zero all the way to the binding.
For a finite link $Q$ of simple orbits, let $M_Q$ be the real
oriented blow-up of $\sphere$ along $Q$. This replaces each point
of $Q$ by its circle of oriented normal rays. The lifted flow
$\liftflow^t$ acts on the boundary by the normal linearization.

\begin{proposition}[Bounded return times]\label{prop:section}
There exist a nonempty finite link $Q$ and a $C^1$ submersion
$q:M_Q\to\T=\R/\Z$ fibering $M_Q$ with connected fibers. The derivative
\[
  D_{\liftflow}q(x)=
    \left.\frac{\dd}{\dd t}\right|_{t=0} q(\liftflow^t x)
\]
computed in a local real lift is continuous on $M_Q$ and bounded above
and below by positive constants.

The fiber $S=q^{-1}(0)$ is a compact oriented surface with
$\partial S=S\cap\partial M_Q$. Its first return
map $f:S\to S$ is an orientation-preserving homeomorphism with
continuous return time $\tau$ satisfying
$0<\taumin\le\tau\le\taumax<\infty$. On $\pageint$ the map $f$ is a
$C^1$ diffeomorphism and $\tau$ is $C^1$. For the inclusion
$i:\pageint\hookrightarrow\sphere\setminus Q$, set
$\beta=i^*\alpha$ and $\omega=i^*(\dd\alpha)$. Then
\begin{equation}\label{eq:exact}
   f^*\beta-\beta=\dd\tau,\qquad f^*\omega=\omega,\qquad
   0<\int_{\pageint}\omega<\infty .
\end{equation}
Over each core, $f$ cyclically permutes the boundary circles of $S$.
Over an elliptic core there are no periodic boundary points.
Over a hyperbolic core there are finitely many, including at least
one on a stable ray. Their indices for every iterate fixing them
are $-1$ on stable rays and $0$ on unstable rays.
\end{proposition}

We pull back $\dd\alpha$ directly in \eqref{eq:exact}, since
$\beta$ need only be continuous.

The first return occurs when the phase $q$ has advanced by one
turn. Thus a positive minimum speed bounds the return time from
above, and a finite maximum speed keeps successive returns apart.
The fiber $S$ in \Prop{section} is a section of the lifted flow on
the real blow-up $M_Q$; \Sec{surface} requires no condition on its
meridional degrees along $\partial M_Q$. In \Sec{linking} we
construct a separate phase whose fibers blow down to embedded
sections with prescribed boundary.

Following \cite{CE}, we construct the phase by counting crossings
of projected holomorphic curves. At the regularity considered here
we work with limiting currents. A vertical cylinder projects to
a single orbit, so we remove such cylinders before counting.
Local degree counts intersections of the remainder with vertical
plaques and lets us force it through any prescribed point at
height $-1$.

When the endpoints lie off the projected support, the phase
increment differs from the intersection count by an endpoint
term. We modify the phase near the short orbits so that it extends
to the blow-up. For endpoints in a fixed compact subset away from
the short orbits, the lower bound on increments persists with a
possibly larger error. We then prove positivity of the mean speed for every
invariant probability measure. Averaging a primitive lift in time
gives a positive lower bound on the speed. A final adjustment in
a boundary collar preserves positivity.

\subsection{A local intersection principle}\label{subsec:compactness}
Write $Z=\R_u\times\sphere$. For the approximations $\alpha_\nu$
of Lemma~\ref{lem:approx}, consider smooth $\dd\alpha_\nu$-compatible
complex structures $j_{\alpha_\nu}$ on $\xi$ converging in $C^1$
to $j_\alpha$. We choose them in \Subsec{phase}.
For $\eta=\alpha_\nu$ or $\alpha$, extend $j_\eta$ to the
translation-invariant structure $\Jcyl_\eta$ on $Z$ with
$\Jcyl_\eta\partial_u=R_\eta$. By Lemma~\ref{lem:flow},
$\Jcyl_\nu:=\Jcyl_{\alpha_\nu}\to\Jcyl_\alpha$ in $C^1$. Put
\[
 \Omega_\eta=\dd\eta+\dd u\wedge\eta,\qquad
 g_\eta=\Omega_\eta(\,\cdot\,,\Jcyl_\eta\,\cdot\,).
\]
These tensors have uniform local $C^1$ bounds independent of height
and the metrics are uniformly equivalent to a fixed product metric.
On oriented complex lines both summands of $\Omega_\eta$ are
nonnegative and their sum is the area form. Call a closed locally
integral two-current $T$ positive if its approximate tangent planes
are positive complex lines almost everywhere. Write $\mu$ for its
$g_\eta$-mass measure, $\tau$ for the unit tangent bivector and $d_T$
for tangential differentiation. We use the area formula, constancy
and local Federer--Fleming compactness for integer rectifiable
currents \cite[Chapters~3 and~6]{SimonGMT}.

To compute local degrees we will need small balls whose boundaries
miss a given fiber. It suffices to show that the fiber has zero
$\mathcal H^1$-measure, since it then misses almost every sphere
about a given point.

\begin{lemma}[Local mass and small exceptional sets]\label{lem:area-cost}
On compact subsets, for positive currents with a common local mass
bound, we have uniformly
\[
 c r^2\le\mu(B_r(z))\le C r^2\qquad(z\in\supp T,\ 0<r<r_0).
\]
If nonnegative $C^1$ functions $f_i$ equal one on a compact set
$E\subset\supp T$ and $\int(f_i^2+|d_T f_i|^2)\,\dd\mu\to0$
locally, then $\mathcal H^1(E)=0$.
\end{lemma}

\begin{proof}
Use coordinate balls for the constant metric $g_\eta(z)$.
For $f\ge0$ put $A_f(r)=\int_{B_r(z)} f\,\dd\mu$. For almost every
small $r$,
\begin{equation}\label{eq:weighted-area}
 A_f'(r)\ge (2/r-C)A_f(r)-C\int_{B_r(z)}|d_T f|\,\dd\mu .
\end{equation}
Freeze $\Omega_\eta$ at $z$ and put
$\lambda_x=\tfrac12\iota_{x-z}\Omega_\eta(z)$, so that
$\dd\lambda=\Omega_\eta(z)$. Test closedness with $f\lambda$
times a radial cutoff. On the ball $\dd\lambda(\tau)\ge1-Cr$,
$|\lambda|\le(1+Cr)r/2$ and the distance function has gradient
bounded by $1+Cr$ off the center. Letting a linear cutoff drop from
one to zero on $[r,r+h]$ and sending $h\downarrow0$ gives
$(1-Cr)A_f(r)\le (1+Cr)^2r A_f'(r)/2+Cr\int_{B_r}|d_T f|\,\dd\mu$.
One may smooth the cutoffs at radii with zero sphere mass.

The singular part of $\dd A_f$ is nonnegative, so for $f=1$ the
ratio $e^{Cr}A_1(r)/r^2$ is nondecreasing. The local mass bound
then gives the upper estimate, while integer rectifiability gives
density at least one almost everywhere; approximating any support
point by density points yields the lower estimate there by uniform
metric equivalence.

Fix a small $R>0$. If
$\int_{B_r(z)}(f^2+|d_T f|^2)\,\dd\mu\le\delta r$ for all $r\le R$,
then Cauchy--Schwarz bounds the last integral in \eqref{eq:weighted-area}
by $C\sqrt\delta\,r^{3/2}$, and integrating the resulting inequality
for $e^{Cr}A_f(r)/r^2$ down to zero yields
\[
 c f(z)\le C_R A_f(R)+C_R\sqrt\delta\int_0^R r^{-1/2}\,\dd r
 \le C'_R\sqrt\delta .
\]
Choosing $\delta$ so that this contradicts $f(z)=1$, we can cover $E$
for each $f_i$ by balls on which its energy exceeds $\delta$ times
the radius. Enlarging these to comparable balls in a fixed background
metric and applying the fivefold covering lemma yields a cover whose
sum of radii tends to zero by disjointness prior to enlargement.
\end{proof}

Fix a positive current $T$ for $\eta$. In a $C^1$ product box
consider the projection $y=(y_1,y_2)$ onto a disk. Assume that
$\ker\dd y$ is a complex line and that the complex orientation of
the quotient agrees with the disk orientation. Call the fibers
$P=\{y=y_0\}$ plaques. In a Reeb flow box $(u,t,y_1,y_2)$ with
$R_\eta=\partial_t$ and $y$ oriented by $\dd\eta$, these are the
\emph{vertical plaques}. On relatively compact subboxes we have
\begin{equation}\label{eq:distortion}
 |d_T y|^2\le C(\dd y_1\wedge\dd y_2)(\tau).
\end{equation}
Indeed, the projections of an orthonormal complex basis of a
tangent plane are $a,J_*a$, where $J_*$ is the complex structure
induced on the quotient at that point. By continuity and positivity
of the orientation, $\det(a,J_*a)\ge c|a|^2$ and $|J_*a|\le C|a|$.

\begin{lemma}[Complex plaques and transverse degree]\label{lem:plaque}
For such a positive current $T$, its restriction as a measure
to $P$ is $m[P]$ for a nonnegative integer $m$, constant along
the parametrized leaf. If $T$ gives zero mass to every plaque,
the transverse projection on $\supp T$ is open with discrete
fibers. Its local degrees, computed by pushforward with the
multiplicities of $T$, are positive integers and are conserved
under small changes of transverse value.
\end{lemma}

\begin{proof}
To show that the restriction to $P$ is closed, we approximate
$\mathbf1_P$ by cutoffs whose tangential energy tends to zero.
When $P$ carries no mass, the same cutoffs will give
$\mathcal H^1(P\cap\supp T)=0$ by Lemma~\ref{lem:area-cost}.

Center $y$ at $y_0=0$. Put $r=|y|$, $s^2=r^2+\epsilon^2$ and
$\ell=\log(R/s)>1$, choosing $R$ large on the box. The form
\[
 \lambda_\epsilon=\frac{y_1\dd y_2-y_2\dd y_1}{s^2\ell},
 \qquad
 \dd\lambda_\epsilon=
 \left(\frac{2\epsilon^2}{s^4\ell}+\frac{r^2}{s^4\ell^2}\right)
                   \dd y_1\wedge\dd y_2
\]
satisfies
$|\lambda_\epsilon|_T^2+|d_T\log\ell|^2\le C\dd\lambda_\epsilon(\tau)$
by \eqref{eq:distortion}, with $C$ independent of $\epsilon$.
Fix a smooth compactly supported cutoff $\psi$. For fixed
$\epsilon>0$, smooth $C^1$ approximation of $y$ gives
the closedness identity for $\psi^2\lambda_\epsilon$, since the
test forms and their exterior derivatives converge uniformly on
$\supp\psi$. Applying the preceding bound
to $y$ itself and using Cauchy--Schwarz gives
\[
 \int\psi^2|d_T\log\ell|^2\,\dd\mu
 \le C\int\psi^2\dd\lambda_\epsilon(\tau)\,\dd\mu
 \le C'\int |d_T\psi|^2\,\dd\mu .
\]
Thus $f_\epsilon=\log\ell/\log\log(R/\epsilon)$
tends boundedly to $\mathbf1_P$ with tangential energy tending locally
to zero, so for any test one-form $\beta$ in the box we have
$T(f_\epsilon\dd\beta)=-T(\dd f_\epsilon\wedge\beta)\to0$ by
Cauchy--Schwarz. Dominated convergence shows that $T|_P$ is
closed in the box. This integer rectifiable current is tangent
to $P$ almost everywhere. Write $P$ locally as a $C^1$ graph
and project to its oriented base. The pushforward is closed,
since over the support of each test form we can insert a cutoff
equal to one near the graph. Constancy on the base, injectivity
of the projection and positivity give $T|_P=m[P]$ locally with $m\in\Z_{\ge0}$. The multiplicities agree on overlaps
and hence along the leaf, even for recurrent trajectories.

Suppose now that all plaque masses vanish. Then $f_\epsilon$ also
tends to zero in local $L^2(\mu)$ by dominated convergence.
Multiplying by a fixed cutoff equal to one near a compact portion
of $P$ preserves both vanishing estimates. Lemma~\ref{lem:area-cost}
therefore gives $\mathcal H^1(P\cap\supp T)=0$ locally.
Around each such point choose an arbitrarily small ball $B$ with
closure in the product box and boundary disjoint from $P\cap\supp T$.
Shrink a disk $D$ about zero until
$\partial B\cap\supp T\cap y^{-1}D=\varnothing$. Over $D$,
\[
                 y_*(T|_B)=n[D],\qquad n\in\Z_{\ge0}.
\]
Indeed, in $y^{-1}D$ the restriction introduces no boundary and the
projection is proper on its support over $D$, so the pushforward is
closed and integer rectifiable there, and constancy together with
\eqref{eq:distortion} applies. All these operations are local over
compact subdisks of $D$, where closedness in $C^1$ charts follows
by smooth $C^1$ approximation of the coordinate maps.

If $n=0$, then $d_T y=0$ almost everywhere in $B\cap y^{-1}D$.
Local finiteness of mass and smooth approximation extend the
closedness identity to compactly supported $C^1$ one-forms.
Taking $0\le\phi\in C_c^\infty(D)$ equal to one near zero gives
\[
 0=(T|_B)\big(\dd((\phi\circ y)e^u\eta)\big)
   =\int_B(\phi\circ y)e^u\,\dd\mu>0 ,
\]
since the test form may be cut off inside $B$ without changing the
integral (as $\partial B$ misses the support over $\supp\phi$) and
the center lies in $\supp T$. Hence $n>0$, and properness implies
that the projection covers $D$.

For any finite selection of distinct points of this fiber in $B$,
repeating the construction in disjoint smaller balls and shrinking
$D$ again gives local degrees that sum to at most $n$ by positivity,
so the fiber in $B$ has at most $n$ points. Isolating each point
defines its local degree; excision, additivity and conservation of
degree follow from properness, since over a sufficiently small disk
the support lies inside the union of the isolating balls.
\end{proof}

\subsection{Compactness and the vertical part}\label{subsec:limits}
Call a smooth nondecreasing $\chi:\R\to[0,1]$ with values zero
and one near $-\infty$ and $+\infty$, respectively, a transition.
We use currents of energy at most $D$, meaning
\begin{equation}\label{eq:strip-energy}
 \int_T\dd\eta\le D,\qquad \int_T\dd(\chi(u)\eta)\le D
 \quad\text{for every transition }\chi .
\end{equation}
The bounds are invariant under height translation. They bound the
mass on every strip of length $L$ by $D+D/c_L$, taking
$\chi'\ge c_L>0$ on the strip and using positivity of both
summands of $\dd(\chi\eta)$.

Fix a common lower period bound $T_{\min}$ for $\alpha$ and all
$\alpha_\nu$ by Lemma~\ref{lem:flow}, decreasing it for finitely
many initial terms if necessary.

\begin{proposition}[Limits with prescribed points]\label{prop:local-limit}
There are $k\ge1$ and $0<D<kT_{\min}$, $D\notin\Spec(\alpha)$,
such that
\begin{equation}\label{eq:short-link}
 Q=\bigcup_{\gamma\in\orbits,\ \period{\gamma}\le D}\gamma
\end{equation}
is a nonempty finite link. For any sequence of structures as in
\Subsec{compactness} and any $k$ distinct points of $Z$ prescribed
for each $\nu$, there are positive currents $C_\nu$ for
$\alpha_\nu$ of energy at most $D$ whose supports contain the
respective points. A subsequence converges weakly on compact sets
and locally in support to a positive current for $\alpha$ with
the same energy bound, of the form
\begin{equation}\label{eq:vertical-part}
 C=C'+\sum_{\gamma\subset Q}m_\gamma[\R\times\gamma],
 \qquad m_\gamma\in\Z_{\ge0},\qquad
 \sum_{\gamma\subset Q}m_\gamma\period{\gamma}\le D .
\end{equation}
Here $C'$ is positive, has zero mass on every vertical plaque,
and its support projects properly over $U=\sphere\setminus Q$.
\end{proposition}

\begin{proof}
\emph{Curves in the projective plane.}
We meet the point constraints directly in $\mathbb{CP}^2$
(compare \cite[Proposition~7]{CE}), using the projective degree to
control both terms in \eqref{eq:strip-energy}.
Choose $A,\delta>0$ with $e^\delta\pi\sup_{\nu,x}r_\nu(x)^2<A$.
Give $\mathbb{CP}^2$ the Fubini--Study form $\omega$ of line area $A$.
Fix a smooth $\omega$-compatible almost complex structure $J$.
For $d\ge1$ and $k=d(d+3)/2$, we use the existence of a closed
$J$-holomorphic current of total degree $d$ through any $k$
distinct points \cite[proof of (4.6) in the arXiv version]{Halt}.
For points in general position, Gromov \cite[\S0.2.B]{Gromov}
gives a connected curve of genus $(d-1)(d-2)/2$ in this class.
Approximate the prescribed tuple by generic tuples and apply
Gromov compactness with $k$ marked points. The nonconstant
components of the stable limit, counted with multiplicities, have
total degree $d$. Since the limit domain is connected, each maximal
connected union of contracted components meets a nonconstant
component and maps to a single point. Thus the resulting current
passes through every prescribed point. The argument below does not
require its support to be connected.

Since $dA/k=2A/(d+3)$, we can take $d$ large and then choose $D\notin\Spec(\alpha)$
with $dA<D<kT_{\min}$ by Lemma~\ref{lem:counts}.

\emph{Uniform energy on long cylinders.}
Fix $\nu$ and write $\eta=\alpha_\nu$. The complement of a line
is symplectomorphic to the open ball of capacity $A$ by the affine
chart map $z\mapsto\sqrt{A/\pi}\,z/\sqrt{1+|z|^2}$. For $R$ large
enough to contain the prescribed heights in $(-R,R)$, embed
$(-R-\delta,R+\delta)\times\sphere$ in this ball by
\[
 (u,x)\longmapsto e^{(u-R)/2}r_\nu(x)x .
\]
The primitive $\ambient$ pulls back to $E\eta$ with $E=e^{u-R}$,
so $\Jcyl_\nu$ is compatible with $\dd(E\eta)$. Extend it to a
smooth compatible structure on the projective plane, keeping it
fixed on $|u|\le R+\delta/2$. This can be done by interpolating
the compatible metric with a background metric and taking the
polar decomposition. Take a degree-$d$ current $T_R$ through the
images of the marked points.

To estimate its restriction to $|u|<R$, we change the primitive
while keeping the current fixed. Let $\chi$ be a transition or the
constant one. Choose transitions $b,a$ rising from zero to one
in $(-R-\delta/2,-R)$ and $(R,R+\delta/2)$, respectively. Put
\[
 h=(1-a)b\chi+aE .
\]
Then $h=\chi$ on $[-R,R]$ and $h,h'\ge0$, since $E\ge1\ge\chi$
on the upper transition. Replace $\ambient$ in the ball by
$h\eta$ on the cylinder, extending by zero inside and by
$\ambient$ outside. The difference of the two primitives has
compact support in the ball. Thus the new differential extends
by $\omega$ to a closed form cohomologous to $\omega$. It is
nonnegative on complex lines, since on the modified cylinder it
equals $h\,\dd\eta+h'\,\dd u\wedge\eta$. Its integral over $T_R$
is $dA$, so in cylinder coordinates
\[
 \int_{T_R\cap\{|u|<R\}}\dd(\chi\eta)\le dA .
\]
Taking $\chi=1$ gives the other bound in \eqref{eq:strip-energy}.

\emph{Compactness on strips.}
We use the same compactness argument for both limits, working
throughout with positive currents as in \Subsec{compactness}.
For the smooth holomorphic setting compare \cite[\S3.1]{CE}.

Let $S_j$ be positive currents for $\eta_j$ on open cylinders
exhausting $Z$, possibly all equal to $Z$. Suppose that $\eta_j\to\eta$
and $\Jcyl_{\eta_j}\to\Jcyl_\eta$ in $C^1$ on compact sets
and that $S_j$ satisfies \eqref{eq:strip-energy} on its cylinder.
On each fixed open strip $|u|<M$ these currents are eventually
defined and closed, with mass at most $D(1+1/c_{2M})$.
Local Federer--Fleming compactness
\cite[Ch.~6, Theorem~3.15]{SimonGMT} and diagonal extraction
give a closed locally integral limit $S$ on $Z$.

Write $\mu_{S_j}$ and $\mu_S$ for the mass measures in the
respective metrics $g_j$ and $g$. On each fixed compact set,
$(1-\epsilon_j)g\le g_j\le(1+\epsilon_j)g$ with $\epsilon_j\to0$,
so for every nonnegative compactly supported cutoff $\psi$,
\[
 \int\psi\,\dd\mu_S\le\liminf_j\int\psi\,\dd\mu_{S_j}
 =\lim_j S_j(\psi\Omega_{\eta_j})
 = S(\psi\Omega_\eta)\le\int\psi\,\dd\mu_S .
\]
The first inequality follows from lower semicontinuity of mass in
the fixed metric $g$ together with the metric comparison above, and
the last from the comass bound. The forms converge locally
uniformly, and the local mass bounds allow continuous test forms.
Equality identifies the approximate tangent planes as positive
complex lines almost everywhere, giving positivity of $S$ and
convergence of the mass measures. Thus each point of $\supp S$ is
approximated by points of $\supp S_j$. Conversely, the uniform
local mass lower bound in Lemma~\ref{lem:area-cost} puts every
limit of such points in $\supp S$. Testing with cutoffs increasing
to one preserves both energy bounds by positivity.

First fix $\nu$ and apply this argument as $R\to\infty$ to
$T_R$ on $|u|<R$ in cylinder coordinates, with the structure
fixed. The resulting limit $C_\nu$ has all the prescribed
points in its support. Now apply the argument to $C_\nu$ on
$Z$ as $\nu\to\infty$ to obtain $C$. In particular, any convergent sequence of marked
points along this subsequence has limit in $\supp C$.

\emph{Cylinders.}
By Lemma~\ref{lem:plaque}, on the product of an embedded orbit
segment of time length $L$ with a height interval containing
$\supp\chi'$, the restriction of $C$ contributes $mL$ to the
second integral in \eqref{eq:strip-energy}, since the integrand
pulls back to $\chi'(u)\,\dd u\wedge\dd t$. Nonperiodic trajectories
therefore have multiplicity zero, and integrating over one period on
any finite collection of distinct simple cylinders yields
\eqref{eq:vertical-part}. All cylinders of positive multiplicity lie
over $Q$, which is finite by \Prop{window}, and subtracting these
restrictions leaves a closed positive current $C'$ with zero mass
on every vertical plaque.

\emph{Properness.}
Any positive current for $\alpha$ with bounded energy and zero
$\dd\alpha$-area consists entirely of vertical cylinders, since its tangent planes
are vertical almost everywhere and any nonzero remainder would have
zero transverse degree, contradicting Lemma~\ref{lem:plaque}. Now
translate $C$ by heights tending to either infinity and apply the
compactness argument with fixed $\alpha$. Because each compact strip
comes from a strip escaping to infinity and $\int_C\dd\alpha\le D$,
every such limit has zero $\dd\alpha$-area, so all limit supports
lie in $\R\times Q$. Points in $\supp C$ of unbounded height
projecting to a compact subset of $U$ would contradict this after
translation to height zero, proving properness for $C$ and hence for
$C'$. If $Q$ were empty, choosing a fixed marked point would yield a
nonzero compactly supported closed positive current, contradicting
Stokes' theorem against the exact form $\dd(e^u\alpha)$.
\end{proof}

\subsection{Colliding point constraints}\label{subsec:phase}
Over $Q$ we may lose a marked point when we remove the vertical
cylinders. Following \cite[proof of Theorem~8]{CE}, we let $k$
marked points coalesce on a transverse disk. If the limit near
the collision were just a cylinder, its multiplicity would be at least $k$,
contrary to \eqref{eq:vertical-part}. We can keep the disk fixed
as $\nu$ varies because the construction in \Prop{local-limit}
allows any sequence of structures as in \Subsec{compactness}.

Each core of period $T$ is a $C^2$ circle since the field is
$C^1$. Use disjoint $C^2$ tubes $(t,w)\in\T\times D_a$ with Reeb
time $Tt$ along the core, where $D_a$ is the open disk of radius
$a$ about zero in $\R^2$. The exponential map of a smooth metric
applied to the frame \eqref{eq:frame} gives such tubes after
shrinking. Write $w=(w_1,w_2)$.

\begin{lemma}[Transverse plaques]\label{lem:test-disk}
One can choose a single sequence of structures as in
\Subsec{compactness} and smooth functions $h,s$ near $Q$, with
$s$ circle-valued, such that the fibers of
\[
 W=(u-h,s)
\]
are locally complex plaques for $\Jcyl_\alpha$ and for $\Jcyl_\nu$
whenever $\nu$ is sufficiently large. On each vertical cylinder
over $Q$, $W$ is an orientation-preserving local diffeomorphism.
\end{lemma}

\begin{proof}
We want the tangent plane of a plaque to project isomorphically
onto both $\langle\partial_u,R_\eta\rangle$ and $\xi$. The complex
structure on the first plane is prescribed, so we can use these
projections to determine the one on $\xi$.

Start with $s=t-w_2/T$ and $h=w_1$. Along the core,
$\ker\dd s$ is spanned by $\partial_{w_1},\partial_{w_2}+\Reeb$.
In particular $\dd s(\Reeb)>0$, and the forms $\dd h\wedge\alpha$
and $\dd\alpha$ induce the same orientation on this plane.
Approximate $s,h$ once in $C^1$ by smooth functions, keeping $s$
circle-valued. After shrinking the tubes, both conditions hold for
$\eta=\alpha$ and for $\eta=\alpha_\nu$ with $\nu$ sufficiently large.

On $E=\ker\dd s$ the maps
\[
 A_\eta=(\dd h,\eta)|_E:E\to\R^2,\qquad
 L_\eta:E\to\xi,\quad v\mapsto v-\eta(v)R_\eta
\]
are orientation-preserving isomorphisms, using $\dd\eta$ on both
$E$ and $\xi$. A vector in $\ker\dd W$ has the form
$\dd h(v)\partial_u+v$ with $v\in E$. Its two components in the
splitting above are $A_\eta v$ and $L_\eta v$. Thus the plaque
plane is the graph of $L_\eta A_\eta^{-1}$. It is complex precisely
when this map intertwines $i$ and $j_\eta$, so we set
$j_\eta=L_\eta A_\eta^{-1}i A_\eta L_\eta^{-1}$.
The quotient orientation is positive since
$\det(\dd W(\partial_u),\dd W(R_\eta))=\dd s(R_\eta)>0$.

Since $\xi$ has real dimension two, $j_\eta$ is compatible with
$\dd\eta$. The formula gives $C^1$ convergence. To extend from
smaller tubes, interpolate $\dd\eta(\cdot,j_\eta\cdot)$ with a
background metric on $\xi$ by a fixed smooth cutoff and take the
positive quarter-turn in the resulting metric. This preserves
$C^1$ convergence and smoothness for each $\alpha_\nu$.
\end{proof}

Fix this sequence of structures for the rest of the section.

\begin{lemma}[Incidence after removing cylinders]\label{lem:collision}
For every $x\in\sphere$ one can choose a sequence in
\Prop{local-limit} whose limit has $(-1,x)\in\supp C'$.
\end{lemma}

\begin{proof}
Put $p=(-1,x)$. If $x\notin Q$, prescribe $p$ and any $k-1$ other
points. Support convergence gives $p\in\supp C$, hence $p\in\supp C'$.
For $x\in Q$, prescribe $k$ distinct points tending to $p$ in
the plaque $W=W(p)$ of Lemma~\ref{lem:test-disk}. Again $p\in\supp C$.
If $p\notin\supp C'$, then locally $C=m[V]$, where $V$ is the
vertical cylinder through $p$ and $1\le m\le D/T_{\min}<k$.

Center $W$ at $p$ using a local lift of $s$. Since $W|_V$ is a
positive local diffeomorphism, $(w,W)$ are product coordinates
near $p$ with $V=\{w=0\}$. In a sufficiently small box
$B=D_r^w\times D_r^W$ with closure in the region of this chart
where $C=m[V]$, support convergence gives, for all large $\nu$,
\begin{equation}\label{eq:box-side}
 \supp C_\nu\cap\overline B\subset\{|w|<r/2\}.
\end{equation}
Thus no $W$-plaque in $B$ carries mass, since by
Lemma~\ref{lem:plaque} it would then lie entirely in the support.
The projection $W$ is proper on $\supp C_\nu\cap B$ over $D_r^W$,
so $W_*(C_\nu|_B)=d_\nu[D_r^W]$. By the same lemma the $k$ marked
points in the zero fiber each contribute positive local degree.
Thus $d_\nu\ge k$.

Take a smooth two-form $\zeta$ of integral one supported in
$D_r^W$ and a cutoff $\rho$ supported in $D_r^w$, equal to one on
$\overline D_{r/2}^w$. The local mass bound allows continuous
test forms in the weak limit. Thus \eqref{eq:box-side} gives
\begin{equation}\label{eq:collision-degree}
 d_\nu=C_\nu(\rho(w)\,W^*\zeta)
      \longrightarrow m[V](\rho(w)\,W^*\zeta)=m<k,
\end{equation}
a contradiction.
\end{proof}

\subsection{Counting intersections along trajectories}\label{subsec:intersection}
Write $\pi:Z\to\sphere$ for projection. We have chosen a current
separately for each point. Openness of the transverse projection
will let us use the same current for all nearby trajectories.
\begin{lemma}[A finite collection of limits]\label{lem:hit}
There is a finite sum $\mathcal C$ of currents $C'$ from
Lemma~\ref{lem:collision} such that $\pi$ on $\supp\mathcal C$
is proper over $U$. The set
\[
 P=\pi(\supp\mathcal C)\cap U
\]
is relatively closed in $U$, has zero three-dimensional measure
and meets every open orbit segment of time length two in $U$.
\end{lemma}

\begin{proof}
For each $x\in\sphere$, apply Lemma~\ref{lem:collision} at $(-1,x)$
and center a product box there with $|t|<\delta_x$ for some
$0<\delta_x<1/3$. By Lemma~\ref{lem:plaque}, the transverse
projection of $\supp C'$ in this box covers a neighborhood of the
central transverse value, so the time needed to reach $\pi(\supp C')$
from any sufficiently nearby point has absolute value less than
$2\delta_x$; in particular, the segment of times $(-1,1)$ meets
$\pi(\supp C')$. Passing to a finite subcover of $\sphere$
(including the cores) and summing the associated currents as in
\cite[Corollary~10]{CE} adds their supports by positivity.
Properness over $U$ follows from \Prop{local-limit} and gives
relative closedness, while the lower mass bound and a covering
argument show that the support has locally finite $\mathcal H^2$,
so its projection has zero three-dimensional measure.
\end{proof}

\begin{lemma}[Local conservation of intersection number]\label{lem:conservation}
Each intersection of a trajectory in $U$ with $P$ carries an intrinsic
positive integer weight. A compact time interval contains only
finitely many intersections, counted separately at distinct times. In a
flow box with compact closure in $U$ whose closed top and bottom
disks miss $P$, the total weight from bottom to top is constant on
the connected transverse disk.
\end{lemma}

\begin{proof}
Above a compact trajectory segment in a flow box in $U$ the support
is compact by properness and discrete by Lemma~\ref{lem:plaque},
hence finite. Weight each intersection by the sum of its local degrees
over all heights. These degrees are unchanged by orientation-preserving
changes of transverse coordinates. Subdivision gives finiteness on
any compact time interval, with repeated crossings counted separately.

For a segment between the end disks isolate its finitely many
preimages in the support in disjoint balls inside the product box.
All support points over nearby segments lie in these balls.
Otherwise properness would give another point over the original
segment or one over an end disk. Thus local additivity of the degrees
gives a locally constant sum, constant on the connected transversal.
\end{proof}

For a continuous circle-valued map $h$, write $\Delta_s h(z)$ for
the real increment of a lift of $h$ along the trajectory from $z$ to
$\flow^s z$. We use the same notation for the lifted flow on $M_Q$.
The increment is continuous in $(s,z)$ by local lifting along a
finite subdivision of any compact time interval. It is independent
of the initial lift and satisfies
\begin{equation}\label{eq:phase-cocycle}
 \Delta_{s+t}h(z)=\Delta_s h(z)+\Delta_t h(\flow^s z).
\end{equation}

\begin{lemma}[An integral phase on the complement]\label{lem:integer-phase}
There is a $C^1$ map $q_*:U\to\T$ such that for each compact
$K\subset U$ there exists $A_K<\infty$ with
\begin{equation}\label{eq:endpoints}
 \Delta_L q_*(z)\ge L/2-A_K
 \qquad(L>0,\ z,\flow^Lz\in K).
\end{equation}
Only the endpoints are constrained to lie in $K$.
\end{lemma}

\begin{proof}
Cover $U$ by flow boxes $U_i$ as in Lemma~\ref{lem:conservation}
and take a subordinate locally finite $C^1$ partition of unity
$\chi_i$. To obtain arbitrarily small boxes, choose times just
before and after the center that avoid the finitely many intersections,
then narrow the transverse disk using closedness of $P$ in $U$.

For $z\in U_i\setminus P$, let $n_i(z)$ count the intersections from the
bottom of the box to $z$, with their weights. The total for the
box bounds $n_i$, and conservation up to a transverse disk through
$z$ disjoint from $P$ makes $n_i$ locally constant.

The counts $n_i$ jump across $P$, but their differences extend
across $P$ as locally constant integers. Indeed, around any point
of $U_i\cap U_j$ choose a smaller flow box in the overlap whose
bottom disk misses $P$. The difference $n_j-n_i$ is constant on
this connected disk. It keeps that value off $P$ throughout the
box, since both counts jump by the same weight at each crossing.
The extensions agree by density of $U\setminus P$.

Off $P$, put $G=\sum_i\chi_i n_i$, which is bounded on $K\setminus P$
for each compact $K\subset U$. On $U_j$ define
$h_j=\sum_i\chi_i(n_j-n_i)$ using the extended differences and
extending each summand by zero outside $U_i$. Then $h_j$ is $C^1$
and equals $n_j-G$ off $P$, so by continuity the $h_j$ differ by
integers on overlaps and define a map $q_*$ modulo one.

Take $z,z'=\flow^Lz$ off $P$ and subdivide the trajectory into
pieces lying in single boxes, with subdivision points off $P$.
The increments of the local counts add up to the total weight
$N(z,L)$. The contributions of $G$ telescope, giving
\begin{equation}\label{eq:increment-count}
        \Delta_L q_*(z)=N(z,L)+G(z)-G(z').
\end{equation}
Because the $\floor{L/2}$ disjoint open subintervals of length two
starting at $0,2,\ldots,2\floor{L/2}-2$ each contain an intersection
by Lemma~\ref{lem:hit}, we have $N(z,L)\ge L/2-1$.

For endpoints in $K$, shift both by common times tending to zero
so they avoid $P$, using local finiteness of the intersections. Apply
\eqref{eq:increment-count} with $G$ bounded off $P$ on the compact
set $\{\flow^t x:x\in K,\ |t|\le1\}\subset U$ and use continuity of
the real increment to conclude \eqref{eq:endpoints}.
\end{proof}

\subsection{The phase on the real blow-up}\label{subsec:compact-phase}
Identify $U$ with the interior of $M_Q$. Paths with endpoints
off $Q$ can be perturbed relative to their endpoints to miss $Q$,
so $U$ and $M_Q$ are connected. To extend the phase to the boundary,
we modify $q_*$ near the cores. On a trajectory segment in $U$
the change in the phase increment will depend only on the endpoints.
Thus \eqref{eq:endpoints} will persist with a possibly larger constant.

\begin{lemma}[Extension at the cores]\label{lem:blow}
The lifted flow is continuous on $M_Q$. On the interior and on
the boundary separately, it is $C^1$ jointly in space and time.
There is a continuous map $q_0:M_Q\to\T$, $C^1$ on each stratum,
whose flow derivative $g=D_{\liftflow}q_0$ is continuous on $M_Q$.
On each boundary torus the phase has the form
\begin{equation}\label{eq:peripheral}
 q_0(t,\theta)=p_\gamma t+b_\gamma\theta\bmod1
 \qquad (p_\gamma,b_\gamma\in\Z)
\end{equation}
in longitudinal and angular coordinates in turns. For each compact
$K\subset U$ there is $B_K$ such that
\begin{equation}\label{eq:compact-ends}
 \int_0^L g(\liftflow^s z)\,\dd s\ge L/2-B_K
 \qquad(L>0,\ z,\liftflow^L z\in K).
\end{equation}
\end{lemma}

\begin{proof}
In the tube $(t,w)$ of \Subsec{phase} about a core of period $T$,
the field is $C^1$ and satisfies
\begin{equation}\label{eq:tube}
 \dot t=1/T+o(1),\qquad
 \dot w=A(t)w+o(|w|)
\end{equation}
uniformly as $w\to0$, where $A$ is continuous.

Write $w=r e$, $e=(\cos 2\pi\theta,\sin 2\pi\theta)$, and retain
$e$ at $r=0$. This gives the compact manifold $M_Q$ with one
boundary torus per core. For bounded flow times $s$, points in a
sufficiently small tube remain in the coordinate neighborhood.
The normal coordinate after time $s$ is
$L_s(t)w+o(|w|)$ uniformly in $t,s$, by $C^1$ dependence.
Here $L_s(t)$ is the invertible induced map on the normal quotient,
since the differential preserves the tangent line to the core.
Thus the action on directions extends continuously as
$e\mapsto L_s(t)e/|L_s(t)e|$. The flow law extends by density.
For a real longitudinal time $v=Tt$, let
$\Phi'(v)=A(v/T)\Phi(v)$, $\Phi(0)=I$. Since the normal component
of the field vanishes identically along the core, its longitudinal
derivative there is zero. Hence
\[
 L_s(t)=\Phi(v+s)\Phi(v)^{-1}.
\]
The fundamental matrix is $C^1$ even for continuous $A$. This
proves the stated boundary regularity. Moreover
\begin{equation}\label{eq:angular-speed}
 \dot\theta=\frac{\det(e,\dot w)}{2\pi r}
 \ \longrightarrow\ \frac{\det(e,A(t)e)}{2\pi},
\end{equation}
which is precisely the angular speed of the boundary flow.

On each punctured tube let $p_\gamma,b_\gamma$ denote the degrees
of $q_*$ along the two coordinate circles. Subtracting $q_*$ from
the right side of \eqref{eq:peripheral} produces a circle-valued map
of degree zero on both generators of the fundamental group of the
punctured tube, which therefore lifts to a $C^1$ real-valued function
there. Multiplying this lift by a smooth radial cutoff equal to one
near zero and zero near the outer boundary, and summing the resulting
functions extended by zero, yields a real function $H$ on $U$.
The map $q_0=q_*+H\bmod1$ on $U$ agrees with \eqref{eq:peripheral}
near each core and thus extends to the boundary, while
\eqref{eq:tube} and \eqref{eq:angular-speed} give continuity of $g$
up to $r=0$. Its integral along a trajectory is the real increment
of $q_0$, and since replacing $q_*$ by $q_0$ on $U$ contributes only
the endpoint term $H(\flow^Lz)-H(z)$, \eqref{eq:endpoints} together
with the boundedness of $H$ on $K$ implies \eqref{eq:compact-ends},
even if the trajectory leaves $K$ between the two endpoints.
\end{proof}

\begin{lemma}[Means on the boundary and in the interior]\label{lem:means}
Every invariant probability measure $\mu$ on $M_Q$ satisfies
$\int g\,\dd\mu\ge1/2$.
\end{lemma}

\begin{proof}
By ergodic decomposition it suffices to treat ergodic measures.
If $\mu(U)=1$, take a recurrent generic point in $U$. It returns
to a compact neighborhood in $U$ at arbitrarily large times.
Dividing \eqref{eq:compact-ends} by these times and passing to
the limit gives $\int g\,\dd\mu\ge1/2$.

Fix a boundary torus with core period $T$. Lift the action of
$\Phi(v)$ on oriented directions continuously to increasing maps
$F_v:\R\to\R$ commuting with translation by one and with $F_0=\id$.
Since $\Phi(v+T)=\Phi(v)\Phi(T)$, we have $F_{v+T}=F_vF_T$ by
uniqueness of lifts at $v=0$. Starting at longitudinal time $v$,
the path $F_{v+s}F_v^{-1}$ gives angular displacement over $nT$
equal to that of $F_v F_T^n F_v^{-1}$.

For an increasing lift $F$ the extrema of $F^n(a)-a$ differ by
at most one by ordering arguments within a unit interval.
Subadditivity of the maxima and superadditivity of the minima
place $n\rho(F)$ between them for a common translation number
$\rho(F)$, their limit after division by $n$. This number is
conjugacy invariant since the conjugating lift has bounded
displacement. Thus by \eqref{eq:peripheral},
\begin{equation}\label{eq:torus-mean}
 \left|\frac{\Delta_{nT}q_0(z)}{nT}
     -\frac{p_\gamma+b_\gamma\rho(F_T)}{T}\right|
 \le \frac{|b_\gamma|}{nT}
\end{equation}
uniformly on the torus, so all invariant probabilities there have
the same mean. If it were below $1/2$, continuity would bound the
average over some fixed time $nT$ by $1/2-\delta$ on a closed
collar $V$, for some $\delta>0$. Summing over such blocks bounds
the integral on any length-$L$ segment in $V$ by
$(1/2-\delta)L+O(1)$.

By continuity at the invariant torus and recurrence for the finite
volume of full support, for any $N$ there is a point of $U$ recurrent
in both directions and staying in $\interior V$ for $|t|\le N$. It must
leave $V$ in both directions, or returns to a compact neighborhood
in $U$ would contradict \eqref{eq:compact-ends}. Extend the segment
both ways to the inner edge of $V$. Its endpoints now lie in one
fixed compact set in $U$, again contradicting \eqref{eq:compact-ends}
as $N\to\infty$.
\end{proof}

The mean estimate leaves one step. We need a phase that increases
at every point, including on the boundary. The averaging argument
below will also apply to a prescribed binding in \Sec{linking}.

\begin{lemma}[A primitive phase of positive speed]\label{lem:positive-phase}
On the blow-up along any nonempty finite orbit link, let $\chi$
be a continuous circle-valued map, $C^1$ on each stratum, with
continuous flow derivative of positive mean for every ergodic
invariant probability. The class of $\chi$ is a positive multiple
of a primitive class represented by a $C^1$ map $q$ with
\begin{equation}\label{eq:speed}
               c_0\le D_{\liftflow}q\le c_1 .
\end{equation}
Here $c_0,c_1>0$, and $q$ is independent of the radial coordinate
near the boundary. If $[\chi]$ is primitive, we may also arrange
that $\partial_\theta q>0$ on every boundary torus on which
$\partial_\theta\chi>0$ everywhere, and that $q$ inherits the
equivariance of $\chi$ under any flow symmetry that preserves
$r$ and translates $t,\theta$ in the collars and adds a constant
to $\chi$.
\end{lemma}

\begin{proof}
Ergodic decomposition and compactness give a positive minimum
mean over all invariant probabilities. A real lift would give
zero mean. Thus the image of $\chi_*$ on fundamental groups
is $l\Z$ for some $l\ge1$. Lift $\chi$
through $a\mapsto la$ on $\T$ to a primitive $q_1$ and put
$g_1=D_{\liftflow}q_1$. For some $B>0$ the $B$-time averages of
$g_1$ everywhere exceed half its minimum mean. Otherwise occupation
probabilities on violating segments of lengths tending to infinity
would have an invariant limit with smaller mean. Invariance follows
since shifting a segment by fixed time changes any continuous
average by $o(1)$. Set
\begin{equation}\label{eq:averaged-phase}
 q(z)=q_1(z)+\frac1B\int_0^B\Delta_s q_1(z)\,\dd s\bmod1 .
\end{equation}
The correction is continuous and real, so $q$ is homotopic to
$q_1$. On each stratum the increments are locally differences of
$C^1$ lifts up to an integer, giving $C^1$ regularity there. For
a real lift $a(t)$ of $q_1(\liftflow^t z)$, \eqref{eq:phase-cocycle}
gives
\[
 q(\liftflow^t z)=\frac1B\int_t^{t+B}a(u)\,\dd u\bmod1 .
\]
Differentiating at $t=0$ gives
\[
 D_{\liftflow}q(z)=\frac{\Delta_B q_1(z)}B
       =\frac1B\int_0^B g_1(\liftflow^s z)\,\dd s .
\]
This derivative is continuous and uniformly positive. Extend
the boundary value $q_b$ constantly in $r$. Its flow derivative
remains positive in a collar by \eqref{eq:tube} and
\eqref{eq:angular-speed}. Replace $q$ there by
$q_b+\beta(r/\eps)d$, where $d=o(1)$ is the small real lift of
$q-q_b$ and $\beta$ is a smooth cutoff from zero on $[0,1]$ to
one on $[2,\infty)$. The derivative is a convex combination of
the two positive derivatives plus
$d\beta'(r/\eps)\dot r/\eps=o(1)$ since $\dot r=O(r)$.
For small $\eps$ this gives \eqref{eq:speed} in the same class.

For primitive $[\chi]$ take $q_1=\chi$.
The boundary phase is still the average in \eqref{eq:averaged-phase}.
If $q_1$ has positive angular derivative there, so does $q_b$,
since the ray maps preserve orientation. Any flow symmetry
preserving $r$ and translating $t,\theta$ in the collars commutes
with the collar adjustment. If it adds a constant to $q_1$, it
therefore adds the same constant to $q$.
\end{proof}

\subsection{Fibers, return times and boundary indices}\label{subsec:return}
\begin{lemma}[The section and its suspension]\label{lem:suspension}
Any primitive $C^1$ phase $q$ satisfying \eqref{eq:speed} gives
the fibration and return map of \Prop{section}, with
\begin{equation}\label{eq:tau-bounds}
           \taumin=1/c_1\le\tau\le1/c_0=\taumax .
\end{equation}
On each boundary torus $f$ permutes the fiber components cyclically.
\end{lemma}
\begin{proof}
By \eqref{eq:speed}, the increment $s\mapsto\Delta_s q(z)$ increases
strictly onto $\R$, so its inverse $\sigma(z,a)$ is jointly
continuous by uniqueness and satisfies $|\sigma(z,a)|\le |a|/c_0$.
By the cocycle law, $H^az=\liftflow^{\sigma(z,a)}z$ defines a
continuous flow advancing the phase by $a$, which trivializes $q$
over short arcs and yields $f=H^1$ and $\tau(z)=\sigma(z,1)$ on $S$,
giving \eqref{eq:tau-bounds}.

Since the field is tangent to the boundary, \eqref{eq:speed}
makes $q$ a submersion there as well. Thus $S$ is a compact $C^1$
surface, oriented by transversality and by $\dd\alpha$ in its
interior. Near each boundary point, short flow segments identify
its germ homeomorphically with the half-disk at fixed $t$ in
\eqref{eq:tube}, parametrized by angle and nonnegative radius.
Indeed, both $t$ and a lift of $q$ have speed bounded below by a
positive constant there, giving continuous hitting times in both
directions.

The map $(z,a)\mapsto H^az$ identifies the compact mapping torus
of $f$ with $M_Q$ by a continuous bijection. Thus $f$ cycles the
components of $S$ by connectedness, and likewise on each boundary
torus. By primitivity take a loop $\gamma$ based at $z\in S$ with
a lift $a$ of $q\circ\gamma$ from $0$ to $1$. The path
$t\mapsto H^{-a(t)}\gamma(t)$ in $S$ joins $z$ to $f^{-1}z$.
Hence $S$ has only one component.

On $\pageint$ the implicit function theorem applied to
$\Delta_s q(z)=\pm1$ gives $C^1$ regularity of $\tau,f,f^{-1}$.
Since $f(z)=\flow^{\tau(z)}z$, the calculation in the proof of
Lemma~\ref{lem:transverse} applies at every interior point and gives
both pullback identities in \eqref{eq:exact}. Thus $f$ preserves
orientation in the interior and hence on all of $S$.

The map $(z,s)\mapsto\flow^s z$ from $z\in\pageint$, $0<s<\tau(z)$
to $U\setminus\pageint$ is a $C^1$ diffeomorphism. The last
intersection in backward time is unique by strict increase of the
phase lift, and transversality gives a local $C^1$ inverse.
The pullbacks of $\alpha$ and $\dd\alpha$ are
$\dd s+\beta$ and $\omega$, respectively, by flow invariance.
Since the link and the interior section have zero three-dimensional
volume, change of variables gives
\begin{equation}\label{eq:section-volume}
 0<\int_{\sphere}\alpha\wedge\dd\alpha
       =\int_{\pageint}\tau\,\omega<\infty .
\end{equation}
The time bounds give \eqref{eq:exact}. Extending area by zero on
the boundary gives a finite invariant nonatomic measure of full
support since every relatively open nonempty set meets $\pageint$.
\end{proof}

\begin{lemma}[Indices on the original boundary]\label{lem:edge-index}
For any such phase the boundary indices are as in \Prop{section}.
Over a hyperbolic core of period $T$, let $m_0=1$ for positive
and $m_0=2$ for negative multipliers. There are $2/m_0$ stable
cycles, each of least period $m_0(p+b\rho(F_T))$, where $p,b$ are the
longitudinal and meridional degrees of $q$ in the chosen frame.
\end{lemma}
\begin{proof}
Fix a core of period $T$. A periodic point on its boundary must lie
on a closed trajectory of the direction flow, so some positive
power of the transverse return preserves the oriented ray.
The normal quotient return is conjugate to the contact return by
projection along $\Reeb$. In the elliptic case \eqref{eq:nd}
excludes all roots of unity, so no power has a real eigenvalue.
In the hyperbolic case each eigenray first closes after $m_0$
circuits, giving $2/m_0$ stable and $2/m_0$ unstable trajectories.
On each such trajectory the phase gains a positive integer number of turns,
equal to the least period of its return cycle. Since $q-pt-b\theta$
has a bounded real lift on the torus, repetition and the angular
estimate in \eqref{eq:torus-mean} give this integer as
$m_0(p+b\rho(F_T))$.

To compute the boundary index we move from the fiber to a half-disk
at fixed longitude. In these coordinates we can use the derivative
of the disk return before blow-up.

Suppose $f^n z=z$ on this torus, $n\ge1$. The elapsed time is
$mT$ for some $m\in m_0\N$. Let $P_m$ be the return to the
half-disk of Lemma~\ref{lem:suspension} after $m$ longitudinal
circuits. Its return time $L(w)$ is continuous with $L(z)=mT$ by
\eqref{eq:tube} and continuous dependence on this fixed time interval.
Write the local homeomorphism from the half-disk to the fiber as
$h(w)=\liftflow^{a(w)}w$, with $a$ continuous and $a(z)=0$.
The flow carries $h(w)$ to $h(P_mw)$ in time $L(w)+a(P_mw)-a(w)$,
which is positive near $z$. Since both endpoints lie in the fiber,
the phase increment is integer-valued. By continuity it equals its
value $n$ at $z$. Strict increase of the lifted phase therefore
gives $f^n h=hP_m$ as germs.

Before blowing up, the return through $m$ circuits is a $C^1$ disk
map $P$ fixing the origin by Lemma~\ref{lem:transverse}. Its
derivative $M=DP(0)$ has determinant one by the same lemma.
For positive radius $P_m$ is the polar form of $P$, and by
continuity its boundary action is induced by $M$. Take angular
coordinate $x$ in radians about the fixed unit vector $e(0)$ and
radius $y\ge0$. Write $Me(0)=a_0e(0)$, where $a_0>0$ and
$a_0\ne1$. For a negative hyperbolic core $m$ must be even.
In these coordinates $P_m=(F,G)$ satisfies
\begin{equation}\label{eq:half-model}
 G(x,y)=y\big(|Me(x)|+o(1)\big),\qquad
 F(x,0)=a_0^{-2}x+o(|x|).
\end{equation}
The first error is uniform near the ray by differentiability of
$P$ at zero. For the second, the angular derivative of $Me(x)$
at zero is $\det(Me(0),Me'(0))/|Me(0)|^2=a_0^{-2}$.
In particular, the radial displacement has a fixed nonzero sign
for $y>0$ sufficiently close to the point, and the boundary fixed
point is isolated.

By conjugacy and the retraction definition of the local index
\cite[(1.8), Definition~(2.3) and Remark~(2.4)]{Dold}, we compute the
degree of $(x,y)-(F(x,y_+),G(x,y_+))$ with $y_+=\max(y,0)$.
First deform $G(x,y_+)$ linearly to $a_0y_+$, so that the radial
displacement retains its strict sign for $y>0$ by
\eqref{eq:half-model} and equals $y$ for $y<0$; then deform
$F(x,y_+)$ to $a_0^{-2}x$, preserving the sign of the angular
displacement for small $x\ne0$ on $y=0$. The origin remains isolated
throughout, and the final map $((1-a_0^{-2})x,y-a_0y_+)$ has degree
$-1$ for $a_0<1$ (where only its first coordinate reverses
orientation) and degree zero for $a_0>1$ (where its second coordinate
is nonpositive), without requiring any radial derivative of the
angular map at the boundary.
\end{proof}

\begin{proof}[Proof of \Prop{section}]
For the link $Q$ of \Prop{local-limit}, Lemmas~\ref{lem:collision}--%
\ref{lem:means} supply a phase $q_0$ with uniformly positive means;
applying Lemma~\ref{lem:positive-phase} to $\chi=q_0$, followed by
Lemmas~\ref{lem:suspension} and~\ref{lem:edge-index}, completes the
proof.
\end{proof}


\section{Periodic cycles of the return map}\label{sec:surface}
We now count orbits by the number of returns to the section of
\Prop{section}. By Lemma~\ref{lem:cycles}, simple orbits $\gamma$
off $Q$ correspond bijectively to interior cycles of $f$. If the
cycle through $x$ has least period $n_\gamma$, then
\begin{equation}\label{eq:time}
 n_\gamma\taumin\le\period{\gamma}
   =\sum_{j=0}^{n_\gamma-1}\tau(f^jx)\le n_\gamma\taumax ,
 \qquad Df^{n_\gamma}(x)\ \text{conjugate to }\returnmatrix{\gamma}.
\end{equation}

\begin{proposition}[Alternatives for the count]\label{prop:surface}
Let $S$ be the section of \Prop{section}. If $\orbits$ is finite,
it consists of two irrationally elliptic orbits. If $\orbits$ is
infinite, then either $\Ntot(T)\ge e^{\delta T}$ for some
$\delta>0$ and all sufficiently large $T$, or
$\min\{X(T),Y(T)\}\ge cT^2$ for some $c>0$ and all sufficiently
large $T$.
\end{proposition}

A pseudo-Anosov piece forces exponential growth of the total
count. In the multitwist case we find cycles of each sign on an
annular cover for a power of $f$. To recover both signs for $f$
itself, we first separate the contributions of different least
periods to the Lefschetz numbers. The resulting formula will
also compare growth rates in \Sec{growth} and recover the
Alexander polynomial in \Sec{alex}.

\subsection{The index formula on a return page}\label{subsec:surface-indices}
On a compact connected page with nonempty boundary write
$A_f=f_*|_{H_1(S;\Q)}$. Let $e_n,p_n,h_n$ count elliptic, positive
hyperbolic and negative hyperbolic interior cycles of least period
$n$. Put $o_n=e_n+h_n$ and let $s_n$ count stable boundary cycles
of least period $n$. Extend the counts by zero at nonintegral indices.
To extract the contribution of cycles of least period $n$ from the
Lefschetz numbers, we must correct for the sign change on even
traversals of negative hyperbolic cycles. This gives the term
$h_{n/2}$ below.

\begin{lemma}[Index inversion]\label{lem:surface-inversion}
Suppose $f$ preserves orientation, every iterate has finitely many
fixed points, and the three types above exhaust the interior cycles.
Assume the index rules of Lemmas~\ref{lem:parity}
and~\ref{lem:edge-index}, with only finitely many periodic boundary
points. Then
\begin{equation}\label{eq:surface-balance}
 o_n-p_n-h_{n/2}=s_n+c_n(A_f),\qquad
 c_n(A_f)=\frac1n\sum_{j\mid n}\mu_{\rm M}(n/j)L(f^j).
\end{equation}
Equivalently, as formal power series,
\[
 \prod_{n\ge1}(1-t^n)^{p_n-e_n+s_n}(1+t^n)^{h_n}
          =\frac{\det(I-tA_f)}{1-t}.
\]
Here $s_n$ has finite support and $c_n(A_f)=O(e^{an})$ for some
$a>0$. If a positive power of $A_f$ is unipotent, then $c_n(A_f)$
also has finite support.
\end{lemma}

\begin{proof}
In the Lefschetz formula \cite[Theorem~(4.1)]{Dold}, a negative
hyperbolic $n$-cycle contributes $-n$ in place of $+n$ on even
traversals. Each fixed stable boundary point contributes $-1$
and each unstable one zero. Thus
\begin{equation}\label{eq:surface-lefschetz}
 L(f^\ell)=\sum_{n\mid\ell}n(o_n-p_n-s_n)-2\sum_{2n\mid\ell}n h_n
          =\sum_{n\mid\ell}n(o_n-p_n-s_n-h_{n/2}),
\end{equation}
where the second equality substitutes $d=2n$ with $h_{d/2}=0$ for
odd $d$. Since $L(f^\ell)=1-\tr A_f^\ell$, divisor inversion gives
\eqref{eq:surface-balance}. Taking formal logarithms and using
$1+t^n=(1-t^{2n})/(1-t^n)$ together with
$\log\det(I-tA_f)=-\sum_{\ell\ge1}\tr(A_f^\ell)t^\ell/\ell$, we
recover \eqref{eq:surface-lefschetz} from the coefficients of
$t^\ell/\ell$; the interior factors are the local Lefschetz zeta
factors of \cite[Lemma~3.15]{Spano}.

The traces grow at most exponentially, and if a positive power of
$A_f$ is unipotent, then $|L(f^\ell)|\le C_0=1+\dim H_1(S;\Q)$.
Pairing divisors about $\sqrt n$ then yields $|c_n(A_f)|\le2C_0/\sqrt n$,
so this integer vanishes for all $n>4C_0^2$.
\end{proof}

\subsection{The finite case}\label{subsec:surface-cases}
Collapse the boundary circles of $S$ to separate points $B$ in a
closed surface $\overline S$ of genus $g$. Write $x\mapsto\bar x$
for the quotient and $\overline f$ for the induced orientation-preserving
homeomorphism. By Lemma~\ref{lem:suspension} the normalized interior
area induces an invariant nonatomic probability $\mu$ of full support,
so $\overline f$ is nonwandering. For each $j\ge1$,
$\Fix(\overline f^j)$ and $\Fix(f^j)$ are finite by \eqref{eq:time}
and Lemmas~\ref{lem:counts} and~\ref{lem:edge-index}. Put
$\tau_j(x)=\sum_{a=0}^{j-1}\tau(f^a x)$.

\begin{lemma}[Vanishing of the mean displacement]\label{lem:surface-flux}
Let $I_v$, $0\le v\le1$, be an isotopy from the identity of
$\overline S$ to $\overline f^m$, $m\ge1$, fixing $B$ pointwise
throughout. The rotation vector of $\mu$ for this isotopy is zero.
\end{lemma}

\begin{proof}
Represent an integral cohomology class by
$\theta:\overline S\to\T$, constant near each point of $B$ and smooth
on $\pageint$ in a compatible smoothing. Indeed, one can first deform
a representative to be constant on small disks by real lifts,
then smooth relative to smaller disks. Put $\sigma=\theta^*\dd s$
with $s$ in turns. The real increment $\Delta(\bar x)$ of
$\theta(I_v\bar x)$ is continuous by homotopy lifting. It vanishes
near $B$ by compactness of the isotopy interval. On the interior
it is locally a difference of lifts up to an integer, so is $C^1$
with $\dd\Delta=F^*\sigma-\sigma$ for $F=f^m$.

All integrands below have compact support in $\pageint$. By Stokes'
theorem, \eqref{eq:exact} and change of variables,
\begin{equation}\label{eq:mean-section}
\begin{aligned}
 \int\Delta\,\omega
 &=\int\beta\wedge\dd\Delta
   =\int\beta\wedge(F^*\sigma-\sigma)\\
 &=-\int\dd\tau_m\wedge F^*\sigma
   =-\int\dd(\tau_m\circ F^{-1})\wedge\sigma=0 .
\end{aligned}
\end{equation}
For the first equality approximate $i$ in $C^1$ near the support
of $\Delta$ by smooth maps into $\sphere$ (smooth in charts and
project radially). Stokes' formula for their pullbacks of $\alpha$
passes to the limit since the pullbacks of $\dd\alpha$ converge
uniformly. The second line uses $F^*\beta=\beta+\dd\tau_m$ and
$\dd\sigma=0$. After area normalization this gives zero pairing
with every integral class \cite[pp.~86--88]{LeCalvezICM}, hence
zero rotation vector.
\end{proof}

\begin{lemma}[Finitely many cycles]\label{lem:surface-finite}
If $\orbits$ is finite, exactly two simple orbits occur and both are
irrationally elliptic.
\end{lemma}

\begin{proof}
The periodic set of $\overline f$ is finite and contains $B$.
If $g\ge1$, then by \cite[Theorems~1.2(4) and~1.3(2)]{LeCalvez}
some power $\overline f^m$ fixes all periodic points and is isotopic
to the identity relative to them, since the other alternatives have
unbounded periods or no periodic points. Because this isotopy fixes
$B$, its rotation vector vanishes by Lemma~\ref{lem:surface-flux}
(also in genus one); as the endpoint preserves $\mu$ of full support
and has only finitely many fixed points, it is Hamiltonian in the
sense of \cite[Section~5]{LeCalvezICM} and distinct from the
identity, contradicting Theorem~5.1(i) there, which guarantees
arbitrarily large least periods.

On the sphere only an irrational pseudo-rotation remains by
\cite[Theorem~1.1]{LeCalvez} (a rational rotation is periodic
everywhere), so there are exactly two periodic points, both fixed.
By Lemma~\ref{lem:suspension} the boundary circles over each core
are cycled, so each core accounts for one of these points and any
remaining point gives an interior fixed point, yielding exactly two
simple orbits.

Take $\ell$ even and divisible by all boundary periods. Since $S$
has genus zero and each boundary circle is preserved with its
orientation, $L(f^\ell)=2-|B|$. Each of the $2-|B|$ interior fixed
points has index at most one (with equality only for an elliptic
orbit, since $\ell$ is even), whereas the boundary contributions are
nonpositive and strictly negative over each hyperbolic core. Thus
\eqref{eq:surface-lefschetz} forces equality throughout, so both
orbits are elliptic and \eqref{eq:nd} gives irrationality.
\end{proof}

\subsection{A finite marking in the infinite case}\label{subsec:marking}
Suppose now that $\orbits$ is infinite. Following
\cite[Sections~10--11]{Peng}, we mark finitely many cycles to
rule out a periodic mapping class. The marking will force a
suitable iterate to fix more than $2g+2$ marked points and still
permute some of the others nontrivially.

Choose a finite union $A_0$ of $\overline f$-cycles containing
$B$ with $|A_0|>2g+2$. Let $m$ be a common multiple of their
periods. Since $\Fix(\overline f^m)$ is finite, we can adjoin
an $\overline f$-cycle on which $\overline f^m$ has no fixed
point. Denote the enlarged invariant set by $A$.

Blow up the points of $A\setminus B$ in $\pageint$ to circles of
oriented rays, retaining all the original boundary circles. This gives
a compact surface $S_A$ with $|A|$ boundary components and
$\chi(S_A)=2-2g-|A|<0$. The map $f$ extends to a homeomorphism $f_A$.
Indeed, in charts centered at a marked point and its image, the
limiting map on unit vectors is $v\mapsto Df(v)/|Df(v)|$. The
same argument applies to the inverse. In particular
\[
       \interior{S_A}=\overline S\setminus A
              \ \cong\ \pageint\setminus(A\setminus B).
\]
We allow isotopies to move points along the boundary. The permutation of
boundary components is constant
during such an isotopy. From here on $k$ denotes the exponent
in a power of $f_A$.

\begin{lemma}[Choice of a power]\label{lem:surface-power}
For some positive multiple $k$ of $m$, the map $h=f_A^k$ is isotopic
to a representative of one of the following two types. The
representative preserves every piece, each side of every reducing
annulus and every boundary component. It is the identity on the
periodic pieces and fixes all boundary prongs of the pseudo-Anosov pieces.
\begin{enumerate}
\item At least one component of the complement of the reducing
annuli, possibly the whole surface, carries a pseudo-Anosov map.
\item The representative is a product of nonzero integral powers of
Dehn twists along a nonempty family of pairwise disjoint,
nonparallel, essential nonperipheral curves.
\end{enumerate}
The first case allows other pseudo-Anosov components as well as
twists in reducing annuli.
\end{lemma}

\begin{proof}
A periodic representative of $f_A^m$ would be nontrivial by its
boundary permutation. Such a representative is an isometry for a
hyperbolic metric with geodesic boundary \cite[Section~1]{JG}.
It acts by a nontrivial rotation at any interior fixed point and on
each invariant boundary circle, since an isometry fixing a point
with identity differential is the identity. The rotation on a
boundary circle extends with constant angle along the normal collar.
After collapse all fixed points have index $+1$, and at least
$|A_0|$ points are fixed. This contradicts the Lefschetz bound
$2+2g$ on the closed surface, since a periodic map has all its
homology eigenvalues on the unit circle.

Use the Nielsen--Thurston form of $f_A^m$ in
\cite[Section~3.1, p.~171]{Jiang}. Take a common power of the model
that preserves each piece, boundary component, reducing annulus and
side, acts as the identity on periodic pieces and fixes the boundary
prongs of every pseudo-Anosov piece. If a pseudo-Anosov piece occurs, this
gives the first case with its classical model. Otherwise the
representative can be chosen so this power acts by integral twists
on the annuli. Indeed, the standard annular first returns with
periodic boundary action are rational twists or flip-twists
\cite[Section~3.1]{JG}. After a common power fixing each end
pointwise they are $(s,t)\mapsto(s+r_i t,t)$ in annular coordinates,
$r_i\in\Z$. If all $r_i$ vanished, the original representative
would be periodic. Discard zero twists. The remaining curves have
the stated properties since the complementary pieces have negative
Euler characteristic.
\end{proof}

\subsection{A pseudo-Anosov component}\label{subsec:pseudo}
In the first case of Lemma~\ref{lem:surface-power} we count regular
fixed points on a pseudo-Anosov component of the model. To obtain the
estimate for every large iterate, we pass to the orientation cover
when necessary so that the homological trace has a single
dominant term of modulus $\lambda^n$ for the $n$th iterate. We then use
Nielsen classes to transfer the count to the actual return map on
the whole surface.

\begin{lemma}[Regular fixed points of the model]\label{lem:surface-model}
Let $a$ be the classical pseudo-Anosov map on the chosen component
and $\lambda>1$ its stretch factor. For every sufficiently large
integer $n$, the map $a^n$ has at least $\lambda^n/4-O(1)$ regular
interior fixed points, each of index $+1$ or $-1$.
\end{lemma}

\begin{proof}
Collapse the boundary circles to marked points as in
\cite[Section~2.1]{JG}, allowing one-prong singularities there.
The transverse measures give charts with changes $z\mapsto\pm z+c$
off the singularities. If the horizontal foliation is orientable,
choose an orientation. Otherwise take the connected double cover of
local horizontal orientations. Around a $p$-prong singularity the
orientation reverses precisely when $p$ is odd. In the completed
cover the singularity lifts to one point of cone angle $2p\pi$ if
$p$ is odd and to two points of cone angle $p\pi$ each if $p$ is even.
In particular, the lifts of one-prong singularities are regular.
This description also applies to a sphere, beyond the positive-genus assumption in
\cite[Construction~2.1]{LT}.

The resulting closed translation surface $\widetilde M$ has genus
at least one by Gauss--Bonnet, since all cone angles are multiples
of $2\pi$. Use the collapsed map itself in the orientable case and
its action on local orientations otherwise. The latter lift extends
over the completed ends by permutation of the punctures, and the
affine charts extend the map over newly regular points. Forgetting
the marks gives a map $\widetilde a$ with orientable foliations and
stretch factor $\lambda$. In genus at least two,
\cite[Theorem~2.2]{LT} gives a simple real eigenvalue $\rho$ of
$\widetilde a_*$ on $H_1(\widetilde M;\R)$ of modulus $\lambda$,
strictly dominating the others. In genus one the surface is flat
by Gauss--Bonnet and the affine torus map has homology eigenvalues
$\rho=\pm\lambda$ and $\rho^{-1}$. Thus for all large $n$,
\[
 |L(\widetilde a^n)|=|2-\tr(\widetilde a_*^n)|
            =|-\rho^n+o(\lambda^n)|\ge \lambda^n/2 .
\]
Each regular fixed point has index $\pm1$ by the affine model.
At fixed singularities the index is $1$ or $1$ minus the prong
number \cite[Proposition~2.6]{LT}. Removing singularities and
preimages of marks therefore leaves at least $\lambda^n/2-O(1)$
regular fixed points. Projecting by a local homeomorphism of
degree at most two proves the claim.
\end{proof}

\begin{lemma}[Transfer to the return map]\label{lem:surface-nielsen}
Suppose $f_A^k$ is isotopic to a representative with a pseudo-Anosov
component of stretch factor $\lambda>1$ as in
Lemma~\ref{lem:surface-power}.
For all large $n$, $f^{kn}$ has at least $c_0\lambda^n$ interior
fixed points, hence $f$ has at least $c\lambda^n/n$ distinct
interior cycles of least length at most $kn$, for some $c_0,c>0$.
The same bounds hold on the unmarked page if $f^k$ itself
satisfies the stated pseudo-Anosov component hypothesis.
Consequently $\Ntot(T)\ge e^{\delta T}$ for every
$0<\delta<(\log\lambda)/(k\taumax)$ and all sufficiently large $T$.
\end{lemma}

\begin{proof}
Two fixed points are Nielsen equivalent if a path joining them
is homotopic to its image with endpoints fixed. The number of
classes of nonzero index is homotopy invariant
\cite[Section~1.1]{Jiang}. For each fixed $n$, put the $n$th power of our
model in standard form on $S_A$ (the isotopy support may depend on
$n$). The changes on pseudo-Anosov pieces
preserve interior fixed points \cite[Section~2.2]{JG}. Take their
supports near the singularities and boundary circles disjoint from
the finitely many regular points just counted. Extend the boundary
isotopies over the reducing annuli by collars. Since boundary prongs
are fixed, the standardized action fixes both ends pointwise.
Use integral twists on the annuli, taking the identity for zero
twist and otherwise a strictly monotone profile flat at the ends
\cite[p.~79 and Remark~1 following Lemma~3.1]{JG}.

Every fixed point class of this standard map is connected
\cite[Corollary~3.5]{JG}. Each isolated regular fixed point therefore
forms a class of its own with nonzero index. By homotopy invariance,
$h^n$ has at least $\lambda^n/4-O(1)$ classes of nonzero index.
We may lose at most one class per boundary circle when we restrict
to the interior. Indeed, on an invariant circle with a fixed point,
choose a lift of the circle map fixing a lift of that point. It
preserves the interval to the next lift and fixes every lift of a
fixed point in that interval. Paths there are homotopic to their
images relative to their endpoints.

Each remaining class supplies a different interior fixed point of
$f^{kn}$. A single original cycle accounts for at most $kn$ such
points and has Reeb period at most $kn\taumax$ by \eqref{eq:time}.
The same argument applies on a page without extra markings.
Taking $n=\floor*{T/(k\taumax)}$ gives
\[
            \Ntot(T)\ge\frac{\lambda^n/4-O(1)}{kn}.
\]
The logarithm of the right side is
$T(\log\lambda)/(k\taumax)-O(\log T)$, as required.
\end{proof}

\subsection{The annular cover of a twist curve}\label{subsec:annular}
In the second case of Lemma~\ref{lem:surface-power}, write
$R_*=\sum_i|r_i|$ for the sum of the absolute twist exponents.
Fix one twist curve with exponent $r\ne0$. Its sign depends on
the deck generator and the ordering of the two sides. Following
\cite[Sections~10.3--10.4]{Peng}, we pass to the annular cover
associated with this curve. For a suitable lift the two boundary
rotation numbers are $0$ and $r$. Each reduced fraction strictly
between them will give cycles of both index signs. We must also check
that projection to $S_A$ preserves their least periods and keeps
the cycles from different fractions and twist curves distinct.

\begin{lemma}[The two boundary translations]\label{lem:surface-annulus}
Let $U$ be the universal cover of $S_A$. It has a compactification
by ideal points to a closed disk $\mathcal D$. There are a primitive
deck transformation $D_0$ with endpoints $u,v$ and a lift $H$ of $h$
extending to $\mathcal D$ such that
\begin{equation}\label{eq:axis-translations}
 HD_0=D_0H,\qquad Hx_0=x_0,\qquad Hx_1=D_0^r x_1 .
\end{equation}
Here $x_0,x_1$ lie on opposite open arcs of
$\partial\mathcal D\setminus\{u,v\}$. The quotient
\[
         \mathcal A=(\mathcal D\setminus\{u,v\})/\langle D_0\rangle
\]
is a closed annulus. Its interior covers $\interior{S_A}$, and $H$
induces an orientation-preserving homeomorphism $\widehat h$
preserving each boundary circle.
\end{lemma}

\begin{proof}
Give $S_A$ a hyperbolic metric with geodesic boundary. Represent the
twist curves by disjoint geodesics and choose small, pairwise
disjoint collars around them.
In the hyperbolic plane covering the double of $S_A$, a lift of one
half is a closed convex domain bounded by lifts of boundary geodesics.
Since this domain is simply connected, we may identify it with
$U$. Its closure $\mathcal D$ in the closed Klein disk is a compact
convex disk
with nonempty interior. Its boundary consists of the original boundary
lines and the ideal points in the closure. Interior points of
$\mathcal D$ are exactly interior points of $U$.

A lift of the chosen geodesic is an axis with endpoints $u,v$.
No deck transformation can exchange the ends of the axis, since
it would then have a fixed point on the axis. The signed translation
distances of the elements of the axis stabilizer form a discrete
nonzero subgroup of $\R$,
and translation distance determines an orientation-preserving
isometry preserving the two ends individually. The stabilizer is
therefore infinite cyclic with generator $D_0$. One circuit of the
embedded geodesic generates it, since its lift is a component of
the inverse image of that circle. To describe the quotient, place
the endpoints of the axis at $0,\infty$ in the upper half-plane
so that $D_0 z=bz$, $b>1$.
The geodesics $|z|=s$, $s>0$, cut the disk in crosscuts through
the axis, with endpoints on opposite arcs. The closed region between
the cuts $s=1,b$ is a topological rectangle and its translates tile
$\mathcal D\setminus\{u,v\}$. Identifying the two cuts gives the
annulus, with interior covering $\interior{S_A}$.

Lift the model multitwist supported in the collars to be the
identity on the complementary region adjacent to one side of
the lifted collar. The lift is a single deck map on each connected
complementary region, thus $D_0^r$ across the strip by the twist
formula. It commutes with $D_0$ by uniqueness on the first region,
which $D_0$ preserves.

Each adjacent region has an ideal point other than $u,v$ on its
own side. Indeed, before removing collars each lifted cut piece
is convex and its stabilizer is the fundamental group of the
corresponding piece downstairs, which is noncyclic by negative Euler
characteristic; some element therefore carries the axis to a different
lift with at least one new endpoint in the closure of the piece.
Retraction off the collars moves points a bounded distance and hence
preserves ideal limits, also when both sides project to the same
component.

Lift an isotopy from the model to $h$, starting at the chosen lift;
by uniqueness of homotopy lifting, the maps in this lifted isotopy
commute with $D_0$ throughout. To control the ideal boundary, double
the maps and the isotopy along the geodesic boundary to obtain a
closed surface of genus at least two, where lifts of homeomorphisms
to the plane extend to the ideal circle and a lifted isotopy has
constant action there \cite[Section~2.2]{LeCalvez}. Choosing the lift
of the doubled model agreeing on $U$ with our lift, its continuation
preserves $U$ because the isotopy preserves the chosen half, and
restricting to $\mathcal D$ gives the asserted extension for $H$.
The two ideal points constructed above retain the actions in
\eqref{eq:axis-translations} (no agreement on the finite boundary
lines is needed), while commutation fixes both axis endpoints
individually and orientation preservation preserves the two open arcs.
\end{proof}

\begin{lemma}[Intersection and rational rotation]\label{lem:surface-rotation}
For every reduced $p/q$ strictly between $0$ and $r$, with $q>0$,
there exists $z\in\interior{\mathcal D}$ such that
\begin{equation}\label{eq:surface-rational}
                  H^q z=D_0^p z .
\end{equation}
The map $G=D_0^{-p}H^q$ fixes precisely $u,v$ on
$\partial\mathcal D$.
\end{lemma}

\begin{proof}
Give the open annulus the $C^1$ structure lifted by the projection
$\pi:\interior{\mathcal A}\to\interior{S_A}\subset\pageint$.
By \eqref{eq:exact},
\begin{equation}\label{eq:annular-exact}
       \widehat h^*\pi^*\beta-\pi^*\beta=\dd(\tau_k\circ\pi).
\end{equation}
Suppose an essential simple loop $C$ misses its image. Let $V$
be the component of $\interior{\mathcal A}\setminus C$ containing
$\widehat h^{-1}C$. Since $\widehat h$ preserves both ends,
$\widehat h^{-1}(\overline V)\subset V$, with closure in the open
annulus. In a compatible smoothing choose a smooth function
$0\le\chi\le1$ equal to zero on $\widehat h^{-1}(\overline V)$
and one outside $V$. Wherever $\chi>0$ we have
$\chi\circ\widehat h=1$. Thus $\Delta=\chi\circ\widehat h-\chi$
is nonnegative and equals one on $\widehat h^{-1}C$.
Both $\Delta$ and $\dd\chi$ have compact support. The calculation
in \eqref{eq:mean-section} with $\sigma=\dd\chi$ and
\eqref{eq:annular-exact} now gives
\[
 0<\int\Delta\,\pi^*\omega
   =-\int\dd\big((\tau_k\circ\pi)\circ\widehat h^{-1}\big)
         \wedge\dd\chi=0,
\]
a contradiction.

The annulus map is isotopic to the identity with free boundary.
The projections of $x_0,x_1$ give invariant Dirac masses of
rotation numbers $0,r$ relative to $H$. The intersection property
just proved therefore gives \eqref{eq:surface-rational} by
\cite[Theorem~2.4]{LeCalvez}. On the open arc through $x_i$, use
coordinates in which $D_0$ translates by one. With $r_0=0,r_1=r$,
$G$ translates every integral translate of $x_i$ by the nonzero
integer $qr_i-p$. Since $G$ is increasing, it has no fixed point
on either arc. Both endpoints are fixed, and the periodic point in
the annulus must be interior.
\end{proof}

\begin{lemma}[Both index signs]\label{lem:surface-projection}
For every integer $q>1$ and each $\epsilon\in\{-1,1\}$, there are
at least $R_*\phi(q)$ interior $h$-cycles of least period $q$ whose
fixed point index for $h^q$ is $\epsilon$ at each point. Here $\phi$
is Euler's totient function.
\end{lemma}

\begin{proof}
Fix a reduced fraction as in Lemma~\ref{lem:surface-rotation}.
Choose strip coordinates on $\mathcal D\setminus\{u,v\}$ with
$D_0(x,y)=(x+1,y)$. As $G=D_0^{-p}H^q$ commutes with $D_0$, the
displacement $z-Gz$ descends to a continuous map
$\mathcal A\to\R^2$. On each boundary circle it lies in a horizontal
open ray, so the boundary winding and hence the total degree at
zero vanish. In an oriented strip chart the local degree at a zero
is the fixed point index of $G$ there. By local conjugacy through
the covering projection this is the index of $h^q$ at the projected
point. By \eqref{eq:nd} the zeros are isolated with indices $\pm1$,
hence finite by compactness. There is at least one by
Lemma~\ref{lem:surface-rotation}, so both signs occur.

We check separation and least periods together, as in
\cite[Section~10.4]{Peng} and \cite[Lemma~5.3]{FH}. Fix one axis
and lift $H$ for each twist curve. For fixed $q$, the interior
fixed sets of the maps $G$, each taken modulo its $D_0$, project
injectively to pairwise disjoint subsets of $S_A$. Indeed, if
$G_i z_i=z_i$ and $z_2=Ez_1$ for a deck transformation $E$, then
$EG_1E^{-1}=G_2$ by uniqueness of lifts of $h^q$. The boundary
fixed sets show that $E$ carries the first axis to the second.
Thus the twist curve is the same, $E$ belongs to the stabilizer
$\langle D_0\rangle$, and the two fractions agree.

Each projected set is $h$-invariant since $H$ commutes with $G$.
If a point has least period $d\mid q$, injectivity gives
$H^dz=D_0^sz$, whence $p=sq/d$ and coprimality forces $d=q$.
The index is constant along the cycle, and since each of the $|r|$
unit intervals between $0$ and $r$ contains $\phi(q)$ reduced
fractions of denominator $q>1$, summing over the twist curves yields
the claim.
\end{proof}

\subsection{From the power to the original map}\label{subsec:odd}
The annulus argument counts cycles of $h=f_A^k$. An orbit of $f$
can split into several cycles under the power, and a negative
hyperbolic orbit can change index sign. To account for both
effects we use \eqref{eq:surface-balance} on the original page.

In the multitwist case the twists on $H_1(S_A;\Q)$ add maps
$N_i(w)=\pm r_i(w\cdot[c_i])[c_i]$. Disjointness gives $N_iN_j=0$
for all $i,j$, so $(h_*-I)^2=0$. Blowing down induces an
equivariant surjection onto $H_1(S;\Q)$, since cycles can avoid a
finite set. Thus $(A_f^k-I)^2=0$ on the original page.
By Lemma~\ref{lem:surface-inversion} the right side of
\eqref{eq:surface-balance} vanishes for all $n\ge n_0$ for some
$n_0\ge2$. Count all original interior cycles, including the marked
ones, grouped by their least period under $f^k$. Put
\begin{equation}\label{eq:denominator-groups}
 \mathcal I_q=\{n\ge1:n/\gcd(n,k)=q\},\qquad
 \widehat P_q=\sum_{n\in\mathcal I_q}p_n,\qquad
 \widehat O_q=\sum_{n\in\mathcal I_q}o_n .
\end{equation}

\begin{lemma}[Growth by least denominator]\label{lem:surface-sum}
For $q\ge n_0$ one has
\begin{equation}\label{eq:odd-count}
 \min\{\widehat P_q,\widehat O_q\}\ge R_*\phi(q)/k,\qquad
 \liminf_{T\to\infty}\frac{\min\{X(T),Y(T)\}}{T^2}
     \ge\frac{3R_*}{\pi^2 k^3\taumax^2}.
\end{equation}
\end{lemma}

\begin{proof}
Put $d_n=\gcd(n,k)$ and $q_n=n/d_n$. An $n$-cycle of $f$ splits
into $d_n\le k$ cycles of $f^k$ of length $q_n$, with return
raised to the power $k/d_n$. Since $n\ge q$ in $\mathcal I_q$,
summing \eqref{eq:surface-balance} for $q\ge n_0$ gives
\[
 \widehat P_q=\widehat O_q-\sum_{q_{2n}=q}h_n\le\widehat O_q,
 \qquad q_{2n}=\frac{2q_n}{\gcd(2,k/d_n)} .
\]
For odd $q$, the condition $q_{2n}=q$ means that $q_n=q$ and
$k/d_n$ is even. The sum therefore removes from $\widehat O_q$
exactly the negative hyperbolic cycles whose index changes sign.
Consequently the number of original cycles in this group with
positive index for $f^{kq}$ equals $\widehat P_q$.

For even $q$, coprimality of $q_n$ and $k/d_n$ forces $k/d_n$
to be odd throughout the group. No sign changes, so $\widehat P_q$
is the number of original cycles with negative index for $f^{kq}$.

In either case each original cycle supplies at most $k$ interior
$h$-cycles and every interior $h$-cycle comes from an unmarked
cycle of $f$. Lemma~\ref{lem:surface-projection} gives at least
$R_*\phi(q)$ such cycles of the indicated sign, so
$k\widehat P_q\ge R_*\phi(q)$. Since $\widehat O_q\ge\widehat P_q$,
this proves the first bound.

Since the groups are disjoint and $n\le kq$, \eqref{eq:time} gives
$\min\{X(T),Y(T)\}\ge(R_*/k)\sum_{n_0\le q\le y}\phi(q)$ for
$y=T/(k\taumax)$. By inclusion-exclusion,
\[
 \sum_{q\le y}\phi(q)=\sum_{d\le y}\mu_{\rm M}(d)\sum_{j\le y/d}j
   =\frac{y^2}{2\zeta(2)}+O(y\log(2y)).
\]
Indeed, the inner sum is $y^2/(2d^2)+O(y/d)$ and extending
the main series introduces an error $O(y)$. Use $\zeta(2)=\pi^2/6$.
\end{proof}

\begin{proof}[Proof of \Prop{surface}]
Lemma~\ref{lem:surface-finite} settles the finite case. Otherwise
choose the marking and power of Lemma~\ref{lem:surface-power}.
If any pseudo-Anosov component occurs, Lemma~\ref{lem:surface-nielsen}
gives the exponential bound for the total count. In the remaining
case Lemma~\ref{lem:surface-sum} gives both quadratic bounds.
\end{proof}


\section{Comparison of good covers by action}\label{sec:action}

In the pseudo-Anosov case \Prop{surface} gives an exponential
lower bound for the total count. To separate the two signs we
pass to good covers. Their Conley--Zehnder parity records the
index sign of the underlying simple orbit, and their action is
the filtration parameter in symplectic homology.

Let $W$ be the closed domain bounded by $\Sigma$. We compare $W$
with two homothetic ellipsoids. Write
\[
 \kappa_{\rm ell}=\inf\{K\ge1:\Ell(A,B)\subseteq W\subseteq
              \sqrt K\,\Ell(A,B)\text{ for some }A,B>0\}.
\]
Taking concentric balls gives $\kappa_{\rm ell}\le\kappa=v/u$,
where $u=\pi(\min_{\sphere}r)^2$ and $v=\pi(\max_{\sphere}r)^2$.

\begin{proposition}[Action comparison]\label{prop:comparison}
Under the hypotheses of \Subsec{classification}, suppose that
$\Ell(A,B)\subseteq W\subseteq\sqrt K\,\Ell(A,B)$. For every $T>0$
the good-cover counts in \eqref{eq:good} satisfy
\begin{equation}\label{eq:comparison}
 \goodpos(T)\le\goodother(KT),\qquad
 \goodother(T)\le\goodpos(KT)+LT
 \qquad (L=1/A+1/B).
\end{equation}
More precisely, at the same closed cutoffs,
\begin{equation}\label{eq:floor-comparison}
 \goodother(T)-\goodpos(KT)
 \ \le\ \floor*{T/A}+\floor*{T/B}\ \le\
 \goodother(KT)-\goodpos(T).
\end{equation}
\end{proposition}

For $A=B=u$ and $K=\kappa$ the middle term is $2\floor{T/u}$.
To see where it comes from, consider first an irrational ellipsoid.
All its generators have odd degree, and the two floors count the
traversals of its axes. We will use the same ellipsoid twice, to
bound the rank of a filtration map from above and the dimension
of its target in odd degrees from below.

\subsection{Filtered homology on smooth domains}\label{subsec:filtered}
Let $V\subset\R^4$ be a smooth compact strictly star-shaped domain
satisfying \eqref{eq:nd}. With primitive $\ambient$ it is tame
\cite[Definition~2.2]{GU}, since the Liouville field is half the
radial field. It is contractible and $c_1(TV)=0$. Write
$\goodpos_V,\goodother_V$ for the counts on $\partial V$.

Let $\CH^s(V)$ denote positive $S^1$-equivariant symplectic homology
over $\Q$ filtered by action at most $s$. We write
$i_V(s,t):\CH^s(V)\to\CH^t(V)$ for the graded filtration map
with $0<s\le t$, listing the source cutoff first as in
\cite[Lemma~2.1]{GU}. The order in \cite[(3.1)]{GH} is reversed.
By \cite[Lemma~2.1 and Appendix~A]{GU}, there is a complex freely
generated by good orbits in Conley--Zehnder degrees, with differential
strictly decreasing action. For its subcomplexes $C_V(s)$ of action
at most $s$, inclusion satisfies
\begin{equation}\label{eq:filtered-rank}
 \operatorname{rank}\big(H_j(C_V(s))\to H_j(C_V(t))\big)
  =\operatorname{rank} i_V(s,t)_j ,
\end{equation}
including $s=t$. We use only these ranks.

Each traversal admits a capping disk in $\partial V\simeq\sphere$.
Along the disk the radial image of \eqref{eq:frame}, together with the
Liouville and Reeb fields, trivializes the ambient tangent bundle
symplectically since the last two fields span the symplectic complement
and pair to one. Thus the capping convention gives our contact index.
By Lemmas~\ref{lem:counts} and~\ref{lem:parity}, the complexes at finite
cutoffs are finite dimensional with
\begin{equation}\label{eq:chain-counts}
  \dim C_V(s)_{\rm ev}=\goodpos_V(s),\qquad
  \dim C_V(s)_{\rm odd}=\goodother_V(s).
\end{equation}

\subsection{Transfer through an ellipsoid}\label{subsec:ellipsoid}
For $V\Subset F$, meaning $V\subset\interior{F}$, the primitives
agree. The graded transfer $\Phi^t_{F,V}$ is functorial and
compatible with filtration and rescaling
\cite[diagrams~(2.1)--(2.3) and Lemma~2.4]{GU},
\cite[Proposition~3.3, (3.4)]{GH}.

\begin{lemma}[Comparison for strictly nested domains]\label{lem:smooth-comparison}
Suppose $V\Subset F=\Ell(A,B)\Subset V^{(K)}=\sqrt K\,V$ with
$K>1$ and $A/B\notin\Q$. For $s>0$, $t=Ks$, both off the spectra
of the three domains, set $m=\floor{t/A}+\floor{t/B}$. Then
\begin{equation}\label{eq:smooth-comparison}
 \goodpos_V(s)+m\le\goodother_V(t),\qquad
 \goodother_V(s)\le\goodpos_V(t)+m .
\end{equation}
\end{lemma}

\begin{proof}
Put $F'=F/\sqrt K$ and $P=\Phi^t_{F,V}$. With
$S_D:\CH^s(D)\to\CH^t(\sqrt K\,D)$ the rescaling isomorphism,
$F'\Subset V\Subset F\Subset V^{(K)}$ gives
\[
 i_V(s,t)=P\,\Phi^t_{V^{(K)},F}S_V,\qquad
 i_{F'}(s,t)=\Phi^t_{V,F'}P S_{F'} .
\]
Both ellipsoid complexes have only odd generators, hence zero
differential. Thus $\dim\CH^t(F)=m$ and $i_{F'}(s,t)$ is injective
by Lemma~\ref{lem:axes} and \eqref{eq:filtered-rank}.
Since $S_{F'}$ maps onto $\CH^t(F)$, injectivity of the composite
in the second factorization implies injectivity of $P$, bounding
the target dimension from below; the first factorization sends
$i_V(s,t)$ through $\CH^t(F)$, bounding its filtration rank from
above. Hence the ranks $R_\sigma$ of $i_V(s,t)$ in the two parities
satisfy
\begin{equation}\label{eq:detected-ranks}
 R_{\rm ev}=0,\qquad
 R_{\rm odd}\le m\le\dim\CH^t(V)_{\rm odd}.
\end{equation}

To pass from homology to orbit counts, pair each vector in a
homogeneous basis of the boundaries with a preimage of opposite
parity. Set $C=C_V(s)\subset D=C_V(t)$ and let
$r=\operatorname{rank}\partial_D=\dim B_{\rm ev}(D)+\dim B_{\rm odd}(D)$
be the total rank of the differential on $D$.
For either parity $\sigma$,
\[
 \dim C_\sigma\le r+R_\sigma,\qquad
 \dim D_\sigma=r+\dim H_\sigma(D).
\]
Indeed, $C_\sigma$ modulo cycles has dimension at most
$\dim B_{\bar\sigma}(D)$, and its cycles mapping to zero in
$H_\sigma(D)$ have dimension at most $\dim B_\sigma(D)$, where
$B$ denotes boundaries and $\bar\sigma$ the opposite parity.
These bounds add to $r$ and are attained for $D$. The result
follows from \eqref{eq:chain-counts} and \eqref{eq:detected-ranks}.
\end{proof}

\subsection{Closed cutoffs for a \texorpdfstring{$C^2$}{C2} radial graph}
\label{subsec:comparison-limit}

\begin{proof}[Proof of \Prop{comparison}]
For $K'>K$ choose $KA<A'<K'A$ and $KB<B'<K'B$ with
$A'/B'\notin\Q$. Then $W\Subset F=\Ell(A',B')\Subset\sqrt{K'}\,W$,
and the same holds for the smooth approximants $W_\nu$ of
Lemma~\ref{lem:approx} for all large $\nu$.

By countability we can take $s\downarrow T$ with $s,K's$ outside
the spectra of $W,F,W_\nu,\sqrt{K'}\,W_\nu$ for all $\nu$. Apply
Lemma~\ref{lem:smooth-comparison} to $W_\nu$ at these cutoffs.
For fixed $s$ the counts stabilize by \Prop{window} and
Lemma~\ref{lem:framed}. Letting $s\downarrow T$ then gives
\begin{equation}\label{eq:fixed-ellipsoid}
 \goodother(T)-\goodpos(K'T)\le
 \floor*{K'T/A'}+\floor*{K'T/B'}\le
 \goodother(K'T)-\goodpos(T).
\end{equation}
As $K'\downarrow K$, the two arguments of the floors approach
$T/A,T/B$ from above, so the floors stabilize even at integers.
Right continuity at $KT$ gives \eqref{eq:floor-comparison}, hence
\eqref{eq:comparison}.
\end{proof}

For fixed $u$, the coefficient $2/u$ in \eqref{eq:comparison} is
optimal as a uniform bound, even if the dilation may depend on
the domain. Indeed, on $\partial\Ell(u,B)$ with $B>u$ and $B/u$
irrational we have
$\goodpos\equiv0$ and $\goodother(T)=(1/u+1/B)T+O(1)$ by
Lemma~\ref{lem:axes}. Thus $L\ge1/u+1/B$, and we let $B\downarrow u$.


\section{Growth and the restrictions on orbit types}\label{sec:growth}

\subsection{Growth and necessity}\label{subsec:quadratic}\label{subsec:necessary}
Each simple orbit contributes at most $T/T_{\min}$ covers up
to action $T$. This loss preserves an exponential lower bound
but would turn a quadratic bound into a linear one. In the
multitwist case \Prop{surface} already gives the quadratic bound
for simple orbits of each sign.

\begin{lemma}[From covers to simple orbits]\label{lem:cover-growth}
For any $K,L$ as in \Prop{comparison},
\begin{equation}\label{eq:loss}
  \min\{\poscount(KT),\othercount(KT)\}
    \ge \frac{T_{\min}}{2KT}\bigl(\Ntot(T)-LT\bigr)
    \qquad (T>0).
\end{equation}
In particular, if $\Ntot(T)\ge e^{\delta T}$ for all large $T$ and
some $\delta>0$, both groups have exponential lower bounds.
\end{lemma}

\begin{proof}
Each simple orbit contributes a good traversal. Monotonicity and
\eqref{eq:comparison} give
\[
 \Ntot(T)\le \goodpos(T)+\goodother(T)
   \le 2\min\{\goodpos(KT),\goodother(KT)\}+LT .
\]
Each orbit contributes at most $KT/T_{\min}$ traversals through
$KT$. This proves \eqref{eq:loss}, whose right side exceeds
$e^{\delta'KT}$ eventually whenever $0<\delta'<\delta/K$ under
the exponential hypothesis.
\end{proof}

\begin{proof}[Proof of \Thm{quadratic}]
By \Prop{surface}, the presence of a third simple orbit rules out
the finite case. Of the two remaining alternatives, the multitwist
case gives \eqref{eq:quadratic} directly, while in the pseudo-Anosov
case Lemma~\ref{lem:cover-growth} yields the stronger exponential
lower bound for each count.
\end{proof}

\begin{proof}[Necessity in \Thm{classification}]
The finite case follows from \Prop{surface}. Otherwise
\Thm{quadratic} forces $\Hp=\infty$ and $E+\Hm=\infty$, and since
all orbit sets are at most countable by Lemma~\ref{lem:counts}, this
yields precisely the remaining alternatives in \eqref{eq:list}.
\end{proof}

\begin{proposition}[A topological growth criterion]\label{prop:volume}
Assume only the hypotheses of \Subsec{classification}. For a finite
nonempty link $L$ of simple orbits write $X_L$ for its compact
exterior and put $V_L=v_3\|X_L,\partial X_L\|$, where $v_3$ is the
volume of the regular ideal hyperbolic tetrahedron and the norm is
relative simplicial volume. If $V_L>0$, then $\orbits$ is infinite
and both $X$ and $Y$ admit exponential lower bounds. More precisely,
choose $A_0$ in \Subsec{marking} to contain all interior cycles
corresponding to components of $L$. Then
\[
 \liminf_{T\to\infty}
  \frac{\log(1+\min\{X(T),Y(T)\})}{T}
 \ \ge\ \frac{V_L}{3\pi\kappa_{\rm ell}\,\taumax|\chi(S_A)|}.
\]
Here $\taumax$ bounds the return time for the chosen section, and
$S_A$ depends on both the section and the marking.
\end{proposition}
\begin{proof}
Relative simplicial volume is subadditive under gluing along
boundary tori \cite[Theorem~3]{BBF}. Thus filling such a torus
cannot increase it, since a solid torus has self-covers of arbitrary
degree. The same argument gives zero volume for a product of a
surface with a circle. In the finite case of
Lemma~\ref{lem:surface-finite}, blowing up both orbits gives an
annulus bundle with both ends preserved, hence $\T^2\times[0,1]$.
Filling back any omitted orbit rules out $V_L>0$ in this case.

In the infinite case enlarge $A_0$ as indicated before choosing $m$.
The mapping torus of $f_A$ is the exterior of the original cores
and all marked interior orbits. Indeed, the suspension of
Lemma~\ref{lem:suspension} extends over each new circle of rays.
In a flow box projection along the field identifies transverse
rays with normal rays and the changes of section induce exactly
the boundary maps of $f_A$. Blowing up a link gives its compact
exterior by the collar description. Thus filling the extra tori
gives $X_L$.

Take $k$ from Lemma~\ref{lem:surface-power}. The mapping torus of
the chosen representative of $f_A^k$ is homeomorphic to a $k$-fold
cover of the mapping torus of $f_A$, so its relative volume in the
above units is at least $kV_L$ by the degree inequality. Cut along the suspensions of the reducing circles. The mapping tori
of the periodic pieces are products, the annular twists can be
absorbed into the gluing maps, and each pseudo-Anosov piece $S_i$
yields a finite-volume hyperbolic mapping torus $N_i$ on its
interior whose hyperbolic volume equals $v_3$ times the relative
simplicial volume of the compact piece \cite[Theorem~1.4]{FFM}. By subadditivity and
\cite[Theorem~1]{KM}, with stretch factors $\lambda_i$,
\[
 0<kV_L\le\sum_i\operatorname{vol}(N_i)
       \le 3\pi\sum_i|\chi(S_i)|\log\lambda_i.
\]
In particular, there is a pseudo-Anosov piece of maximal stretch
factor $\lambda$, and the last sum is bounded above by
$3\pi|\chi(S_A)|\log\lambda$. By Lemma~\ref{lem:surface-nielsen},
the lower exponential growth rate of $\Ntot$ is at least
$(\log\lambda)/(k\taumax)$. For each fixed ellipsoid comparison
in \Prop{comparison}, \eqref{eq:loss} divides this lower bound by
$K$, since the linear correction and the prefactor change the
logarithm by $o(T)$. Taking the infimum of the admissible $K$
proves the claim.
\end{proof}

\subsection{Comparison and growth exponents}\label{subsec:equal}
\begin{proof}[Proof of \Thm{exponents}]
We first compare the two sums in \eqref{eq:two-dyadic} using
cycle length as the cutoff. Only after summing will we convert
cycle lengths to periods by \eqref{eq:time}.

On the original page let $\mathsf X(s),\mathsf E(s),\mathsf H(s)$
be the sums of $p_n,e_n,h_n$ over $n\le s$, respectively, and put
$\mathsf Y=\mathsf E+\mathsf H$. By \eqref{eq:surface-balance}
and the finite support in the multitwist case,
\begin{equation}\label{eq:dyadic}
 |\mathsf Y(s)-\mathsf H(s/2)-\mathsf X(s)|\le B(s),
 \quad B(s)=
 \begin{cases}
 C_1 &\text{for multitwists},\\
 C_1 e^{As}&\text{in the pseudo-Anosov case}
 \end{cases}
\end{equation}
for some $A,C_1>0$. Summing over $s/2^i\ge1$, $i\ge0$, telescopes
the $\mathsf H$ terms. Thus $\Dy\mathsf X(s)$ differs from
$\mathsf H(s)+\Dy\mathsf E(s)$ by $O(\log(2+s))$ or $O(e^{As})$,
respectively, since all but the first error are $O(e^{As/2})$.

For $U=X,\NE,\Nneg$ and the corresponding cycle count $V$,
\eqref{eq:time} gives
\begin{equation}\label{eq:clock}
 V(T/\taumax)\le U(T)\le V(T/\taumin)+b_Q ,
\end{equation}
where $b_Q$ counts the cores. Taking $s=T/\taumin$ and
$K\ge\taumax/\taumin$ gives
\[
 \Dy X(T)\le Z(KT)+E_{\rm err}(T),\qquad
 Z(T)\le\Dy X(KT)+E_{\rm err}(T).
\]
Here $E_{\rm err}(T)=C_2\log(2+T)$ or $C_2e^{A'T}$ includes the
contribution of the cores, counted at most once per nonzero scale.

We absorb the error by enlarging the period cutoff. For large $T$
there are at most $l=1+\floor{\log_2(T/T_{\min})}$ nonzero terms
in $\Dy X(T)$. Doubling $T$ adds $X(2T)$, at least a fraction $1/l$
of the sum. Choose $K$ large enough that
$\min\{X(KT),Y(KT)\}\ge lE_{\rm err}(2T)$ eventually, using
\Thm{quadratic} for multitwists and Lemmas~\ref{lem:surface-nielsen}
and~\ref{lem:cover-growth} otherwise.

It follows that
\[
 (1+1/l)\Dy X(T)\le\Dy X(2T)\le Z(2KT)+E_{\rm err}(2T)
                  \le(1+1/l)Z(2KT).
\]
Conversely $Z(T)\le\Dy X(KT)+E_{\rm err}(T)\le\Dy X(2KT)$, since
$X(2KT)\ge E_{\rm err}(T)$. Doubling $K$ and enlarging it on bounded
intervals gives \eqref{eq:two-dyadic} for all $T>0$, by local
finiteness, unboundedness and vanishing below $T_{\min}$.

Apply \eqref{eq:two-dyadic} at $T$ and $T/(2K)$. For any integer
$m$ with $2^m\ge2K^2$, subtraction gives
\[
 \begin{aligned}
 X(T)&\le Z(KT)-Z(T/(2K))\le mY(KT),\\
 Y(T)-\Nneg(T/2)&\le\Dy X(KT)-\Dy X(T/(2K))\le mX(KT).
 \end{aligned}
\]
Indeed, each difference spans at most $m$ halvings of $KT$.
This proves \eqref{eq:period-window}. Also
\begin{equation}\label{eq:dyadic-sum}
                 Y(T)\le Z(T)\le\Dy X(KT).
\end{equation}
The sum has $O(\log(2+T))$ nonzero terms. Together with
\eqref{eq:period-window} this gives \eqref{eq:time-comparison}
and hence $d_\pm(X)=d_\pm(Y)=d_\pm(\Ntot)$, since neither fixed
dilations nor logarithmic factors affect these exponents.
The lower bound follows from \Thm{quadratic}.

\emph{Removing the logarithm.}
By \eqref{eq:period-window} we need only characterize when
$Y(T)\le C X(bT)$ for some $b\ge1$. For every integer $j\ge1$,
\[
 Y(2^jT)-\Nneg(T)\le Z(2^jT)-Z(T)\le j\bigl(Y(2^jT)-\Nneg(T)\bigr),
\]
since the negative hyperbolic terms telescope and the elliptic
terms sum to $\sum_{i=1}^j\NE(2^iT)$.

If $Y(T)\le C X(bT)$, enlarge $b$ to at least $2K$ and take
$2^j\ge Kb$. The first difference estimate at $bT$ gives
$Y(T)/C\le X(bT)\le Z(2^jT)-Z(T)$. As $\Nneg(T)\le Y(T)$, the upper
bound above gives \eqref{eq:no-log} with $a=2^j$ and
$\theta=Cj/(1+Cj)$. Conversely, given \eqref{eq:no-log}, take
$2^j\ge a$. The lower bound and \eqref{eq:period-window} give
\[
 (1-\theta)Y(T)\le Z(2^jT)-Z(T)\le CjX(2^jKT)
\]
for large $T$, by summing over the $j$ successive doublings.
Bounded cutoffs follow from \eqref{eq:dyadic-sum}.

The first sufficient condition follows from
$\NE(T)\le C X(KT)$ and \Thm{quadratic}, the second from
\eqref{eq:no-log} with $a=2$. For $E<\infty$ we have
$Z(T)=Y(T)+O(\log(2+T))\sim Y(T)$, so the last equivalence follows
from \eqref{eq:two-dyadic} and \eqref{eq:dyadic-sum}.

\emph{Weights and common growth bounds.}
Match the two ordered lists following \Thm{exponents}. Each entry
$t\le T$ on either list has a partner $s\le Kt$ on the other,
so $w(t)\le w(s/K)$. Each orbit of period $u\le KT$ on the latter
list therefore contributes at most
$\sum_{j\ge0}w(2^ju/K)\le C'_w w(u)$ by the two ratio bounds
and monotonicity on bounded intervals, since $u\ge T_{\min}$.
This gives $X_w(T)\le C'_w Y_w(KT)$ and $Y_w(T)\le C'_w X_w(KT)$.
Since $w>0$ gives $X_w(T)\le X_w(KT)$ and $Y_w(T)\le Y_w(KT)$,
adding the two estimates yields \eqref{eq:weighted-comparison} with
$C_w=1+C'_w$.
Partial summation of \eqref{eq:quadratic} gives lower bounds of
order $\log T$ for $p=2$ and $T$ for $p=1$ in both groups.

Finally \eqref{eq:doubling} gives $G(aT)=\Theta(G(T))$ for every
$a>0$ and $G(T)\to\infty$. Since $X(T)\le\Dy Y(KT)$ and
$Y(T)\le\Dy X(KT)$, the bounds $O(G)$ and $o(G)$ transfer by
geometric summation using $G(KT/2^i)\le c_0^{-i}G(KT)$ above
a fixed threshold and a bounded total below it. If any count is
$\Theta(G)$, then $\Ntot(T)\le(1+C)Y(KT)$ gives $Y=\Theta(G)$.
For a sufficiently large fixed power of two $a$, this implies
$Y(T)\le Y(aT)/2$ eventually. Thus \eqref{eq:no-log} gives
$X=\Theta(G)$ as well.
\end{proof}

\begin{remark}[The logarithm and index inversion]
In the multitwist case with $E<\infty$,
\eqref{eq:surface-balance} gives $h_n=p_n+h_{n/2}$ for all large $n$.
Thus $p_n>0$ at such an $n$ forces negative hyperbolic cycles of
every least length $2^j n$, $j\ge0$.

This recurrence alone permits a logarithmic loss. For formal cycle
counts take $n_1=2$, $n_{i+1}=n_i^3$, $e_n=0$ and
\[
 p_n=n+\sum_i n_i^6\mathbf1_{\{n=n_i\}},\qquad
 h_n=\sum_{2^j\mid n,\ j\ge0}p_{n/2^j}.
\]
Then $\mathsf Y(s)=\sum_{j\ge0}\mathsf X(s/2^j)$.
At $s_i=n_i^2$ we have $\mathsf X(Ks_i)\sim n_i^6$ for each fixed
$K\ge1$, whereas $\mathsf Y(s_i)\ge n_i^6(1+\floor{\log_2 n_i})$.
With one unit of time per return, the good-cover counts also agree,
since every positive integer factors uniquely as a power of two
times an odd integer. Whether the logarithmic loss is necessary
for Reeb flows remains open.
\end{remark}

\part{Convexity, linking and knot theory}\label{part:geometry}

In Part~\ref{part:growth} the construction selects the binding.
On a convex boundary we can prescribe any nonempty finite link
of simple orbits. We begin with a single shortest orbit, which
will give us a disk page.


\section{Shortest orbits on convex boundaries}\label{sec:shortest}
On a convex boundary in $\R^4$, every shortest orbit with
nondegenerate first transverse return is an unknot of
Conley--Zehnder index three. Under central symmetry and
\eqref{eq:nd} we also prove that every shortest orbit is
antipodally invariant and irrationally elliptic. We treat
symmetry first, then isolate a chosen minimizer by perturbation.

In the next two lemmas we work in $\R^{2n}$, with
$\ambient=\tfrac12\sum_{j=1}^n(x_j\,\dd y_j-y_j\,\dd x_j)$ and
$\omega_0=\dd\ambient$. In these lemmas and in \Prop{systole}
we impose only the stated nondegeneracy assumptions. A first
transverse return is nondegenerate if it has no multiplier $1$.
The transverse implicit function theorem then isolates the orbit
at its period.

\emph{The dual action.}
We put all orbits on the same time interval so that their periods
can be compared by a single variational problem
(cf.\ \cite{AK,Arnaud}). For the gauge $j$ of a convex body with
$C^2$ boundary enclosing zero, $H=j^{3/2}$ is convex, $C^1$
everywhere and $C^2$ off zero. Its Legendre dual satisfies
$H^*(v)\asymp |v|^3$ by homogeneity. Let $J$ be the standard
complex structure. On mean-zero real $L^3$ loops of period two set
\[
 \mathcal F(v)=\int_0^2 H^*(v)\,\dd t
       -\tfrac12\langle\mathcal K v,v\rangle_{L^2},
 \qquad (\mathcal K v)'=Jv,\quad \int_0^2\mathcal K v\,\dd t=0 .
\]
Compact embedding and integration by parts make $\mathcal K$ compact
and self-adjoint on mean-zero $L^2$. By coercivity, convexity of the
integral and weak continuity of the quadratic term, $\mathcal F$
attains a minimum, which is negative as seen by testing on small
multiples of $v=e^{\pi Jt}v_0$ ($v_0\ne0$), for which
$\mathcal K v=v/\pi$.

The body may have flat faces, so we use Fenchel equality to recover
the Hamiltonian equation without differentiating $H^*$.
Given $v$, choose a constant $c$ minimizing
$\int_0^2 H(\mathcal K v+c)\,\dd t$. For $x=\mathcal K v+c$ the
first variation in $c$ makes $u=\nabla H(x)$ mean-zero. Writing
$w=u-v$, convexity of $H^*$, Fenchel equality at $u$ and
$\int_0^2c\cdot w\,\dd t=0$ yield, for $0<\tau<1$,
\begin{equation}\label{eq:fenchel-gap}
 \begin{aligned}
 \mathcal F(v+\tau w)-\mathcal F(v)&\le-\tau G-\tfrac{\tau^2}{2}
                   \langle\mathcal K w,w\rangle_{L^2},\\
 G&=\int_0^2(H^*(v)+H(x)-x\cdot v)\,\dd t\ge0 .
 \end{aligned}
\end{equation}
At a minimizer, letting $\tau\downarrow0$ forces $G=0$, so
$v=\nabla H(x)$ almost everywhere and $x'=J\nabla H(x)$.

For every $W^{1,3}$ loop $y$ of period two, $\mathcal K(-Jy')=y-\bar y$
with $\bar y$ the mean. Hence
\[
 F_2(y):=\mathcal F(-Jy')=
 \int_0^2\big(H^*(-Jy')-\tfrac12\langle-Jy',y\rangle\big)\,\dd t
\]
is translation invariant. For a Hamiltonian solution at $j(y)=r>0$,
$y/r$ traverses a Reeb orbit in time $T$. Since $R_\Sigma=\tfrac43J\nabla H$
on $\Sigma$, homogeneity and Fenchel equality give
\begin{equation}\label{eq:short-scale}
 T=\tfrac32r^{-1/2},\qquad F_2(y)=-\tfrac12r^{3/2}=-27/(16T^3).
\end{equation}
Conversely a Reeb traversal $\gamma$ of time $T$ gives the solution
$y(t)=(3/(2T))^2\gamma(Tt/2)$. Since the minimum is negative and
$-27/(16T^3)$ increases strictly with $T$, the minimizers of
$\mathcal F$ are exactly the gradients along rescaled shortest
traversals.

For the second variation we likewise perturb the argument of
$\nabla H$. Along a minimizing solution put $A=H''(y)$ and
$v=\nabla H(y)$. If
$y_\eps=y+\eps z+o(\eps)$ in $L^\infty$ and
$v_\eps=\nabla H(y_\eps)$ has mean zero, then
$v_\eps-v=\eps Az+o(\eps)$, so $\int_0^2Az\,\dd t=0$.
Using $H^*(v_\eps)=y_\eps\cdot v_\eps-H(y_\eps)$ and the
constancy of $y-\mathcal K v$, Taylor expansion gives
\[
 0\le\mathcal F(v_\eps)-\mathcal F(v)
   =\tfrac12\eps^2 Q(z)+o(\eps^2),\qquad
 Q(z)=\langle Az,z-\mathcal K Az\rangle_{L^2}.
\]

\subsection{Central symmetry and the half-period map}\label{subsec:shortest}

\begin{lemma}[Shortest orbits in even dimensions]\label{lem:shortest}
Let $\Sigma=-\Sigma$ bound a convex body in $\R^{2n}$ with $C^2$
boundary. Each shortest orbit is centrally symmetric about some
point $c$, and its translates by $-sc$, $0\le s\le2$, are shortest
as well. If the boundary contains no segment or the orbit is
isolated among shortest orbits up to time shift, then $c=0$.
For any antipodally invariant shortest orbit all transverse
multipliers have modulus one. The transverse return is semisimple
away from $1$, with blocks of size at most two at $1$.
If this return is nondegenerate, identify the endpoint contact
planes by translation. The half-flow matrix on them is symplectically
conjugate to
\[
             \bigoplus_{j=1}^{n-1}R_{\theta_j},
             \qquad 0<\theta_j<\pi ,
\]
where $R_\theta$ denotes positive rotation through $\theta$ radians.
The quotient return has the additional factor $-I$. Under
\eqref{eq:nd} all $\theta_j/\pi$ are irrational.
\end{lemma}

\begin{proof}
Let $y$ represent a shortest orbit. Translate the midpoint
$c=(y(0)+y(1))/2$ of the chord to the origin. Each half of $y-c$
now has antipodal endpoints, so it closes up by reflection through
the origin. More precisely, for $i=0,1$ put $x_i(t)=y(i+t)-c$
on $[0,1]$ and extend by $x_i(t+1)=-x_i(t)$. Since $H^*$ is even,
the two halves of each $x_i$ contribute equally, giving
\[
 F_2(x_0)+F_2(x_1)=2F_2(y-c)=2\min\mathcal F .
\]
Hence both loops minimize $F_2$. Since each has mean zero and
$b\mapsto\int_0^2 H(x_i+b)\,\dd t$ is convex and even, taking the
minimizing shift zero in \eqref{eq:fenchel-gap} for $-Jx_i'$ shows
that $x_i$ itself solves the Hamiltonian equation.

Consequently $y-c$ is a solution of the same energy as $y$ by
\eqref{eq:short-scale}. Since $x_0$ and $x_1$ meet at their common
endpoints away from the origin, uniqueness gives $y(t+1)=2c-y(t)$.
Because $y(t)$ and $y(t)-2c=-y(t+1)$ share the same energy and
gradient, convexity preserves both equalities along the joining
segment, so every $y-sc$, $0\le s\le2$, solves the equation on this
level. The center on $\Sigma$ is $c/r$; if $c\ne0$, then $\Sigma$
contains segments and admits distinct shortest images arbitrarily
close to the original one, since a compact set cannot be invariant
under a nonzero translation.

On an antipodally invariant orbit the involution acts by half a
period, so $c=0$ and $A$ has period one. To relate the half-period
map $M$ to $Q$, solve $z'=JAz$ on $[0,1]$ with $z(0)=u$ and
$z(1)=Mu$. Extend $z$ antiperiodically. The possible jump is
allowed for an $L^\infty$ variation, and $\nabla H(y+\eps z)$ is
antiperiodic, hence mean-zero. Thus $Q(z)\ge0$. The mean-zero
primitive $\mathcal K Az$ is also antiperiodic. On the first half
$z-\mathcal K Az$ is constant, with value $(I+M)u/2$ by the endpoints. Since
$\int_0^1Az\,\dd t=J(I-M)u$ and the two arcs contribute equally,
\[
 0\le Q(z)=\langle J(I-M)u,(I+M)u\rangle=2\omega_0(u,Mu).
\]
Put $q(u)=\omega_0(u,Mu)$.

The endpoint contact planes coincide as subspaces $V$ by symmetry.
The Hamiltonian flow on this level is a constant reparametrization
of the Reeb flow. Hence $M$ preserves $V$, and $A(t+1)=A(t)$
gives the transverse return $M^2|_V$ up to radial conjugacy.
The quotient return is $-M|_V$. On $V$ the polarization $B$ of
$q$ is $M$-invariant, with
$2B(u,v)=\omega_0((M^{-1}-M)u,v)$ by symplecticity. Its kernel is
$\ker((M^2-I)|_V)$, on which $M^2$ acts trivially. On the quotient
$M^2$ is orthogonal for the induced positive form. This proves the
spectral and block assertions, since a Jordan chain at $1$ can
extend by at most one step into the kernel.

In the nondegenerate case $B$ is positive definite and $M|_V$ is
$B$-orthogonal with no real eigenvalues. On an invariant rotation
plane choose a basis $u,v$ with $Mu=\cos\theta\,u+\sin\theta\,v$,
$Mv=-\sin\theta\,u+\cos\theta\,v$ and $0<\theta<\pi$.
Since $\sin\theta\,\omega_0(u,v)=q(u)>0$, a common rescaling makes
this basis symplectic. Repeat on the invariant symplectic complement.
Under \eqref{eq:nd} roots of unity are excluded.
\end{proof}

On a centrally symmetric convex boundary in $\R^4$ satisfying
\eqref{eq:nd}, each shortest orbit is isolated at its period.
Lemma~\ref{lem:shortest} therefore gives antipodal invariance and
places its transverse multipliers on the unit circle. Applying
\eqref{eq:nd} to all
iterates excludes roots of unity. Thus every shortest orbit is
irrationally elliptic.

\subsection{Selecting a minimizer without symmetry}\label{subsec:selection}
If several orbits are shortest, the shortest orbits on smooth
approximations may converge to a different minimizer from the one
we wish to study. We first open a gap above the chosen period while
keeping the boundary fixed near the chosen orbit.

\begin{lemma}[Selecting a shortest orbit]\label{lem:select}
Let a convex body in $\R^{2n}$ contain zero in its interior and have
$C^2$ boundary. Suppose a shortest orbit of period $T_*$ has
nondegenerate first transverse return. There is a family of
convex bodies $C_\eps$, continuous in $C^2$ for $0\le\eps<\eps_0$,
with $C_0$ the given body, $C_\eps\subseteq C_{\eps'}$ for
$\eps\le\eps'$ and boundary fixed near this orbit.
One can take $H_\eps^*=H^*+\eps\phi$ with $\phi\ge0$ so that
every other closed orbit has period at least $T_*+c\eps$ for
some $c>0$ independent of $\eps$. Central symmetry can be preserved.
\end{lemma}
\begin{proof}
A perturbation of $H^*$ acts on the normal vectors $\nabla H(y)$.
To leave the chosen orbit unchanged while raising the action of
every other minimizer, we need each competitor to have a normal
direction absent from the chosen orbit. This requires some care
when a supporting hyperplane meets the boundary in a whole segment.

\emph{Normals along the chosen orbit.}
Let $y$ be the period-two solution representing the chosen orbit,
$v=\nabla H(y)$ and $A=H''(y)$. We first show that $v$ traces a
simple closed curve, allowing intervals on which it is stationary.
The only period-two solutions of $Z'=JAZ$ are multiples of $y'$.
Indeed, the time-two derivative preserves the contact plane
with no nonzero fixed vector there, fixes $y'(0)$ and sends $y(0)$
to $y(0)-y'(0)$ by differentiating $s y(s^{-1/2}t)$ at $s=1$.
Thus $\int A$ is positive definite, since $A\ge0$ and a nonzero
null vector would yield a nonzero constant solution, impossible
for a multiple of $y'$.

For $z\in L^\infty$ with $\int Az=0$, the implicit function
theorem gives a constant $c_\eps=o(\eps)$ making
$\nabla H(y+\eps z+c_\eps)$ of mean zero. Indeed, the arguments
stay away from zero and the derivative of the integral with
respect to the constant shift is $\int A$. Thus the second
variation above gives $Q(z)\ge0$.

Suppose $v(a)=v(b)$ for $0\le a<b<2$. Test the second variation
with the velocity restricted to this arc, $z=\mathbf1_{[a,b]}y'$.
Then $w=Az=\mathbf1_{[a,b]}v'$ has mean zero and
$B=z-\mathcal K w$ is constant on $(a,b)$, so $Q(z)=0$.
Put $c=(\int A)^{-1}\int AB$ and $\xi=B-c$. Since $\int A\xi=0$,
the linear term in $Q(z+s\xi)\ge0$ vanishes. By self-adjointness
$0=\langle A\xi,B\rangle_{L^2}=\int\xi^TA\xi$.
Hence $w=A(\mathcal K w+c)$, so $\mathcal K w+c$ is a periodic
solution of the variational equation and $w$ is a constant multiple
of $v'$. Thus $v$ is constant on one of the two arcs between $a$
and $b$. It is nonconstant on the full loop since $y'=Jv$ has
mean zero and never vanishes. Set
$s_1(t)=\int_0^t|v'(u)|\,\dd u$ and $\ell=s_1(2)>0$, and write
$v(t)=g(s_1(t))$ for the arclength parametrization
$g:\R/\ell\Z\to\R^{2n}$. The map $g$ is injective, since a repeated
value at distinct arclength parameters would leave positive length
on both intervening arcs.

\emph{Separation from other shortest orbits.}
Let $y_1=y$ and $v_1=v$. Suppose a distinct shortest orbit gives
$y_2$ with $v_2=\nabla H(y_2)$ taking values in the image of $g$.
Lift $g^{-1}\circ v_2$ on the real time axis to a continuous $s_2$. Then
$s_2$ is nondecreasing. To see this, note that
\[
 \omega_0(v_i,v_i')=(Jv_i)^T H''(y_i)Jv_i\ge0,
\]
with strict inequality wherever $v_i'\ne0$ by positive
semidefiniteness. Every open subarc of $g$ has positive length,
so $v_1'\ne0$ somewhere on the corresponding time interval.
On a smaller interval one coordinate of $v_1$ has nonzero
derivative and gives a $C^1$ local inverse on the arc. Thus
locally $v_2=v_1\circ\tau$ there, and the inequality gives
$\tau'\ge0$. If $s_2(a)>s_2(b)$ for some $a<b$, choose a regular
subarc $[u,v]$ strictly between these two values in the lifted
arclength coordinate. Let $t_u$ be the first time after $a$ at
which $s_2=u$, and $t_v$ the last time before $t_u$ at which
$s_2=v$. On $[t_v,t_u]$ the lift stays in $[u,v]$, where it is
nondecreasing by the local calculation above, contradicting
$v>u$. Thus $s_2$ is nondecreasing, and the nonconstant loop $v_2$
traverses $g$ some integer number $d\ge1$ of times.

We now match points with the same gradient. A single arclength
value may correspond to a whole time interval on either orbit,
so we use the sum $r$ of the two times as parameter.
Shift the time origins so that $v_1(0)=v_2(0)$ and $v_1'(0)\ne0$.
This gradient occurs only once on $v_1$. Choose the arclength origin
so that $s_1(0)=s_2(0)=0$. On $\R$ the lifts satisfy
$s_1(t+2)=s_1(t)+\ell$ and $s_2(t+2)=s_2(t)+d\ell$.
For $r\in\R$ let $t_1(r)$ be the first zero of the nondecreasing
function $F_r(t)=s_1(t)-s_2(r-t)$, which tends to $\pm\infty$
as $t\to\pm\infty$. Put $t_2(r)=r-t_1(r)$. Since
\[
 F_{r+h}(t)\le F_r(t)\le F_{r+h}(t+h)\qquad(h>0),
\]
we have $0\le t_1(r+h)-t_1(r)\le h$. Thus both $t_i$ are
nondecreasing and $1$-Lipschitz. Each may have plateaus, but
$r\mapsto(t_1(r),t_2(r))$ is bi-Lipschitz onto its image since
its inverse is addition.
By uniqueness of the starting gradient on $v_1$, the pair runs
from $(0,0)$ to $(2d,2)$ as $r$ runs from $0$ to $2d+2$.

The curves $Y_i=y_i\circ t_i$ have common gradient $p$ and satisfy
$Y_i'=t_i'Jp$ almost everywhere. At their common energy,
$p\cdot Y_i=\tfrac32H(Y_i)=c>0$ is constant. Hence
\[
 \frac{\dd}{\dd r}\omega_0(Y_1,Y_2)=c(t_2'-t_1').
\]
Both curves close, so $0=c(2-2d)$ and $d=1$.

At matched points the Hamiltonian velocity is $Jp$ on both orbits.
Their time parameters may differ, so the displacement $D=Y_2-Y_1$
satisfies $D'=s'Jp$ with $s=t_2-t_1$. To cancel the term involving
$s'$, set $Z=D-sJp$. Both endpoints minimize $H(x)-p\cdot x$,
so by convexity the entire segment does. Since $p\cdot x=c>0$
there, the segment misses zero. Differentiating
$\nabla H(Y_1+\theta D)=p$ at $\theta=0^+$ gives $A(t_1)D=0$.
Using $p'=t_1'A(t_1)Jp$ we obtain for the absolutely continuous
curve $Z$,
\[
 Z'=-sJp'=t_1'JA(t_1)Z\qquad\text{almost everywhere}.
\]
Thus $Z(r)=\Phi(t_1(r))Z(0)$ by uniqueness, where $\Phi'=JA\Phi$
and $\Phi(0)=I$; the equation also holds almost everywhere on
intervals where $t_1$ is constant. Since $t_1(4)=t_2(4)=2$, we have $Z(4)=Z(0)=D(0)$.
Hence $\Phi(2)D(0)=D(0)$, so the kernel computation at the start
of the proof gives $D(0)\in\R y_1'(0)$. But $A(0)D(0)=0$ and
$A(0)y_1'(0)=v_1'(0)\ne0$. Hence the two orbits start at the
same point, a contradiction.

\emph{Deformation.}
Every other shortest orbit has a gradient value outside the image
of $g$. Since $H^*(v_i)=H(y_i)/2$ has the same positive value on
all these orbits, radial projection is injective on the set of
their gradient values. Thus each other shortest orbit has a
gradient direction absent from the chosen orbit.

Choose a smooth nonnegative bump on the sphere that is positive
at this direction and supported away from the gradient directions
of the chosen orbit. By continuous dependence, the same bump works
for all nearby initial points. The initial points of period-two
solutions on this level form a compact set in which the chosen
orbit is relatively open. Hence finitely many bumps suffice.
Extend their sum by homogeneity of degree three to $\phi$.
Under central symmetry we may add $\phi(-p)$ to $\phi(p)$ by
Lemma~\ref{lem:shortest}.

It remains to realize the change $H^*\mapsto H^*+\eps\phi$ by a
convex Hamiltonian of class $C^2$ off zero. We move each point
while keeping its gradient $p=\nabla H(x)$ fixed. Set
\[
 G_\eps x=x+\eps\nabla\phi(p),\qquad
 H_\eps(G_\eps x)=H(x)+2\eps\phi(p).
\]
Since $\nabla H$ and $\nabla\phi$ have degrees $1/2$ and $2$,
the displacement is homogeneous of degree one and has Lipschitz
constant $O(\eps)$ by the derivative bound on the unit sphere.
Thus $G_\eps$ is bi-Lipschitz onto by contraction and a $C^1$
diffeomorphism off zero. As $G_\eps$ is homogeneous of degree one,
$H_\eps$ is homogeneous of degree $3/2$. Since $\phi''(p)p=2\nabla\phi(p)$,
differentiation gives $\nabla H_\eps(G_\eps x)=p$. Differentiating
again and writing $A=H''(x)$ gives
\[
 (DG_\eps)^T H_\eps''(G_\eps x)DG_\eps
 = A+\eps A\phi''(p)A
 \ge (1-\eps\|A\|\|\phi''(p)\|)A .
\]
Here $A\ge0$ gives $|Av|^2\le\|A\|\langle Av,v\rangle$,
and the norm product is bounded by homogeneity of degree zero.
Thus for small $\eps\ge0$, $H_\eps$ is convex, extends to a $C^1$ function
at zero, agrees with $H$ near the chosen orbit and tends to $H$ in
$C^2$ on compact sets off zero. For $p=\nabla H(x)$, Fenchel
equality and homogeneity of $\phi$ give
\[
 H_\eps^*(p)=p\cdot G_\eps x-H_\eps(G_\eps x)
            =H^*(p)+\eps\phi(p).
\]
This holds for all $p$ since $\nabla H$ is onto by superlinearity.
Thus $H_\eps$ is nonincreasing in $\eps$ and its unit sublevels
are nested.

For a closed orbit of period $T$ on the deformed boundary, let $x$
be its period-two rescaling and $v=\nabla H_\eps(x)$. By
\eqref{eq:short-scale}, with $f(T)=-27/(16T^3)$,
\[
 f(T)=\mathcal F(v)+\eps\int_0^2\phi(v)\,\dd t
 \ge f(T_*)+\eps\int_0^2\phi(v)\,\dd t .
\]
Thus $T\ge T_*$. If the asserted gap failed, there would be other
orbits with $T-T_*=o(\eps)$ along a sequence $\eps\downarrow0$.
Then $\int\phi(v)\to0$. The rescaled solutions stay in a compact
annulus and converge along a subsequence in $C^1$ to a shortest
solution for $H$. By the choice of the bumps it represents the
chosen orbit. This contradicts its isolation at period $T_*$,
since the boundary is unchanged near it.
\end{proof}

\subsection{The knot type and index in dimension four}\label{subsec:systole}

\begin{proposition}[A single shortest orbit]\label{prop:systole}
On a convex $C^2$ boundary in $\R^4$ enclosing zero, any shortest
orbit with nondegenerate first transverse return is unknotted,
with self-linking $-1$ and index three in \eqref{eq:frame}.
There is no condition on the other orbits or higher iterates.
\end{proposition}
\begin{proof}
Apply Lemma~\ref{lem:select} to make the specified orbit uniquely
shortest, fixing a neighborhood of it. For the new gauge $j$, fix
this deformed convex body and form the unit levels of
$j^2+\delta|z|^2$ as $\delta\downarrow0$; they are strongly convex
and converge radially in $C^2$. Smooth them as in
Lemma~\ref{lem:approx}, preserving strong convexity.
On these approximants the shortest periods are bounded above by
the period of the continuation and uniformly away from zero by
Lemmas~\ref{lem:local} and~\ref{lem:flow}. Every limit of shortest
returns therefore traverses the unique shortest orbit once.
Local uniqueness forces every shortest orbit on sufficiently close
approximants to be the continuation.

By \cite[Theorem~1]{AEK} the continued orbit bounds a disk-like
global surface of section and hence is an unknot of self-linking
$-1$. Its Conley--Zehnder index is three by the result on systoles
recalled in \cite[p.~4]{AEK}. Radial interpolation gives a framed
isotopy in \eqref{eq:frame} as in the proof of
Lemma~\ref{lem:framed}. The index is constant since the first return
avoids the multiplier $1$ throughout, even if $-1$ occurs.
The unchanged germ transfers all three conclusions to the original orbit.
\end{proof}


\section{Global sections with prescribed binding}\label{sec:linking}

By \Prop{systole}, every shortest orbit on a convex $C^2$ boundary
in $\R^4$ is unknotted if its first transverse return is
nondegenerate. We now prove \Thm{linking} for a prescribed core
$K$ of any genus. Once $K$ bounds a global section, cycle length
equals linking number and \eqref{eq:surface-balance} becomes
\eqref{eq:link-general}. For a disk page, blowing up an interior
fixed point turns linking ratios into rotation numbers on an
annulus, giving \eqref{eq:common-ratios}.

\subsection{Topology and shortest orbits}\label{subsec:convex-cores}
Assume that $\Sigma$ bounds a convex body and satisfies \eqref{eq:nd};
we work on the radial three-sphere and compute self-linking in the
global contact frame \eqref{eq:frame}.

\begin{lemma}[Simple orbits on a convex boundary]\label{lem:chosen-core}
Each $K\in\orbits$ is a fibered knot with
$\operatorname{sl}(K)=2g_K-1$ and $\CZ(K)\ge3$.
Distinct orbits link positively. Every shortest orbit is an unknot
of index three, invariant and elliptic under central symmetry.
\end{lemma}
\begin{proof}
For the gauge $j$ of the body use the unit levels of $j^2+\eps |z|^2$.
They converge radially in $C^2$ as $\eps\downarrow0$ and are strongly
convex since $j^2$ is convex and $C^2$ off zero. Smooth and perturb
as in Lemma~\ref{lem:approx} within the open set of strong convexity,
obtaining smooth forms $\alpha_\nu\to\alpha$ with \eqref{eq:nd}.
They are dynamically convex \cite{HWZ}.
Apply \cite[Theorem~1.2]{HS} to any fixed finite list of continuations.
A nonspectral cutoff above their periods, \Prop{window} and
Lemma~\ref{lem:framed} transfer the link, framings and indices.

Apply \Prop{systole} to each shortest orbit. Under central
symmetry Lemma~\ref{lem:shortest} and \eqref{eq:nd} give
invariance and irrational ellipticity.
\end{proof}

\subsection{Return arcs in a common flow box}\label{subsec:common-box}
For a periodic measure off $K$, positive linking gives positive
mean winding around $K$. To apply Lemma~\ref{lem:positive-phase}
we also need a lower bound for nonperiodic trajectories that
return to a small flow box. Following \cite[\S7]{HS}, we close
one return arc at a time on the smooth approximants. The box
must retain a positive radius in the limit so that the same arc
can be followed throughout the approximation.

The construction works on any dynamically convex $C^2$ graph
satisfying \eqref{eq:nd} that obeys a uniform angular turning bound.
Specifically, in the global contact frame \eqref{eq:frame}, every
linearized ray turns at least $at-b$ turns in Reeb time $t\ge0$,
with constants $a>0$ and $b\ge0$ independent of point and ray
(cf.\ \cite[(1)]{HS}). In both cases we need smooth dynamically
convex approximants $\alpha_\nu\to\alpha$ satisfying \eqref{eq:nd},
with convergent global symplectic frames $\mathfrak u_\nu$ on
$\ker\alpha_\nu$. We show that every linearized ray in these frames
turns at least $a_0t-b_0$ turns in Reeb time $t\ge0$, with the
same $a_0>0$ and $b_0\ge0$ for all large $\nu$.

Under the angular bound in \eqref{eq:frame}, take $B>0$ with
$aB-b\ge2$. By Lemma~\ref{lem:flow}, on all sufficiently close
smooth approximants $\alpha_\nu$ of Lemma~\ref{lem:approx} each
$B$-block gains at least one turn, with a common lower bound on
shorter blocks. Concatenation gives common constants $a_0>0,b_0\ge0$
in the convergent frames $\mathfrak u_\nu$ from \eqref{eq:frame}.
On sufficiently long periodic traversals the translation number
exceeds one by repetition, while on the remaining bounded window
\Prop{window} and Lemma~\ref{lem:framed} preserve the index bound
$\CZ\ge3$. Thus the approximants $\alpha_\nu$ are dynamically
convex. By \cite[Theorem~1.2]{HS} and continuation, each simple
orbit $K$ is fibered with $\operatorname{sl}(K)=2g_K-1$ and
$\CZ(K)\ge3$, and distinct orbits link positively.

On a convex $C^2$ boundary $\Sigma$, use the smooth strongly convex
approximants $\alpha_\nu$ of Lemma~\ref{lem:chosen-core} and adapt
\cite[Lemma~8.1 and Corollary~8.2]{HS}. Let $n$ be the outward unit
normal to $\Sigma$, $Y=i\,n$, $\psi^s$ its flow, and
$h=\mathrm{II}(Y,Y)\ge0$. If $h$ vanished along a forward
half-orbit, semidefiniteness would give $\dd n(Y)=0$ there, so $Y$
would be constant along it and confine a straight half-line to
$\Sigma$. The increasing open sets
$\{\int_0^m h\circ\psi^s\,\dd s>0\}$, $m\in\N$, therefore cover
$\Sigma$, so for some $D,\delta>0$ the integral through $D$ is
everywhere at least $2\delta$. Radial identification gives
$Y_\nu\to Y$ in $C^1$ and $h_\nu\to h$ uniformly, so the same
integrals on the approximants are at least $\delta$ for large $\nu$.
In the symplectic normal frames $\mathfrak u_\nu$ of
\cite[(50)]{HS}, obtained from $(-\bar n_{\nu,2},\bar n_{\nu,1})$
and its $i$-multiple modulo $Y_\nu$, the angular speed in $Y_\nu$-time
is at least $h_\nu$ in radians by \cite[(51)]{HS}. These frames
converge under radial identification, and
$0<\ambient(Y_\nu)=\operatorname{Re}\langle z,n_\nu\rangle/2\le F$
uniformly. Every ray therefore turns in Reeb time $t\ge0$ by at least
\[
 \frac{\delta}{2\pi}\floor*{\frac{t}{FD}}
 \ \ge\ a_0t-b_0,\qquad
 a_0=\frac{\delta}{2\pi FD},\quad b_0=\frac{\delta}{2\pi}
\]
in turns.

Fix $K\in\orbits$ and denote its continuation on $\alpha_\nu$ by
$K_\nu$.

\begin{lemma}[A common flow box]\label{lem:common-box}
Assume that $\Sigma$ is a $C^2$ graph satisfying \eqref{eq:nd} that
is either convex or dynamically convex with the uniform angular
bound above. There is $L>1$ such that every nonperiodic point $p$
admits a $C^1$ flow box $[0,L]\times\overline D_b$ missing $K$,
starting at $p$ on its axis. For every smaller positive radius,
consider two consecutive passages of a nonperiodic trajectory
avoiding the lateral wall. Close the arc from the first exit to the
next entrance by any path inside the box. The resulting cycle has
linking number at least one with $K$.
\end{lemma}
\begin{proof}
We close the arc by two local half-turns. Together they lose less
than one turn in disk coordinates. Comparing the entrance frames
at two points costs at most one more. Choose $L>1$ with
$a_0L-2b_0-2>1$.

On a fixed smooth transverse disk through $p$ choose area charts
$\zeta_\nu$ centered at $p$ with $\zeta_\nu^*\dd\alpha_\nu
=\dd x\wedge\dd y$. They converge in $C^1$ on a common disk if
we take the inverses of $(x,y)\mapsto(x,\int_0^y d_\nu(x,v)\,\dd v)$
in local coordinates, where the positive area densities $d_\nu$
converge in $C^1$. For $z=(x,y)$ put
\[
 \Psi_\nu(s,z)=\flow_\nu^s(\zeta_\nu(z)),\qquad
 \Psi_\nu^*\alpha_\nu=\dd s+\beta_\nu,\qquad
 \beta_\nu=\zeta_\nu^*\alpha_\nu .
\]
By Lemma~\ref{lem:flow} these charts converge in $C^1$. The limiting
central segment is embedded and misses $K$. Thus for small $b>0$
the limit and all sufficiently late charts embed a neighborhood of
$[0,L]\times\overline D_b$ away from the respective cores.

In a smooth box take any entrance $u$ and exit $v$ in $D_r$,
$0<r<b$. A half-turn about $u/2$ sends $u$ to zero, and a
half-turn about $v/2$ sends zero to $v$. For either center $c$
take $|c|<R<r-|c|$ and set
\[
 H_c(z)=\tfrac12\int_{R^2}^{|z-c|^2}\theta(q)\,\dd q ,
\]
where $0\le\theta\le\pi$ is smooth, equals $\pi$ on $[0,|c|^2]$
and vanishes near and above $R^2$. Multiply the two Hamiltonians
by fixed nonnegative smooth cutoffs of integral one supported
successively in $(0,1)$ and denote their sum by $H$. Replace the
form by $(1-H(s/L,z)/L)\dd s+\beta_\nu$. Its characteristic field
is $\partial_s+J\nabla_z H/L$, where $J(x,y)=(-y,x)$.
Since $H=O(r^2)$, $\nabla_z H=O(r)$ and the $\beta_\nu$ are
uniformly bounded, the new form evaluates to $1+O(r/L)$ on this
field. Shrinking $b$ makes this positive.

Each step rotates $w=z-c$ by $t\theta(|w|^2)$ for accumulated
cutoff time $0\le t\le1$. Its derivative is this rotation times
$I+2t\theta'(|w|^2)Jw w^T$. The latter moves each nonzero vector
along a segment missing zero, losing less than half a turn. Thus
the two steps together lose less than one turn in disk coordinates.

Represent $\mathfrak u_\nu$ modulo $\partial_s$ by its disk
components and use the same components modulo the modified field.
This gives a global symplectic frame since the area form on each
slice is unchanged and the modification vanishes near the boundary.
Differentiation at fixed $s$ and at fixed Reeb time agree modulo
the flow direction. Thus for both flows the same continuous lift
$B(s,z,\xi)$ converts disk angles to global angles in turns.

By uniform convergence of the entrance direction maps, we may
shrink $b$ so that for each disk angle $\xi$ the entrance directions
over $D_b$ lie in one open semicircle. By continuity of the lift,
$|B(0,v,\xi)-B(0,u,\xi)|<1$. For a passage from $u$ to $v$ with
incoming angle $\xi$ and outgoing angle $\eta$, we have $\eta>\xi-1$.
The lift is increasing and commutes with integer translations.
Comparing with the original vertical passage at $v$ gives
\[
 B(L,v,\eta)\ge B(0,v,\eta)+a_0L-b_0
             > B(0,u,\xi)+a_0L-b_0-2 .
\]
Between passages the loss is at most $b_0$.

If a period contains $m\ge1$ passages, the lift $F$ of the ray
return based at an entrance satisfies
\[
 \inf_{\theta\in\R}\bigl(F(\theta)-\theta\bigr)
   > m(a_0L-2b_0-2)>1.
\]
Hence its translation number exceeds one. Changing the base point
conjugates the lift and preserves this number. The strict
inequality persists for nearby symplectic paths by compactness of
the circle of rays, so the lower semicontinuous Conley--Zehnder
index is at least three even for a degenerate return. Orbits
missing the box are unchanged. Hence the modified form is
dynamically convex.

For the given consecutive passages in the limit box, start at the
same first entrance coordinate in the smooth boxes. The next
entrance persists by transversality, and the intervening exterior
arc stays outside by compactness away from its endpoints. Send this
next entrance to the first exit as above. The resulting closed orbit
links $K_\nu$ positively by \cite[Theorem~1.2]{HS}. We may replace
the closing path by the straight segment in box coordinates since
the box is contractible and misses $K_\nu$. These closures converge
together with the cores, so the same linking bound holds in the
limit and is independent of the path in the box.
\end{proof}

\subsection{Prescribed boundary at limiting regularity}
We now assume the hypotheses of \Thm{linking}. In the smooth
dynamically convex case the knot and linking conclusions follow
directly from \cite[Theorem~1.2]{HS}.
We use convexity for the assertion about shortest orbits.

The longitude from \eqref{eq:frame} has linking $\operatorname{sl}(K)$.
Twist the frame by $-\operatorname{sl}(K)$ turns to make it zero.
Thus the ray translation per circuit in this frame is
\[
 r_K=\rho_{\rm gl}(K)+\operatorname{sl}(K)
     =\rho_{\rm gl}(K)+2g_K-1>0,
\]
since $\CZ(K)\ge3$ and \eqref{eq:nd} give global rotation
$\rho_{\rm gl}(K)>1$ by Lemma~\ref{lem:parity} and its proof.

\begin{proposition}[A common phase]\label{lem:uniform-link}
On the real blow-up $M_K$ there is a $C^1$ phase representing
linking with $K$, of strictly positive flow derivative. Its fibers
blow down to embedded $C^1$ global sections bounded by $K$, disks
when $K$ is unknotted. For an invariant $K$ under central symmetry
the antipodal map can be made to add half a turn to the phase.
After alignment of the continued core, the phase and positive speed
bounds work throughout a $C^2$ neighborhood of the form.
\end{proposition}
\begin{proof}
In the tube \eqref{eq:tube} with the zero-linking frame write
$w=r e^{2\pi i\theta}$. Represent the linking class in $H^1(M_K;\Z)$ by a
$C^1$ circle-valued map $\chi$, using smooth approximation. On a collar its degrees agree
with those of $\theta$, so subtract a real lift of $\chi-\theta$
with a cutoff to obtain $\chi=\theta$ near the boundary.
For an invariant orbit use the round exponential tube.
The antipodal map $\mathcal A$ acts by $(t,w)\mapsto(t+1/2,-w)$,
since \eqref{eq:frame} changes sign and the added twist is odd.
As linking is preserved, lift $\chi\circ\mathcal A-\chi$ to a real
function $u$ equal to $1/2$ near the boundary. Then
$u+u\circ\mathcal A=1$ by connectedness. Replacing $\chi$ by
$\chi+u/2-1/4$ gives the required equivariance.

Put $G=D_{\liftflow}\chi$, which is continuous by
\eqref{eq:angular-speed}. We claim that $\int G\,\dd\mu>0$ for
every ergodic invariant probability $\mu$. On the boundary the
mean is $r_K/T_K$ by \eqref{eq:torus-mean}. On an interior periodic
orbit $Q$ it is $\lk(Q,K)/T_Q>0$.

Otherwise take a box of height $L$ along a nonperiodic interior
orbit in $\supp\mu$. For convex graphs or under the angular bound,
use Lemma~\ref{lem:common-box}. Closing an entrance-to-entrance arc
in the entrance disk gives the same linking as closing its exterior
arc. In the smooth dynamically convex case use a positive section
bounded by $K$ from \cite[Theorem~1.3]{HS}. At a crossing take a
box meeting the section only in its middle disk. Each passage
then contributes a positive crossing.
In both cases the closed arcs of nonperiodic trajectories avoiding
the lateral wall link $K$ at least once.

Distinct radii give disjoint walls, so choose one whose wall,
including both rims, is $\mu$-null. Almost every orbit misses it
by invariance, since any hit lasts for an interval and thus occurs
at a rational time. The open box $B$ meets $\supp\mu$. By ergodicity,
choose a nonperiodic orbit avoiding the wall and generic for both
$G$ and $\mathbf1_B$.
Starting at an entrance $y$, the orbit spends time $nL$ in $B$
before its $n$th return at time $u_n$. Thus $nL/u_n\to\mu(B)>0$.
The endpoint differences of a bounded lift of $\chi$ on the box
telescope, giving
\[
 \int_0^{u_n}G(\flow^t y)\,\dd t\ge n-O(1),\qquad
 \int G\,\dd\mu\ge\mu(B)/L>0 .
\]

The meridional degree of $\chi$ is one. Thus
Lemma~\ref{lem:positive-phase} applies with $q_1=\chi$ and gives
a primitive phase $q$ satisfying \eqref{eq:speed}, with the required
equivariance in the symmetric case. On the collar $q=q_b(t,\theta)$
with $\partial_\theta q_b>0$ since $\chi=\theta$ near the boundary.
By Lemma~\ref{lem:suspension} the fibers are connected global
sections on the blow-up. Each meets the collar in a single graph
$\theta=\theta(t)$, blowing down by
$(t,r)\mapsto(t,r e^{2\pi i\theta(t)})$ with boundary oriented by
the flow since the meridional degree is positive.

The fiber has genus $g_K$, hence is a disk for an unknot.
Indeed, the infinite cyclic cover of the exterior is $S\times\R$,
where $S$ is a fiber. Any Seifert surface truncated in the exterior
lifts there, since its loops have linking zero by a normal push-off.
Projection of the lift to $S$ has boundary degree $\pm1$, as either
longitude generates the homology of the covering annulus. The
relative degree is thus $\pm1$, giving an injection on $H^1$ by
duality and proving minimality.

For nearby forms the continued parametrizations converge in $C^2$
by Lemma~\ref{lem:flow} and the equation of motion. Align by
diffeomorphisms tending to the identity in $C^2$, extending the
displacement with a cutoff in a fixed tube. Pulled-back fields
converge in $C^1$ and their lifts converge uniformly since the
normal components vanish on the core and division by $r$ in
\eqref{eq:angular-speed} costs only one derivative. The fixed phase
therefore retains common positive lower and finite upper speed
bounds. If $a\le D_{\liftflow}q\le b$, then
$aT_Q\le k\le bT_Q$, giving \eqref{eq:link-period} with
$c_K=1/b$ and $C_K=1/a$. For each form satisfying \eqref{eq:nd},
the upper period bound and \Prop{window} imply that every level
is finite.
\end{proof}

For any nonempty finite link of orbits, pull the individual phases
to the common blow-up and add them in $\T$. The sum has positive
speed. On each boundary torus only its own term contributes angular
derivative, so this derivative is positive and the meridional
degree is one. The same fibration argument applies, now with
collar graphs $\theta=\theta(t,r)$ by the implicit function theorem.
They blow down to embedded $C^1$ global sections with the prescribed
oriented boundary.

In particular, for each $T_*>0$ the ratio
$\lk(P,Q)/(T_PT_Q)$ for distinct simple orbits with
$\min(T_P,T_Q)\le T_*$ has locally uniform positive lower and
finite upper bounds. Apply \Prop{window} with a nonspectral
cutoff above $T_*$ and use \eqref{eq:link-period} for the finitely
many possible shorter cores. The constants may depend on $T_*$.

\subsection{The full and quotient returns}\label{subsec:link-return}
\begin{proof}[Proof of the identities in \Thm{linking}]
Take the page of Proposition~\ref{lem:uniform-link} with phase zero.
Write $g$ for the full return, keeping the boundary on the blow-up.
The phase represents linking, so each simple orbit $Q\ne K$
corresponds to one interior cycle of least period $\lk(Q,K)$
and conversely, with unchanged type by Lemma~\ref{lem:cycles}.

Use increasing longitude $t$ on $\partial S$ and lift $g$ by actual
longitudinal displacement. After $j$ returns,
\[
 \Delta\theta=j+O(1)=r_K\Delta t+O(1),\qquad
 \operatorname{rot}(\widetilde g|_{\partial S})=1/r_K .
\]
Indeed, $q_b-\theta$ has a bounded lift and the ray estimate
\eqref{eq:torus-mean} applies up to a bounded partial circuit.
In the zero-linking frame the degrees of $q$ are $(0,1)$.
Lemma~\ref{lem:edge-index} therefore gives precisely the boundary
correction $s_k$ in \eqref{eq:link-general}. Apply
\eqref{eq:surface-balance} with $L(g^j)=1-\tr A_K^j$.
For an unknot $H_1(S)=0$, and index three forces irrational
ellipticity with $0<r_K<1$ or negative hyperbolicity with $r_K=1/2$,
giving \eqref{eq:link-full}.

For an invariant core take the equivariant phase. Advance half a
turn and apply $\mathcal A$ to obtain $f$ on $S$. Since the phase
changes by $1/2$ under $\mathcal A$, the page embeds in the
blown-up quotient and the doubled phase descends there. Hence $f$
is its first return and $f^2=g$. Both maps preserve the finite
area measure of full support from Lemma~\ref{lem:suspension} by
\eqref{eq:branch} and $\mathcal A^*\alpha=\alpha$. All interior
periodic points are nondegenerate under every fixing iterate,
also for $f$ by squaring.

An $n$-cycle of $f$ splits into $\gcd(n,2)$ cycles of $g$ of
length $n/\gcd(n,2)$. An odd $n$ gives one invariant lift at level
$n$ with squared transverse return; an even $n$ gives two exchanged
lifts at level $n/2$, each with the original transverse type. This
proves the level rule. With
$u_k=\mathbf1_{\{k\ {\rm odd}\}}$ we have
\begin{equation}\label{eq:quotient-counts}
 E_k=2\bar e_{2k}+u_k\bar e_k,\quad
 P_k=2\bar p_{2k}+u_k(\bar p_k+\bar h_k),\quad
 M_k=2\bar h_{2k}.
\end{equation}

On the boundary choose the lift adding $1/2$ in longitude at
each application of $\mathcal A$. Equivariance of the flow and
the phase gives $\widetilde f^2=\widetilde g+1$, hence translation
number $1/2+1/(2r_K)$. By \Subsec{types},
an invariant core cannot be negative hyperbolic. For a positive
hyperbolic core $r_K$ is a positive integer. The $2r_K$ stable
points of $g$ are permuted by $f$,
since the deck map preserves stable directions. Each has least
$f$-period the reduced denominator of the translation number,
namely $r_K$ for odd $r_K$, $2r_K$ for even $r_K$. This gives
$\bar s_n$ in \eqref{eq:link-identity}. The boundary indices for
$f$ follow from the same local half-disk argument in
Lemma~\ref{lem:edge-index} on the quotient. Its normal return
squares to the original return, so its stable rays lift precisely
to the stable rays upstairs. Applying \eqref{eq:surface-balance}
to $f$ proves \eqref{eq:link-identity}.
\end{proof}

\subsection{Linking ratios and the disk estimates}\label{subsec:link-disk}
\begin{proof}[Completion of the proof of \Thm{linking}]
Let $K$ be unknotted with $\#\orbits\ge3$. By \Prop{surface},
$g$ has infinitely many cycles, and so does $f$ when defined.

\emph{Linking ratios for an arbitrary level-one orbit.}
We first give the annulus argument common to both disk maps.
Blow up any interior fixed point to its circle of rays. The resulting
annulus map preserves orientation and both ends, so it is isotopic
to the identity with free boundary. Its finite invariant area has
full support. An essential loop disjoint from its image would give,
by iteration, disjoint annuli of the same positive area.

For a strip lift let $I$ be the interval of mean horizontal
displacements of invariant probabilities, whose endpoints are
attained by ergodic measures by compactness and ergodic
decomposition. Every reduced $m/k\in\interior{I}$ other than the two
boundary rotations is realized in the interior by
\cite[Theorem~2.4]{LeCalvez}. As in Lemma~\ref{lem:surface-projection},
the displacement of the lifted $k$th iterate minus $(m,0)$ descends
to the annulus and maps each boundary circle into a horizontal open
ray, so its zeros have total index zero. Coprimality gives least
period $k$. All zeros are nondegenerate and each cycle contributes
$k$ points of one sign. Thus both signs occur equally often for
this fraction.

For $g$ the chosen fixed point corresponds to a level-one orbit
$Q$. As a one-strand closed braid in the disk open book, $Q$ is
isotopic in $\sphere\setminus K$ to the core of the complementary
solid torus; thus $K\cup Q$ is a Hopf link, with positive
orientation determined by $\lk(K,Q)=1$.
Use a positive meridian of $Q$ as horizontal generator. It agrees
in the punctured page with the positive longitude along $K$ since
$\lk(K,Q)=1$. Because a lift of $q_Q$ on the strip differs from the
horizontal coordinate by a periodic function, the real increment $D$
of $q_Q$ over one $K$-page return agrees with the
horizontal displacement up to a continuous coboundary for a suitable
lift. Following the phase along the return fixes the integer ambiguity.

The boundary means are $1/r_K$ and $r_Q$. On the outer circle
$q_Q$ gains one turn per circuit of $K$, and on the inner circle
the $K$-phase is independent of the $Q$-ray, so each return takes
time $T_Q$. There $q_Q$ differs from the zero-linking angle by a
bounded lift. Now use \eqref{eq:torus-mean}. A cycle from $P$
has mean $\lk(P,Q)/\lk(P,K)$ by summing $D$. For the area mean
write $S_K,S_Q$ for the pages. Stokes gives $\int_{S_K}\dd\alpha=T_K$,
and suspension first over $S_K$ and then over $S_Q$ gives
\[
 \int_{S_K} D\,\dd\alpha
   =\int_{\sphere\setminus(K\cup Q)}\dd q_Q\wedge\dd\alpha
   =\int_{S_Q}\dd\alpha=T_Q
\]
since $q_Q$ gains one turn per $S_Q$ return. The increments are
bounded on the common blow-up, and the punctures have zero area.
Dividing by $T_K$ gives the area mean $T_Q/T_K$. Together with
the boundary and periodic means, this proves $I_{K,Q}\subseteq I$.

Conversely, an interior cycle of least period $k$ and rotation
$m/k$ has total $q_Q$-increment $m$, so its orbit $P$ satisfies
$(\lk(P,K),\lk(P,Q))=(k,m)$. The reduced fractions realized above
are dense in $I$ if it has positive length, and for a singleton
the first inclusion already gives equality. Thus $I=I_{K,Q}$,
and the equal counts for each indicated reduced fraction give
the asserted equality for the corresponding pair of linking numbers.

For either disk map, let $J\subseteq I$ have endpoints $a<b$.
Inclusion-exclusion gives
\[
 \#\{m\in\Z:ka<m<kb,\ \gcd(m,k)=1\}
 =\sum_{d\mid k}\mu_{\rm M}(d)
       \left(\frac{k|J|}{d}+e_d\right),\qquad |e_d|\le1 .
\]
Each $e_d$ is the rounding error in counting multiples of $d$.
The main term is $|J|\phi(k)$ and only $2^{\omega(k)}$ divisors
contribute to the error. Omitting the boundary rotations costs
at most two more values. For $g$ this proves \eqref{eq:common-ratios}
even if $J$ varies with $k$. Each distinct ratio so obtained gives
at least one orbit of each sign.

Put $\delta_k=(2^{\omega(k)}+2)/\phi(k)$. Then $\delta_k\to0$.
Indeed, among the factors $2/\phi(p^a)$ for $p^a\parallel k$ in
$2^{\omega(k)}/\phi(k)$, only that for $2$ can exceed one, and
the factor for the largest prime power tends to zero. Taking
$J=I_{K,Q}$ gives the claimed lower limit. If $|I_{K,Q}|>\delta_k$,
every subinterval of length greater than $\delta_k$ contains a
ratio realized by both signs. Hence in Hausdorff distance
\[
 d_{\rm H}(\mathcal R_k^+\cap\mathcal R_k^-,I_{K,Q})\le\delta_k .
\]
The same bound holds for each sign separately, since both sets
lie in $I_{K,Q}$.

\emph{Choosing a fixed point of positive index.}
So far $Q$ was arbitrary. Now choose an interior fixed point of
positive index separately for each disk map, using
\eqref{eq:link-general} or \eqref{eq:link-identity} at level one.
Let $I$ be the interval for this choice. If $|I|>0$, the preceding
count gives at least $\tfrac12|I|\phi(k)$ cycles of each sign for
all sufficiently large $k$.

If $I$ is a singleton, any other interior cycle makes its value
rational. The chosen point has positive index and cannot be
elliptic, since its ray rotation would be irrational. It is
therefore negative hyperbolic, with nonintegral half-integer
rotation.
For $f$ the outer rotation $1/2+1/(2r_K)$ is irrational for an
elliptic core and is not congruent to $1/2$ modulo one for a
positive hyperbolic core, since then $r_K$ is a positive integer.
These exhaust the invariant cores. Thus $|I|>0$ for $f$, proving
\eqref{eq:link-count}. The corresponding bound upstairs follows
from \eqref{eq:quotient-counts} and $\phi(2k)\ge\phi(k)$.

\emph{The exceptional levels.}
For $g$ the outer rotation $1/r_K$ can be a nonintegral
half-integer only when $r_K=2$. Indeed, $r_K$ is irrational for
an elliptic core and a positive multiple of $1/2$ otherwise.
Thus if the chosen positive-index point gives a singleton,
$I=\{1/2\}$. The core $K$ is positive hyperbolic and the chosen
$Q$ is negative hyperbolic. Another level-one orbit would have
integral rotation, which is impossible. By \eqref{eq:disk-rot},
$r_Q=1/2$, $T_K=2T_Q$ and $\lk(P,K)=2\lk(P,Q)$ for all other $P$.
Hence every odd level above one is empty. With superscripts
indicating the core, for every $j\ge1$ we have
\[
 (E^K_{2j},P^K_{2j},M^K_{2j})
    =(E^Q_j,P^Q_j-\mathbf1_{\{j=1\}},M^Q_j).
\]
Since $Q$ is unknotted and $r_Q=1/2\ne2$, choosing a positive-index
fixed point on its page gives an interval of positive length.
Applying the positive-length case to $Q$ and using
$\phi(2j)\le2\phi(j)$ in the displayed identity gives
\eqref{eq:level-lower} for $K$ at even levels with $b_K=b_Q/2$.

In all cases both signs occur at every sufficiently large nonempty
level. This also proves the singleton assertion for an arbitrary
level-one $Q$, since then every ratio belongs to that singleton.

For $r_K=1/2$ and $M_1>0$, blow up a negative hyperbolic point.
Between the boundary rotations lies an open half-unit interval
adjacent to an integer, and pairing residues $p,k-p$ yields
$\phi(k)/2$ reduced fractions there for $k\ge3$. In the
all-hyperbolic case with $\CZ(K)=3$, $M_1=P_1+2$, so iterating
\eqref{eq:link-full} gives \eqref{eq:link-half}. Finally, on a
centrally symmetric convex graph with $E=1$, the unique elliptic
orbit is shortest by Lemma~\ref{lem:chosen-core}. Taking it as the
core gives $M_1=P_1+1$ and $M_{2^j}\ge M_{2^{j-1}}$ for $j\ge1$
by \eqref{eq:link-full}. Each $M_k$ is even by
\eqref{eq:quotient-counts}, so every level $2^j$ contains a
negative hyperbolic pair.
\end{proof}

\emph{Counting by period.}
Fix $K,Q$ as in \Thm{linking}\,\textup{(iii)}. Uniformly over
subintervals $J\subseteq I_{K,Q}$, the number of simple orbits
$P\ne K,Q$ of either prescribed index sign with $T_P\le T$ and
$\lk(P,Q)/\lk(P,K)\in J$ is at least
\[
 \frac{3|J|}{\pi^2 C_K^2}T^2-O_{K,Q}(T\log(2+T)).
\]
Indeed, sum \eqref{eq:common-ratios} over $k\le T/C_K$ using
\eqref{eq:link-period}, the totient sum in the proof of
Lemma~\ref{lem:surface-sum} and
$\sum_{k\le x}2^{\omega(k)}\le\sum_{d\le x}\floor{x/d}=O(x\log(2+x))$.

\begin{proposition}[An odd-level gap near an ellipsoid]\label{prop:odd-gap}
Arbitrarily $C^\infty$ close to $\partial\Ell(2\pi,\pi)$ there
are smooth strongly convex graphs satisfying \eqref{eq:nd} with
infinitely many simple orbits and an unknotted core for which
every odd level above one is empty.
\end{proposition}
\begin{proof}
On $\sphere$ put $p=|z_1|^2$, $W=z_1^2\bar z_2$ and
\[
 \alpha_0=\frac{2\stdform}{2-p},\qquad
 H=\Im W\,(\Re W+|z_2|^2),\qquad
 \alpha_\eps=\frac{\alpha_0}{1+\eps H}\quad(0<\eps\ll1).
\]
The ellipsoid form $\alpha_0$ has flow $(e^{it}z_1,e^{2it}z_2)$
preserving $H$. Thus $R_\eps=(1+\eps H)R_0+\eps V$ where
$\alpha_0(V)=0$ and $\iota_V\dd\alpha_0=-\dd H$.
The first jet of $H$ vanishes on $K=\{z_2=0\}$ and $Q=\{z_1=0\}$.
Off these axes use radians $\theta=\arg z_1$,
$\psi=2\theta-\arg z_2$. Since
$\alpha_0=\dd\theta-(1-p)\dd\psi/(2-p)$, on $\psi=0$ we have
\[
 \dot\psi=0,\qquad
 \dot p=-\eps(2-p)^2p\sqrt{1-p}\,(p\sqrt{1-p}+1-p)<0 .
\]
Hence $F=\{\Im W=0,\ \Re W\ge0\}$ is closed and invariant, with
only the two axes periodic.

In the transverse coordinate $x+iy$ at $(1,0)$ and $(0,1)$,
the quadratic terms of $H$ are $-xy$ and $2xy$, respectively.
In the frame transported by the unperturbed flow the transverse
equation has constant matrix $\eps DV$ by invariance.
Since $\dd\alpha_0$ on these planes is respectively twice and
once the standard area, the two matrices are
$\eps\operatorname{diag}(1/2,-1/2)$ and
$\eps\operatorname{diag}(-2,2)$. The other complex coordinate gives
a zero-linking frame along each axis. Relative to it the transported frame turns twice in
time $2\pi$ on $K$ and half a turn in time $\pi$ on $Q$. Following
an eigenray gives $r_K=2$, $r_Q=1/2$ and the respective
multiplier signs $+,-$. All axis iterates are nondegenerate.

Choose $0<\delta<1/2$ so that $p\le\delta$ and $p\ge1-\delta$
lie in isolating neighborhoods of the two hyperbolic axes.
Take a neighborhood $O$ of $F$ with $\dot p<0$ on
$\overline O\cap\{\delta\le p\le1-\delta\}$. A periodic orbit in
$\overline O$ cannot meet this band, since every crossing of a
level there is downward. Hence the axes are the only such orbits.
By \cite[Theorem~A.1]{ABW}, an arbitrarily small smooth
multiplicative perturbation equal to one on $\overline O$ makes
all orbits meeting $\sphere\setminus\overline O$ nondegenerate,
including their covers. Strong convexity persists.
Every orbit $P$ distinct from the axes avoids $F$, so $W|_P$ misses the nonnegative
real axis and has winding $2\lk(P,Q)-\lk(P,K)=0$. Since
$\lk(K,Q)=1$ and the hyperbolic axes exclude the finite case of
\Prop{surface}, there are infinitely many orbits but none at odd
levels above one.
\end{proof}

Interchanging the axes in this example gives $I_{Q,K}=\{2\}$.
Since $r_Q=1/2$, the new core has orbits at every sufficiently
large level. Thus a singleton interval for an arbitrary level-one
orbit does not by itself force the odd-level gap.


\section{Alexander polynomials and exponential growth}\label{sec:alex}

Assume the hypotheses of \Thm{linking}. Let $S$ be the page
bounded by $K$, $g$ its full return map and $A_K=g_*|_{H_1(S;\Q)}$.
In \Sec{linking} the traces of $A_K^j$ entered the count at each
level. We now reverse the calculation. The level counts and the
boundary terms recover $\det(I-tA_K)$ and hence the Alexander
polynomial of $K$. We then use monodromy entropy to bound the
growth of both signs and pass to links in \Subsec{multi}.

\subsection{The product formula and the cyclotomic case}\label{subsec:alex}
\begin{proof}[Proof of \eqref{eq:alex} and the criterion \eqref{eq:eventual}]
Write $c_k=c_k(A_K)$. The infinite cyclic cover of the exterior
of $K$ is $S\times\R$, and a deck generator acts on $H_1(S;\Z)$
by $A_K$ or $A_K^{-1}$.
Thus $tI-A_K^{\pm1}$ presents the Alexander module over
$\Z[t,t^{-1}]$, by imposing this action on a basis.
Since $S$ has one boundary component, the intersection pairing is
unimodular and $A_K$ is symplectic. Its eigenvalues occur in
reciprocal pairs with multiplicity, so either determinant equals
$\det(I-tA_K)=\Delta_K(t)$ in the stated normalization
(cf.\ \cite[p.~2108]{Spano}).
The linking homomorphism $H_1(M_K;\Z)\to\Z$ is an isomorphism.
By the mapping torus exact sequence its kernel is the cokernel
of $I-A_K$ on integral homology. Hence $|\Delta_K(1)|=1$.

The product in Lemma~\ref{lem:surface-inversion} applied to the
page of $K$ now gives \eqref{eq:alex}, including the boundary
contribution $s_k$.

Suppose all roots of $\Delta_K$ have modulus one. The characteristic
polynomials of $A_K^j$, $j\ge1$, have bounded integral coefficients.
Only finitely many occur, so each eigenvalue has only finitely
many powers and is a root of unity. Write
$\Delta_K=\prod_{m>1}\Phi_m^{a_m}$ in cyclotomic factors, allowing
the empty product. Since
$\Phi_m(t)=\prod_{k\mid m}(1-t^k)^{\mu_{\rm M}(m/k)}$ for $m>1$,
\[
 c_k=\mathbf1_{\{k=1\}}-\sum_{\substack{m>1\\ k\mid m}}a_m\mu_{\rm M}(m/k).
\]
Indeed, the first differing exponent in two such products would
change the coefficient of that degree. Thus \eqref{eq:eventual}
holds outside level one, the support of $s_k$ and divisors of the
orders occurring in $\Delta_K$.

Each such order $m$ has at least two distinct prime factors, since
$\Phi_{p^a}(1)=p$ and $|\Delta_K(1)|=1$. Therefore
\[
 \frac{m}{\phi(m)^2}
 =\prod_{p^a\parallel m}\frac{p^{2-a}}{(p-1)^2}
 \le 2\cdot\frac34=\frac32 .
\]
Only the factor for $p=2$ can exceed $3/4$. Since
$\phi(m)\le\deg\Delta_K=2g_K$, we obtain $m\le6g_K^2$.
Conversely, \eqref{eq:eventual} makes $c_k$ finitely supported by
\eqref{eq:link-general}. The product \eqref{eq:alex} then forces
all roots of $\Delta_K$ to be roots of unity.
\end{proof}

\subsection{Growth from homological traces}\label{subsec:trace-growth}
A fixed point of $g^n$ can belong to a shorter cycle whose index
changes sign under iteration. To count the cycles contributing
positive index to $g^n$, we sum the level identity over the
divisors of $n$. We give the argument for a general page, as we
will also use it in \Subsec{multi}.

\begin{lemma}[Growth from traces]\label{lem:trace-growth}
Suppose a compact connected return page with nonempty boundary
has cycle counts $E_n,P_n,M_n$ satisfying \eqref{eq:link-general}
with $s_n$ finitely supported and $A_K$ replaced by the induced
map $A$ on first homology. Suppose each orbit at level $n$ has
period at most $Cn$. If $A$ has spectral radius $R>1$, then
$X(T)\ge cR^{T/C}/T$ for some $c>0$ and all sufficiently large $T$.
If $+R$ is not an eigenvalue, the same bound holds for $Y(T)$,
possibly with a different constant.
\end{lemma}
\begin{proof}
Let $B_n$ count the interior cycles contributing positive index
to the $n$th iterate, counting each cycle once. Put
\[
 B_n=\sum_{j\mid n}E_j+
       \sum_{\substack{j\mid n\\ n/j\ {\rm odd}}}M_j,\qquad
 P_n^*=\sum_{j\mid n}P_j .
\]
In particular $B_n\le Y(Cn)$ and $P_n^*\le X(Cn)$.
Summing \eqref{eq:link-general} over $j\mid n$ cancels precisely
the negative hyperbolic cycles with $n/j$ even. Thus
\begin{equation}\label{eq:divisor-balance}
 B_n-P_n^*=\sum_{j\mid n}s_j+
 \frac1n\sum_{\ell\mid n}\phi(n/\ell)(1-\tr A^\ell).
\end{equation}
Here we used \eqref{eq:homological} and
$\sum_{r\mid m}\mu_{\rm M}(r)/r=\phi(m)/m$.
The weights $\phi(n/\ell)/n$ sum to one. For spectral radius
$R\ge1$ every proper divisor $\ell$ contributes a trace of size
$O(R^{n/2})$. Since $s_j$ has finite support, this gives
\begin{equation}\label{eq:divisor-trace}
 B_n-P_n^*=-\frac{\tr A^n}{n}+O(R^{n/2}).
\end{equation}

Now assume $R>1$. Write the distinct eigenvalues of modulus $R$
as $R\zeta_i$ with multiplicities $m_i$ and put
$u_n=\sum_i m_i\zeta_i^n\in\R$. Then
$\tr A^n=R^nu_n+o(R^n)$. Let $m_+$ be the multiplicity of $+R$,
possibly zero. On any block of $q$ consecutive integers, geometric
summation gives, uniformly in the starting point,
\[
 \sum u_j=q m_++O(1),\qquad
 \sum |u_j|^2=q\sum_i m_i^2+O(1).
\]
If $m_+>0$, every sufficiently long block contains a uniformly
positive value of $u_n$. Otherwise boundedness gives
$\sum|u_j|\gg q$, so the positive and negative parts both have
sums $\gg q$. Fix such a block length and take the block ending
at $\floor{T/C}$. At a uniformly positive value of $u_n$,
\eqref{eq:divisor-trace} gives $X(T)\ge P_n^*\gg R^n/n$.
If $m_+=0$, a uniformly negative value in the same block gives
$Y(T)\ge B_n\gg R^n/n$. In both cases $n=T/C+O(1)$.
\end{proof}

\subsection{Monodromy entropy and positive eigenvalues}\label{subsec:alex-pieces}
For a fibered knot $K$ in $\sphere$, let $h(K)$ be the minimum
entropy in the free isotopy class of its monodromy. We use the
unmarked page, allowing the boundary to move during the isotopy.
A standard Nielsen--Thurston representative realizes this minimum,
and
\begin{equation}\label{eq:monodromy-entropy}
 h(K)=\max\bigl(\{0\}\cup\{(\log\lambda_i)/d_i\}_i\bigr),
\end{equation}
where the pseudo-Anosov pieces have least periods $d_i$ and
first-return stretch factors $\lambda_i$. Indeed, a common power
fixing all pieces is still standard. Apply
\cite[Theorem~2.7, \S3.1 and Lemma~3.6]{Jiang} to this power,
use homotopy invariance of the Nielsen numbers and divide the
entropy by the power. For the disk the minimum is zero.

By the homological entropy bound \cite[Lemma~4.1]{BandBoyland},
every eigenvalue of $A_K$ has modulus at most $e^{h(K)}$.
When $h(K)>0$, the one eigenvalue that could obstruct the trace
argument at this rate is $+e^{h(K)}$. The next lemma excludes it
for the knots in \Thm{linking}.

\begin{lemma}[Positive eigenvalues and stretch factors]\label{lem:satellite-gap}
Under the hypotheses of \Thm{linking}, suppose $A_K$ has a real
eigenvalue $R>1$. In the Nielsen--Thurston decomposition of $g$
there is a pseudo-Anosov piece of least period $d$ whose first
return has stretch factor $\lambda>R^d$.
\end{lemma}

\begin{proof}
By \eqref{eq:monodromy-entropy} it suffices to prove $h(K)>\log R$.

The knot $K$ is fibered and realizes the Bennequin bound in the
standard tight contact structure on $\sphere$, since
$\operatorname{sl}(K)=2g_K-1$. Because $\sphere$ is atoroidal, the
standard tight contact structure has zero Giroux torsion. Thus the
open book of $K$ supports this structure and $K$ is strongly
quasipositive \cite[Corollary~1.2]{EVHM},
\cite[Proposition~2.1]{Hedden}.
To identify the open book, deform the phase on its collar to
the meridian angle near the boundary. Interpolate using a real
lift of $q_b-\theta$ and a radial cutoff. The angular derivative
stays positive, so this preserves the free monodromy class.
One may smooth the transverse knot by small isotopy and transport
the fibration to a truncated smooth exterior, using a product
collar. A sufficiently close smooth approximation of the projection
gives an equivalent bundle. Indeed, match circle values by sliding
a short time along a smooth field tangent to the boundary with
positive speed for both projections. The reverse matching gives
the inverse. This also identifies the fibrations during the collar
deformation by subdivision.

We now prove the inequality for all fibered strongly quasipositive
knots in $\sphere$ by induction on the fiber genus. A periodic
monodromy has no eigenvalue $R>1$.

\emph{Pseudo-Anosov monodromy.}
Write $\lambda=e^{h(K)}$ for the stretch factor. Apply
\cite[Lemma~4.3]{BandBoyland} to this connected orientable page.
If $R=\lambda$, the invariant foliations are orientable and the
monodromy preserves the unstable orientation. It then preserves
the stable orientation as well, since it preserves the
surface orientation.

The knot $K$ is hyperbolic by Thurston's hyperbolization theorem
for surface bundles. Let $n$ be the number of stable boundary
prongs. By \cite[Lemma~3.3]{BHS}, $n\ge2$ and the boundary-fixing
open book monodromy has fractional Dehn twist coefficient $1/n$.
Its pseudo-Anosov
representative therefore shifts the prongs by one place modulo $n$
\cite[\S2]{BHS}. For an oriented foliation the prongs point
alternately inwards and outwards, so this shift reverses the
stable orientation, a contradiction.

\emph{Reducible monodromy.}
Fix a standard representative $\varphi$ realizing $h(K)$ and
transport the meridian of $K$ through the free isotopy. Among the
middle circles of the reducing annuli, choose a minimal invariant
system for which each complementary first return is freely isotopic
to a periodic or pseudo-Anosov map. Cut along one orbit of $m$
circles adjacent to the piece containing $\partial S$. We give
the decomposition needed here directly (compare
\cite[\S4, especially Lemmas~4.2--4.4]{BHSat}).

Let $p:X_K\to\T$ be the mapping torus fibration of the knot
exterior. The suspension $T$ of the cuts is a connected closed,
locally flat surface of Euler characteristic zero. It separates $\sphere$
by mod-two Alexander duality, hence is two-sided and orientable,
so it is a torus. Write $\sphere=V\cup_T E$ with $K$ in $V$.

For a bundle over the circle with connected total space, the
number of fiber components is the index of the image of $H_1$
in $\Z$, since the monodromy permutes them transitively.
Apply this first to $p|_T$, whose fiber consists of the $m$ cuts.
Since $H_1(\sphere;\Z)=0$, Mayer--Vietoris gives a surjection
$H_1(T;\Z)\to H_1(E;\Z)$. Hence
\[
 p_*H_1(E;\Z)=p_*H_1(T;\Z)=m\Z.
\]
The fiber in $E$ therefore has $m$ cyclically permuted components,
each with one boundary circle. The fiber $F$ in $V\cap X_K$
is connected since the meridian of $K$ has degree one.

A loop on $T$ null-homotopic in $X_K$ has degree zero over
the base, hence represents a power of a cut. The exponent is
zero since the cut is essential and the page is $\pi_1$-injective.
Thus $T$ is incompressible in $X_K$ and $E$ cannot be a solid
torus. By Alexander's torus theorem
\cite[\S1.2]{Hatcher}, $V$ is a solid torus with core $C$.
To apply the smooth version, one may prescribe a product smoothing
near $T$, retain the given smoothing near $K$ and identify the
resulting sphere with the original one relative to $K$
\cite[Theorem~4.6 and Corollary~4.7 in the author's version]{Pardon}.

Lifting $p|_E$ to the $m$-fold cover of the base gives a connected
page $S_C$ with return $\varphi^m|_{S_C}$. The cuts bound these
pages in $E$, so they are preferred longitudes of $C$. They are
coherently oriented as fibers of $p|_T$. Orienting $C$ accordingly,
the boundary of $F$ gives $[K]=m[C]$ in $H_1(V;\Z)$.
Capping the cuts on $F$ replaces $E$ by the solid torus swept
out by the $m$ disks, with meridian glued to this longitude.
Thus $V$ becomes an unknotted solid torus in $\sphere$ and the
capped surface $S_P$ is a page of the zero-framed pattern knot $P$.

The genus formula $g_K=g_P+mg_C$ gives strict decrease on both
sides. Indeed $g_C>0$ by essentiality, and $m=1$, $g_P=0$ would
make $F$ an annulus and the cut boundary-parallel. Thus
$\chi(F)<0$, so $V\cap X_K$ cannot be a product $T^2\times[0,1]$
since its fundamental group contains $\pi_1(F)$. The satellite
decomposition is therefore essential. Both $P$ and $C$ are
strongly quasipositive by
\cite[proof of Lemma~4.12, Theorem~4.13 and Corollary~4.14
in the arXiv version]{Hayden}.
Since the cuts separate, the image of $H_1(F;\R)$ in
$H_1(S;\R)$ identifies with $H_1(S_P;\R)$ by killing the
cut classes. We obtain the equivariant splitting
\[
 H_1(S;\R)\cong H_1(S_P;\R)\oplus
            \bigoplus_{j=0}^{m-1}H_1(\varphi^j S_C;\R),
\]
so with $A_C=\varphi^m_*|_{H_1(S_C;\R)}$,
\[
 \det(I-tA_K)=\det(I-tA_P)\det(I-t^mA_C),\qquad g_K=g_P+mg_C.
\]
Project an $R$-eigenvector to these summands. If its component
on $S_P$ is nonzero, $R$ is an eigenvalue for $P$. Otherwise
$\varphi^m$ gives the eigenvalue $R^m$ on a companion page.

It remains to compare entropies. Restriction of $\varphi^m$ gives
$h(C)\le m h(K)$. To see that $h(P)\le h(K)$, extend $\varphi|_F$
radially over the capping disks. This represents the pattern
monodromy by the Alexander trick. The $m$th iterate on each disk
is a cone over a circle homeomorphism. It has zero entropy as a
factor of the product of that homeomorphism with the identity on
an interval.
Taking the maximum over $F$ and the invariant union of disks gives
the claim. Induction now yields
\[
 h(K)\ge h(P)>\log R\qquad\text{or}\qquad
 mh(K)\ge h(C)>\log(R^m),
\]
as required.
\end{proof}

\begin{proof}[Completion of the proof of Corollary~\ref{cor:alex}]
Write $\Lambda=e^{h(K)}$. A disk page has $\Lambda=1$ and
$\Delta_K=1$. Otherwise $A_K$ is symplectic of positive rank,
so its spectral radius $R$ is the largest root modulus of
$\Delta_K$, and $1\le R\le\Lambda$. It suffices to prove
\eqref{eq:alex-growth} for $\Lambda>1$.

If $R=\Lambda$, Lemma~\ref{lem:satellite-gap} excludes $+R$ as
an eigenvalue. Lemma~\ref{lem:trace-growth} with $C=C_K$ therefore
gives \eqref{eq:alex-growth} for both signs.

Suppose $R<\Lambda$. Take a piece attaining the maximum in
\eqref{eq:monodromy-entropy}. On the unmarked page take a
common power $q$ of the standard representative as in the proof
of Lemma~\ref{lem:surface-power}, fixing the pieces, sides,
boundary components and prongs. The stretch factor on the chosen
piece is then $\Lambda^q$. For every sufficiently large multiple $n$ of $q$,
Lemma~\ref{lem:surface-nielsen} on the unmarked page gives at least
$c_0\Lambda^n$ interior fixed points of $g^n$. Write $N(n)$ for
their total number and $N_+(n)$ for the number of positive index.
The boundary indices are nonpositive, so
\[
 2N_+(n)\ge N(n)+L(g^n)
          \ge c_0\Lambda^n-O(R^n).
\]
Return to the cycle counts $B_n,P_n^*$ of
\eqref{eq:divisor-balance}. Each cycle contributing positive index
accounts for at most $n$ points, so $B_n\ge N_+(n)/n\gg\Lambda^n/n$.
By \eqref{eq:divisor-trace},
$B_n-P_n^*=O(R^n/n+R^{n/2})=o(\Lambda^n/n)$, so the same lower
bound holds for $P_n^*$. Both counts involve only orbits of
period at most $C_Kn$ by \eqref{eq:link-period}. Taking
$n=q\floor{T/(qC_K)}=T/C_K+O(1)$ proves \eqref{eq:alex-growth}.

If the lower exponential growth rate of $\min\{X,Y\}$ is zero,
then $h(K)=0$ for every core. All roots of $\Delta_K$ therefore
have modulus one by reciprocity, and \Subsec{alex} gives
\eqref{eq:eventual}. We apply this conclusion to the examples of
\Thm{sharpness} in \Subsec{pair-types}.
\end{proof}

\subsection{Simultaneous linking numbers}\label{subsec:multi}
Under the hypotheses on $\Sigma$ in \Thm{linking}, let
$L=K_1\cup\cdots\cup K_\ell$ be a link of simple orbits with
$\ell\ge2$. Let $E_v,P_v,M_v$ count the simple orbits $Q$ off $L$
by type at linking vector $v=(\lk(Q,K_j))_j$.
For each $i$ define $w_i$ by $(w_i)_i=r_{K_i}$ and
$(w_i)_j=\lk(K_i,K_j)$ for $j\ne i$. Put
\[
 s_v=2\sum_{i:K_i\in\posset}\mathbf1_{\{v=w_i\}}
       +\sum_{i:K_i\in\negset}\mathbf1_{\{v=2w_i\}},
 \qquad x^v=\prod_{j=1}^\ell x_j^{v_j}.
\]
We take $v$ to have positive integer entries and set all counts
at other indices equal to zero.

\begin{proposition}[The multivariable product]\label{prop:multi}
The multivariable Alexander polynomial of $L$ has a polynomial
representative with constant term one. As a formal power series,
this representative satisfies
\begin{equation}\label{eq:multi}
 \Delta_L(x)=\prod_v (1-x^v)^{P_v-E_v+s_v}(1+x^v)^{M_v}.
\end{equation}
In particular $\Delta_L=1$ on each coordinate hyperplane. With
$d\mid v$ denoting divisibility of every entry,
\begin{equation}\label{eq:multi-balance}
 E_v+M_v-P_v=M_{v/2}+s_v+
 \sum_{d\mid v}\frac{\mu_{\rm M}(d)}d [x^{v/d}]\log\Delta_L(x).
\end{equation}
For a positive Hopf link $\Delta_L=1$, so only $M_{v/2}+s_v$
remains on the right, even for nonprimitive $v$.
If $\Delta_L(t^{a_1},\ldots,t^{a_\ell})$ has a root of modulus
greater than one for some positive primitive integer vector $a$,
then $\min\{X(T),Y(T)\}\ge e^{\delta T}$ for some $\delta>0$ and
all sufficiently large $T$.
\end{proposition}

\begin{proof}
Write $F$ for the product, well defined as a formal power series
by \eqref{eq:link-period} and finiteness at each level. We first
identify the one-variable specializations of $F$, then show that
these determine all its coefficients.

Fix an arbitrary primitive vector $a\in\Z_{>0}^{\ell}$, and for
each $i$ let $q_i$ be the phase of Proposition~\ref{lem:uniform-link}
for $K_i$. On the common blow-up the phase $\sum_i a_iq_i$ has
positive speed and meridional degrees $a_1,\ldots,a_\ell$ with
$\gcd(a_1,\ldots,a_\ell)=1$, so its fiber is connected by
Lemma~\ref{lem:suspension} and has interior cycles of least periods
$a\cdot v$. Over $K_i$ the meridional degree is $a_i$ and the
longitudinal degree in the zero-linking frame is
$\sum_{j\ne i}a_j\lk(K_i,K_j)$, whence $p+b\rho(F_T)=a\cdot w_i$ in
Lemma~\ref{lem:edge-index}, yielding precisely the stable cycles
counted by $s_v$ after grouping by $a\cdot v$.

With $A_a$ the induced action on $H_1$ of this fiber,
Lemma~\ref{lem:surface-inversion} applied to this page gives
\[
 F(t^{a_1},\ldots,t^{a_\ell})=\frac{\det(I-tA_a)}{1-t}.
\]
The positive deck generator of the cyclic cover acts by $A_a^{-1}$
in suspension coordinates. Thus $tI-A_a^{-1}$ presents its first
homology over $\Z[t,t^{-1}]$, and the order is $\det(I-tA_a)$ up
to a unit. For any Laurent representative $D$ of the Alexander
polynomial this order equals $(t-1)D(t^{a_1},\ldots,t^{a_\ell})$
up to a unit by \cite[Proposition~2.1]{Cimasoni}, since
$\gcd(a_i)=1$ and $\ell>1$. In particular $D\ne0$.

We still have to remove the ambiguity up to a unit in each
specialization. Take $a_j=N^{\ell-j}$ for large integers $N$.
In any nonzero Laurent series bounded below in each coordinate,
the lexicographically first term becomes the unique lowest term
for all large $N$. Indeed, after a monomial shift to
nonnegative exponents, take $N$ larger than every entry of the
first exponent vector. At the first differing coordinate, an
increase of one outweighs its entire remaining tail.

Let $cx^u$ be the first term of $D$. Since each specialization of
$F$ has constant term one, $c=\pm1$ and $F-c^{-1}x^{-u}D$
specializes to zero for all large $N$. It must therefore vanish.
Every nonconstant term of $F$ involves every variable.

With $b_v=E_v+M_v-P_v-M_{v/2}-s_v$, the exponents of $1-x^v$ are
$-b_v$, so $[x^v]\log F=\sum_{d\mid v}b_{v/d}/d$ and inversion over
common divisors yields \eqref{eq:multi-balance}; for the Hopf link,
the universal abelian cover of the exterior is contractible, giving
$\Delta_L=1$. Finally, \eqref{eq:link-period} gives
$T_Q\le C_a(a\cdot v)$ with $C_a=(\sum_i a_i/C_{K_i})^{-1}$.
The specified root produces an eigenvalue of $A_a$ of modulus less
than one, and since $A_a$ is an integral automorphism with
$|\det A_a|=1$, its spectral radius exceeds one. Because the
boundary correction has finite support, Lemma~\ref{lem:trace-growth}
gives an exponential lower bound for $X(T)$ and \eqref{eq:loss}
transfers it to both signs, possibly with a smaller exponent.
\end{proof}

\part{Realizations and sharpness}\label{part:realization}

We realize every triple in \eqref{eq:list} under strong convexity.
To attain the quadratic bounds for both signs, we create elliptic
and positive hyperbolic orbits in pairs and control the period
gap within each pair. The boundary term in \eqref{eq:link-general}
then distinguishes the two members at a single linking level.


\section{Prescribing the number of elliptic orbits}\label{sec:elliptic}

An irrational ellipsoid realizes the first triple in \eqref{eq:list}.
We next prescribe the finite elliptic count in the second family.

\begin{proposition}[Finitely many elliptic orbits]\label{prop:elliptic}
For every integer $m\ge0$ a strongly convex $C^2$ radial graph
satisfying \eqref{eq:nd} realizes $(m,\infty,\infty)$.
For any decomposition $m=a+2b$ with integers $a\ge1$, $b\ge0$,
one can take the graph centrally symmetric with $a$ invariant elliptic
orbits and $b$ antipodal pairs of distinct elliptic orbits.
In these symmetric realizations with $m\ge1$, the transverse
rotation numbers modulo one of all elliptic orbits apart from one
invariant axis may be prescribed independently as arbitrary
irrational classes, with one choice per invariant elliptic orbit or
exchanged elliptic pair.
\end{proposition}

For $m=0$ take the strongly convex $C^2$ example of
\cite[Theorem~1.1]{Shibata}. It encloses the origin and all its
orbits are hyperbolic, so \eqref{eq:nd} holds. By \Prop{surface}
there are infinitely many simple orbits, and \Thm{quadratic} gives
both signs.

For $m\ge1$ we prescribe a finite collection of cycles of a disk
map and make all other cycles hyperbolic. The perturbation fixes
the marked trajectories and their linearized equations
(Lemma~\ref{lem:disk-centers}). We then realize the square of the
disk map as a return map. Each marked elliptic fixed point gives
one invariant orbit and each marked elliptic two-cycle gives an
exchanged pair.

\subsection{Disk conventions}\label{subsec:disk-signs}
Write $D=\{w=x+iy\in\C:|w|\le1\}$,
$\Omega=\dd x\wedge\dd y$, $\lambda_D=(x\,\dd y-y\,\dd x)/2$,
$J(x,y)=(-y,x)$ and $R_\theta=\exp(\theta J)$.
For $H\in C^2(\T\times D)$ assume
\begin{equation}\label{eq:disk-collar}
  H(t,w)=\pi\beta |w|^2\quad (|w|\ge4/5),\qquad \beta\notin\Q .
\end{equation}
The time-one map $f_H$ of $\dot w=X_H=J\nabla_w H$ preserves
$\Omega$ since $\iota_{X_H}\Omega=-\dd_w H$. On the collar the
flow rotates through $2\pi\beta t$ by time $t$. We classify cycles
by the derivative over their least period.

\subsection{Insertion near one axis}\label{subsec:insertion}
\begin{lemma}[One disk and one axis]\label{cor:disk-power}
For $H$ as in \eqref{eq:disk-collar} and $d\in\{1,2\}$ there is a
strongly convex $C^2$ radial graph realizing the cycles of $f_H^d$
with their transverse returns up to conjugacy, together with one
additional irrationally elliptic orbit. If $H$ is smooth, the resulting
graph is smooth. It can be chosen centrally symmetric if $d=2$ or if
$d=1$ and $H(t+1/2,-w)=H(t,w)$.
\end{lemma}

\begin{proof}
In the insertion of \cite[Section~2.2]{Shibata} add a large integral
rotation $L$, odd for $d=2$ and even for $d=1$. Put
\begin{equation}\label{eq:disk-power}
 G(t,w)=\pi L|w|^2+d\,H(dt,R_{-2\pi Lt}w),\qquad b=L+d\beta .
\end{equation}
Then $b>0$ is irrational and
$D_w^2G\ge(2\pi L-d\|D_w^2H\|_\infty)I>0$.
For a trajectory $v$ of $H$, $R_{2\pi Lt}v(dt)$ solves the equation
for $G$, so $f_G=f_H^d$. In the symmetry cases $G(t+1/2,-w)=G(t,w)$.

Write $(z,w)\in\C^2$, $t=\arg z/(2\pi)$ and extend $G$ by the
collar formula. Choose a smooth radial cutoff $0\le\zeta(z)\le1$
supported in an annulus and equal to one near $\pi|z|^2=1$.
For small $\rho>0$ take the level $F=1$ of
\[
 F=\pi(|z|^2+b|w|^2)
   +\rho^2\zeta(z)\big[G(t,w/\rho)-\pi b|w/\rho|^2\big],
\]
extending the correction by zero near $z=0$. This preserves the
asserted symmetry. The bracket has compact spatial support and
bounded derivatives through order two in $(t,w/\rho)$, giving
\[
 D^2_{ww}F=(1-\zeta)2\pi b I+\zeta D^2_w G(t,w/\rho),\quad
 D^2_{zz}F=2\pi I+O(\rho^2),\quad D^2_{zw}F=O(\rho).
\]
The first block is uniformly positive, hence so is the Hessian
for small $\rho$. As $F$ is quadratic at infinity with minimum
zero at the origin, this gives a strongly convex regular radial graph.

For $|w|\le\rho$ on this level, $\pi|z|^2=1+O(\rho^2)$, so
$\zeta=1$. In coordinates $(t,v)$ with $w=\rho v$,
\begin{equation}\label{eq:inserted-form}
 \ambient|_{F=1}=(1-\rho^2G)\,\dd t+\rho^2\lambda_D,\qquad
 \dd(\ambient|_{F=1})=\rho^2(\Omega+\dd t\wedge\dd_vG).
\end{equation}
The kernel is spanned by $\partial_t+X_G$, on which the first form
has value $1+\rho^2(\lambda_D(X_G)-G)>0$. Thus the first return to
$t=0$ is $f_G$ with bounded $C^1$ return time. Lemma~\ref{lem:cycles}
applies even to degenerate returns. The collar is invariant and
aperiodic. Outside, the ellipsoid flow of angular velocities
$2\pi,2\pi b$ has only the untouched axis as a simple orbit, of
transverse rotation $1/b$ turns in the zero-linking frame
given by the other complex coordinate.
\end{proof}

\subsection{Changing the type of a cycle}\label{subsec:change-type}
We adapt \cite[Lemmas~3.1--3.2]{Shibata}. To change an elliptic
cycle into a negative hyperbolic one, we first move the return
to trace $-2$, then split the double multiplier $-1$. Along the
whole path we must avoid the multiplier $1$ to rule out new
cycles near the one being changed.

For a smooth $q$-periodic symmetric real $2\times2$ matrix function
$A$ write
$\dot\Phi_A=JA\Phi_A$, $\Phi_A(0)=I$ and
$\mathcal M(A)=\Phi_A(q)$. The matrices $\Phi_A$ have determinant
one as $\tr(JA)=0$. We use Euclidean operator norms.

\begin{lemma}[A path avoiding the multiplier one]\label{lem:trace-path}
If $-2\le\tr\mathcal M(A)<2$, there is a smooth $q$-periodic
symmetric matrix function $B$ such that
\begin{equation}\label{eq:trace-path}
 \|B\|_\infty<\pi/q,\qquad
 \tr\mathcal M(A+uB)<2\quad(0\le u\le1),\qquad
 \tr\mathcal M(A+B)<-2 .
\end{equation}
The constant $\pi$ is optimal.
\end{lemma}

\begin{proof}
Put $\Phi_s=\Phi_{A+sI}$, $M_s=\Phi_s(q)$ and $D(s)=\tr M_s$.
Variation of constants and cyclicity of the trace give
\[
 D'(s)=\int_0^q\tr(N_s(t)J)\,\dd t,\qquad
 N_s(t)=\Phi_s(t)M_s\Phi_s(t)^{-1}.
\]
For $N=\left(\begin{smallmatrix}a&b\\c&d\end{smallmatrix}\right)
\in{\rm SL}(2,\R)$,
\[
 (\tr(NJ))^2=(b-c)^2=4-(\tr N)^2+(a-d)^2+(b+c)^2 .
\]
Since $\tr N_s(t)=D(s)$, the integrand has constant sign in $t$
when $|D(s)|<2$. Hence $|D'|\ge q\sqrt{4-D^2}$, or
$|\theta'|\ge q$ for $\theta=\arccos(D/2)$.

If $D(0)=-2$, take $s_*=0$. Otherwise $\theta'$ has constant
sign on the component of $\{|D|<2\}$ containing zero. In the
direction of increasing $\theta$ this interval ends at some
$s_*$ with
\[
 D(s_*)=-2,\qquad |s_*|\le(\pi-\theta(0))/q<\pi/q .
\]

Write $\Phi=\Phi_{s_*}$. In an orthonormal basis starting with a
$-1$ eigenvector of $M_{s_*}$, let $U=\operatorname{diag}(1,-1)$.
Choose $\eta\in C^\infty_c((0,q))$ of integral one and extend
$B=s_*I-\nu\eta J\Phi U\Phi^{-1}$ periodically. It is symmetric
since $\Phi U\Phi^{-1}$ is traceless. In the frame $\Phi$ the
perturbed equation becomes $\dot v=\nu\eta Uv$. As $M_{s_*}$ is
upper triangular in the chosen basis,
$\tr(M_{s_*}\exp(\nu U))=-2\cosh\nu<-2$ for $\nu\ne0$.
At $\nu=0$ the first two inequalities in \eqref{eq:trace-path}
hold strictly, so they persist for all small $\nu$ by compactness
of $[0,1]$.

For sharpness take $A=\delta I$ with $0<q\delta<\pi$.
If $\tr\mathcal M(A+B)<-2$, start the perturbed equation at
a real eigenvector of $\mathcal M(A+B)$. The eigenvalue is
negative, so the solution turns through an odd multiple of $\pi$
in time $q$. Its angular speed in absolute value is at most
$\delta+\|B\|_\infty$, so $q\|B\|_\infty\ge\pi-q\delta$.
Let $\delta\downarrow0$.
\end{proof}

Represent each cycle of least period $q$ by a solution $p$.
Uniqueness and minimality of $q$ imply that the curve
$t\mapsto(t\bmod1,p(t))$ on $\R/q\Z$ is embedded. Curves from
different cycles are disjoint. We use the flat metric and the full
Hessian in $(t,w)$. Here the $C^k$ norm is the maximum of the
supremum norms of the derivatives of orders zero through $k$,
using the operator norm for each derivative.

\begin{lemma}[Local change with a fixed period bound]\label{lem:disk-local}
Suppose $H$ is smooth, satisfies \eqref{eq:disk-collar}, and
$\Fix(f_H^n)$ is finite for $1\le n<2M$, where $M\ge1$ is an integer.
Select any cycles of least periods $M\le q<2M$ with return trace
in $[-2,2)$. For every $\eps>0$ there is a smooth perturbation $W$
supported in arbitrarily small disjoint neighborhoods of their curves,
away from the collar, such that
\begin{equation}\label{eq:disk-estimates}
 \|W\|_{C^1}<\eps,\qquad
 \|D^2W\|_\infty<(1+V^2)\pi/M,\qquad
 V=\|\nabla_w H\|_\infty .
\end{equation}
The selected cycles become negative hyperbolic. For $1\le n<2M$,
$\Fix(f_{H+W}^n)=\Fix(f_H^n)$ with the same parametrized solutions.
The two-jet of $H$ along unselected cycles in this range is unchanged.
\end{lemma}

\begin{proof}
For each selected trajectory $p$ of least period $q$, apply
Lemma~\ref{lem:trace-path} to $A(t)=D_w^2H(t,p(t))$. Use the
corresponding time shifts of $A,B$ on the other branches. This
conjugates the monodromy, so on every branch
\begin{equation}\label{eq:branch-gap}
 \ker(I-\mathcal M(A+uB))=\{0\}\qquad(0\le u\le1).
\end{equation}

We cut off the quadratic perturbation on a logarithmic scale so
that its Hessian follows the path in \eqref{eq:trace-path}.
Take a smooth nonincreasing $\chi$ equal to one on $(-\infty,-1]$
and zero on $[0,\infty)$. For $0<r<e^{-1}$ put $R=|\log r|$ and
$\xi(s)=\chi(\log(s/r)/R)$ for $s>0$, with $\xi(0)=1$.
Then $s|\xi'|+s^2|\xi''|\le C/R$. Writing $q_p$ for the least
period of $p$, set
\[
 W_p(t,w)=\tfrac12\xi(|h|)\langle B(t)h,h\rangle,\qquad
 h=w-p(t),\qquad W(t,w)=\sum_p\sum_{i=0}^{q_p-1}W_p(t+i,w).
\]
Translation by one permutes the terms. For small $r$ the supports
at each phase are disjoint and miss the collar and all other curves
of periods below $2M$, by compactness. The values and gradients
vanish on the selected curves, and the spatial Hessians equal the
prescribed $B$. Hence the solutions persist with the required types.

At fixed $h$ the first two time derivatives of $W_p$ are $O(r^2)$,
the $h$-gradient and its time derivative are $O(r)$, and the spatial
Hessian is $\xi B+O(1/R)$ by the cutoff estimates.
Returning to $(t,w)$ gives
\[
 D^2W_p=P^T\xi B P+O(r+1/R),\qquad
 P=(-\dot p,I),\qquad \|W_p\|_{C^1}=O(r).
\]
The term with $\ddot p$ is $O(r)$. Since $\|P\|^2\le1+V^2$ and
each of the finitely many $B$ satisfies $\|B\|_\infty<\pi/q_p$,
disjointness gives \eqref{eq:disk-estimates} for all small $r$.

Suppose new solutions of integer period below $2M$ occur along
a sequence $r\downarrow0$. Pass to a common period $n$. As $W\to0$ in
$C^1$, compactness and continuous dependence give uniform convergence
on $[0,n]$ to an old periodic solution. Each new solution meets a
perturbation tube, so the limit meets a selected branch $p$ and
coincides with it by uniqueness. Thus $q_p\mid n$, whence $n=q_p$
since $q_p\ge M$. No other branch now contributes along the sequence.

Write a new solution as $p+h$, put $\rho=\|h\|_\infty>0$ and
$u=\xi(\rho)$. We can freeze the cutoff at $u$ because
\[
 |(\xi(|h|)-u)h|\le \frac{C}{R}|h|\log\frac{\rho}{|h|}
                  \le \frac{C\rho}{eR},
\]
with value zero at $h=0$. Differentiating the cutoff contributes
$O(|h|/R)$ to the spatial gradient. Taylor expansion therefore gives
\[
 z=h/\rho,\qquad
 \dot z=J(A+uB)z+O(\rho+1/R),\qquad \|z\|_\infty=1 .
\]
Along a subsequence $u$ converges in $[0,1]$ and $z$ converges
uniformly by equicontinuity. The limit is a nonzero $q_p$-periodic
solution of the limiting linear equation, contradicting
\eqref{eq:branch-gap}.
\end{proof}

\subsection{Preserving prescribed cycles}\label{subsec:disk-relative}
Consider a smooth time-periodic Hamiltonian on a disk or annulus
with invariant boundary and no periodic boundary points.
Fix a finite set of marked periodic trajectories, including
every branch at each phase, together with an optional invariant closed collar
without periodic points.

\begin{lemma}[Removing degeneracies of least period $n$]\label{lem:primitive-perturb}
Suppose all shorter iterates are nondegenerate and every degenerate
fixed point of the $n$th iterate has least period $n$ and does not lie
on a marked trajectory. An arbitrarily small smooth perturbation supported
in the interior away from the marked trajectories, the chosen collar and
all shorter periodic trajectories
makes the $n$th iterate nondegenerate without changing the shorter
fixed sets.
\end{lemma}

\begin{proof}
Write $f$ for the time-one map, whose shorter fixed sets are finite
by compactness and isolation. For a degenerate fixed point of $f^n$,
choose a tube in time and space along one branch on a short interval
in $(0,1)$, disjoint from the marked trajectories, the chosen collar,
all shorter periodic trajectories and the other $n-1$ branches, and
transport area coordinates $z$ centered on that branch by the flow.
In these coordinates the original field vanishes and an added
Hamiltonian acts by its Hamiltonian field; taking $\eta(t)z_1$ and
$\eta(t)z_2$ with smooth spatial cutoffs equal to one near the branch
and a smooth time cutoff of integral one in the interval, extended
by zero and periodically, yields first variations giving independent
translations. Since the branch is visited just once, invertibility
of the remaining flow derivative gives surjectivity at the time-$n$
endpoint.

Finitely many pairs suffice by compactness of the degeneracy set.
For joint parameters $a$, the map $(a,x)\mapsto (x,f_a^n(x))$ is
transverse to the diagonal at $a=0$ (using the spatial derivative at
nondegenerate points), and this transversality persists for small $a$
by compactness, with no boundary coincidences. Applying Sard's
theorem to the projection of the coincidence set produces arbitrarily
small regular parameters. Shorter solutions persist unchanged and
are locally unique by the implicit function theorem, while
compactness excludes new shorter solutions elsewhere.
\end{proof}

\begin{lemma}[Relative hyperbolization on the disk]\label{lem:disk-centers}
Let $H_0$ be smooth and satisfy \eqref{eq:disk-collar}. Mark
finitely many cycles of $f_{H_0}$, each nondegenerate in every
iterate. Suppose all unmarked cycles of least period less than
$M_0\in\N$ are hyperbolic. This condition is vacuous for $M_0=1$.

For every $\eps>0$ there is $H\in C^2(\T\times D)$ equal to
$H_0$ on the collar and agreeing with $H_0$ through order two
along every marked trajectory and every trajectory of $H_0$ of
least period below $M_0$. No new cycles of least period below
$M_0$ occur, and every unmarked cycle of $f_H$ is hyperbolic.
With $V_0=\|\nabla_w H_0\|_\infty$, we can arrange
\begin{equation}\label{eq:relative-hessian}
 \|H-H_0\|_{C^1}<\eps,\qquad
 \|D^2(H-H_0)\|_\infty
 <\frac{2\pi(1+V_0^2)}{M_0}+\eps .
\end{equation}
\end{lemma}

\begin{proof}
We treat the intervals $[M_j,2M_j)$ with $M_j=2^jM_0$.
Two features of these intervals are useful. Every proper divisor
of a period in the interval is less than $M_j$, and the costs
$1/M_j$ in Lemma~\ref{lem:disk-local} are summable.

\emph{One step.}
Suppose $H_j$ is smooth and all unmarked cycles of least period
below $M=M_j$ are hyperbolic. For $n=M,\ldots,2M-1$ apply
Lemma~\ref{lem:primitive-perturb} in order. A fixed point of
the $n$th iterate with smaller least period has period below $M$,
so its return at $n$ is nondegenerate. The same holds for every
marked point fixed by this iterate. Thus we obtain a smooth
$\widehat H_j$ arbitrarily $C^2$ close to $H_j$ with finite
nondegenerate fixed sets through iterate $2M-1$.

Every unmarked nonhyperbolic cycle of least period below $2M$
now has least period in $[M,2M)$ and trace in $[-2,2)$.
Apply Lemma~\ref{lem:disk-local} to all of them at once, obtaining
$H_{j+1}=\widehat H_j+W_j$. We take the tubes small enough to
miss even the marked trajectories of period at least $2M$.
Both perturbations thus avoid all marked trajectories, the collar
and all trajectories of period below $M$. Every unmarked cycle
below $2M$ is now hyperbolic. All later steps preserve the
trajectories below $2M$ and the two-jet of the Hamiltonian along
them.

\emph{Passage to the limit.}
We use $C^1$ neighborhoods to exclude new periodic points in the
limit and the Hessian estimate to obtain $C^2$ convergence.
Choose $0<\eta<\eps$ so small that
\[
 \frac{2\pi}{M_0}\big(1+(V_0+\eta)^2\big)+\eta
 <\frac{2\pi}{M_0}(1+V_0^2)+\eps .
\]
Before step $j$ take a closed $C^1$ ball $\mathcal B_j$ about
$H_j$ among $C^2$ Hamiltonians with the same collar, inside the
preceding ball when $j>0$. Choose its radius $r_j>0$ so that
for every $K\in\mathcal B_j$,
\begin{equation}\label{eq:disk-tail}
 \Fix(f_K^n)\subset
 \mathcal N_{2^{-j}}\big(\Fix(f_{H_j}^n)\big)
 \qquad(1\le n<M_j),
\end{equation}
where $\mathcal N_s$ denotes the open $s$-neighborhood.
Indeed, each old displacement is bounded away from zero on the
compact complement of this neighborhood. Gronwall's inequality
with the fixed field of $H_j$ gives uniform convergence of the
finite-time maps as $K\to H_j$ in $C^1$.

Take $\|\widehat H_j-H_j\|_{C^2}$ and $\|W_j\|_{C^1}$ both
below $\min\{r_j/4,2^{-j-2}\eta\}$. Then $H_{j+1}$ lies in the
interior of $\mathcal B_j$, so the balls can be nested.
The $C^1$ increments sum to less than $\eta$, whence
$\|\nabla_w\widehat H_j\|_\infty\le V_0+\eta$. By
\eqref{eq:disk-estimates},
\[
 \sum_{j\ge0}\|D^2(H_{j+1}-H_j)\|_\infty
 \le \eta+\pi\big(1+(V_0+\eta)^2\big)\sum_{j\ge0}M_j^{-1}.
\]
Since the last sum is $2/M_0$, the sequence converges in $C^2$
to a Hamiltonian $H$ satisfying \eqref{eq:relative-hessian}.

For fixed $n$ the finite sets $\Fix(f_{H_j}^n)$ stabilize once
$M_j>n$. The stabilized trajectories persist with their return
derivatives by preservation of the two-jets. Conversely $H$ belongs
to every $\mathcal B_j$, so \eqref{eq:disk-tail} puts each point of
$\Fix(f_H^n)$ arbitrarily close to this same finite set. Thus the
fixed sets agree, also for every divisor of $n$, which preserves
the least periods and proves the lemma.
\end{proof}

\begin{proof}[Proof of \Prop{elliptic} for $m\ge1$]
Fix $m=a+2b$ with $a\ge1$ and choose any irrational $\beta>0$.
Choose $a+b$ disjoint disks in $|w|<4/5$. In each of the first
$a$ disks take the constant trajectory at its center. In each
remaining disk take a circle $p(t)=c+r e^{\pi it}$ of least period
two about its center $c$, with $r>0$ small. Near each trajectory
$p$ put $h=w-p(t)$ and set
\[
 H_0(t,w)=\langle-J\dot p(t),h\rangle+Q_p(h).
\]
Take $Q_p(h)=h_1h_2$ for one constant trajectory and
$Q_p(h)=\pi\vartheta_p|h|^2$ for all others, with the irrational
$\vartheta_p$ chosen independently. Cut off the differences from
$\pi\beta|w|^2$ in disjoint tubes, using both time shifts on each
two-cycle as in Lemma~\ref{lem:disk-local}. This gives a smooth
one-periodic Hamiltonian with \eqref{eq:disk-collar}.

The linear term gives $J\nabla_wH_0(t,p(t))=\dot p(t)$ and the
spatial Hessian along $p$ is $D^2Q_p$. Thus one fixed point has
return $\operatorname{diag}(e^{-1},e)$ and each other prescribed
cycle of period $q$ has return $R_{2\pi q\vartheta_p}$.
Mark all these cycles and apply Lemma~\ref{lem:disk-centers} with
$M_0=1$. The only elliptic cycles of $f_H$ are now the $a-1$
marked elliptic fixed points and the $b$ marked two-cycles.

Apply Lemma~\ref{cor:disk-power} with $d=2$.
In \eqref{eq:disk-power} the angular evolution through a half-turn
followed by the antipodal map induces $f=f_H$ on the section,
since $R_{\pi L}=-I$. Thus the antipodal action on orbits is given
by $f$ on the cycles of the full return $g=f^2$. An $f$-cycle of
length $q$ and return $P$ splits into $s=\gcd(2,q)$ cycles of $g$
of length $q/s$ with return conjugate to $P^{2/s}$. For odd $q$
the antipodal map preserves the lifted orbit. For even $q$ it
exchanges the two lifts. This accounts for all cycles of $g$ and
preserves nondegeneracy of every iterate.
The extra elliptic axis is invariant, giving $a$ invariant elliptic
orbits and $b$ exchanged pairs.

For each marked elliptic cycle of period $q=1,2$, the lifted
return is symplectically conjugate to $R_{4\pi\vartheta_p}$ by
\eqref{eq:inserted-form}. Thus $2\vartheta_p\bmod1$ is freely
prescribed. The marked hyperbolic fixed point gives a positive
hyperbolic orbit. Finiteness is excluded by \Prop{surface}, and
\Thm{quadratic} gives both hyperbolic signs infinitely often.
\end{proof}


\section{Prescribing the number of negative hyperbolic orbits}\label{sec:negative}

\begin{proposition}[Finitely many negative hyperbolic orbits]\label{prop:negative}
For each integer $n\ge0$ there is a strongly convex $C^\infty$ radial
graph satisfying \eqref{eq:nd} with
$(E,\Hp,\Hm)=(\infty,\infty,n)$. For even $n$ the graph can be
chosen centrally symmetric.
\end{proposition}

The perturbation in \Sec{elliptic} can create negative hyperbolic
orbits. Here we must keep their number fixed. For $n\ge1$ we
create them by half-turns in a disk. Each subsequent splitting
adds an elliptic and a positive hyperbolic orbit and pushes new
resonances beyond the current period bound. Increasing the bound
exhausts the closed orbits of the limit.

For $n=0$ we start directly from the ellipsoid model in
\Subsec{quotient-map}. Fix $n\ge1$ for the half-turn construction.

\subsection{Resonant tori and bounded periods}\label{subsec:resonances}
Let $\alpha$ be a smooth contact form on a closed three-manifold $M$.
We shall use product charts $J_0\times\T^2$ with $J_0$ an open interval,
angles measured in turns, and
\begin{equation}\label{eq:torus-chart}
 \dd\alpha=\dd s\wedge\big(f(s)\,\dd u+g(s)\,\dd v\big),
 \qquad (f(s),g(s))\ne (0,0).
\end{equation}
The characteristic direction $[g(s):-f(s)]\in\mathbb{RP}^1$ is the
line tangent to the Reeb trajectories. A level torus is
\emph{resonant} if this line contains a nonzero integral vector.
We require the derivative of the direction to be nonzero at every
resonance in the chart. The form $\alpha$ itself may depend on both
angles. At each finite stage we assume that every simple orbit is
either nondegenerate in all iterates or lies on a resonant torus
in such a chart. We call the orbits off these tori \emph{isolated}
in the sense of local uniqueness at each fixed return time
(Lemma~\ref{lem:local}). Orbits of unbounded period may still
accumulate on them.

\begin{lemma}[Finiteness at a fixed bound]\label{lem:torus-finite}
Under this hypothesis distinct resonant tori are disjoint. Each is
foliated by degenerate simple orbits with a common least period.
For any $L>0$ only finitely many such tori and finitely many simple
orbits off them have least period at most $L$.
\end{lemma}

\begin{proof}
Parallel primitive circles on each resonant torus have the same
positive action by Stokes, as $\dd\alpha$ vanishes on the torus.
Their common return fixes a curve in a transverse disk, giving
the eigenvalue one. On a compact subinterval of the chart, angular
speeds are bounded, so returns through $L$ have only finitely many
possible integer displacements. Near a given resonance the
direction is injective, so we can shrink the chart to exclude all
other resonances of period at most $L$.

Now suppose two resonant tori meet, so their common orbit gives them
the same least period $P$. Taking $L=P$ in the first chart shows
that all nearby points of the second torus lie on the first, and
interchanging the charts shows that the intersection is open in both
tori; since it is also closed, the two tori coincide.

If the asserted finiteness failed, points on distinct tori or
isolated orbits of periods at most $L$ would accumulate at a return
of positive time at most $L$ by compactness and Lemma~\ref{lem:flow}.
The local argument above excludes a limit on a resonant torus, while
at an isolated orbit the limiting return (possibly multiple) is
nondegenerate, contradicting Lemma~\ref{lem:local}.
\end{proof}

\subsection{Half-turns in the initial disk}\label{subsec:halfturns}
We use the disk conventions of \Subsec{disk-signs} and the rotating
coordinates of \cite[Section~4.1]{Shibata}. Write $\phi_U^t$ for the flow
of $J\nabla U$.

\begin{lemma}[The prescribed centers]\label{lem:halfturns}
There are smooth Hamiltonians $H_a$, $a>0$, equal to
$(\pi+a)|w|^2/2$ on $|w|\ge4/5$, with $H_a(t+1/2,-w)=H_a(t,w)$
for even $n$. Outside a countable set of parameters, the critical
points of the models below give $(n,n-1,n)$ cycles in the order
$(E,\Hp,\Hm)$.
Every other periodic point lies on a regular level circle preserved
after one or two disk returns.
\end{lemma}

\begin{proof}
Put $Q(w)=|w|^2/2$. We first construct an even function $U_m$
with $m$ minima and $m-1$ saddles, exactly quadratic near each
critical point. We shall use $U=U_n$ on the disk and $K=U_2$
in each insertion.

Choose $2m-1$ distinct points in $(-1,1)$ symmetric about zero.
Take a smooth even function $f_m$ equal to $x^2/2$ for $|x|\ge1$
whose only critical points are the chosen points, alternately
minima and maxima starting with a minimum. Near each such point
$b$ require $f_m'(x)=\pm(x-b)$ with the corresponding sign.
Indeed, on the positive half-line interpolate between consecutive
affine derivatives, ending with $x$, by smooth convex combinations.
On each intervening interval the two functions have the same sign.
Extend the derivative by oddness and fix the integration constant
by $f_m(1)=1/2$.

Let $\chi$ be a smooth even cutoff supported in $|y|<1/2$ and
equal to one near zero. For small $\delta>0$ set
\begin{equation}\label{eq:two-wells}
 U_m(x,y)=Q(x,y)+\delta^2\chi(y)
      \big(f_m(x/\delta)-x^2/(2\delta^2)\big).
\end{equation}
The correction is supported in $|w|<4/5$. Its $y$-derivative is
$O(\delta^2)$ and vanishes near the $x$-axis, so $(U_m)_y$ has
the sign of $y$ for $y\ne0$. Near the axis
$U_m=\delta^2 f_m(x/\delta)+y^2/2$. Thus the critical points
are $(\delta b,0)$ with Hessians $I$ at minima and
$\operatorname{diag}(-1,1)$ at saddles. For even $m$ the origin
is a saddle and the minima occur in opposite pairs.

Set $H_a=(\pi+a)U$. Take pairwise disjoint closed disks in the quadratic
neighborhoods of the $n$ minima, all inside $|w|<4/5$. For even
$n$ take opposite disks of equal radius in each pair.
In the chart $w=p+rv$ at such a minimum put
\begin{equation}\label{eq:halfturn}
 H_a(t,p+rv)=(\pi+a)U(p)
          +r^2\big(\pi Q(v)+aK(R_{-\pi t}v)\big).
\end{equation}
For even $n$ use this chart on the first disk of each pair and
the chart $w=-p-rR_{\pi/2}v$ on its partner, with the same right-hand
side. Since $K$ is even, the time dependence is one-periodic.
The formulas match the exterior on collars, and the second chart
gives $H_a(t,-p-rv)=H_a(t+1/2,p+rv)$ in the first coordinates.
This proves the symmetry.

The constant spatial scaling cancels the factor $r^2$ in the
Hamiltonian equation in either chart. Substituting $v=R_{\pi t}u$
cancels the term $\pi Jv$, leaving $\dot u=aJ\nabla K(u)$.
The time-one map in each disk is $-\phi_K^a$, with square
$\phi_K^{2a}$ since $K$ is even. The saddle at zero gives a fixed
point with multipliers $-e^{\pm a}$. The minima are exchanged,
giving just one cycle of least period two with multipliers
$\exp(\pm 2ia)$. The complement of the disks is invariant, with
return $\phi_U^{\pi+a}$. Its saddles give positive hyperbolic
fixed points with multipliers $e^{\pm(\pi+a)}$. For $a/\pi$
irrational the two-cycles are irrationally elliptic and the
rotating collars have no periodic points.

Every other periodic point lies on a periodic trajectory of the
corresponding autonomous flow, as one sees inside the disks by
squaring the return map. By uniqueness the trajectory is a regular
circle in its level set. Inside an insertion the return map takes
this circle to its negative, which either coincides with it or is
disjoint from it.
\end{proof}

Let $P_F(s)$ be the least autonomous period on a chosen regular
circle of $F=s$.

\begin{lemma}[Regular circles and the first resonances]\label{lem:circle-twist}
One can choose $a$ in Lemma~\ref{lem:halfturns} so that on the
annuli of regular circles the return to a given component has
rotation number, with the indicated real lift,
\begin{equation}\label{eq:circle-slopes}
 \omega(s)=
 \begin{cases}
   (\pi+a)/P_U(s) & \text{in the exterior},\\
   1/2+a/P_K(s) & \text{on a circle invariant under negation},\\
   2a/P_K(s) & \text{on either of two exchanged circles}.
 \end{cases}
\end{equation}
The last two lines apply inside an insertion. Whenever $\omega(s)$
is rational, $\omega'(s)\ne0$. Infinitely many rational values occur.
\end{lemma}

\begin{proof}
The boundary collars contain no periodic points. Flowing an
interior regular circle by $\nabla F/|\nabla F|^2$ gives a smooth
family $C_s\subset F^{-1}(s)$, even if other components at the
same level are singular. Thus $P_F(s)=\int_{C_s}\dd\ell/|\nabla F|$
is smooth.
Measuring angle by flow time from a smooth local section divided by
$P_F$, and noting that for $K$ negation commutes with the flow and
acts freely (hence by a half-turn) on any invariant circle while
exchanged circles require two returns, proves \eqref{eq:circle-slopes}.

A countable collection of these annuli, independent of $a$, suffices
by second countability. Each slope is affine in $a$ with positive
derivative. For $b\in\Q$ solve $\omega(s,a_b(s))=b$ allowing real
parameters. Since $a_b'=-\partial_s\omega/\partial_a\omega$ at the
solution, Sard's theorem excludes a null set of bad parameters per
annulus and rational number. Choose $a>0$ outside their union and
the previous countable set.

Put $c=K(0)<1/2$. Near the saddle $K=c+(y^2-x^2)/2$.
Fix $x_0>0$ small and then take $\xi>0$ so small that
$c+\xi<1/2$ and the arc $y=\sqrt{2\xi+x^2}$, $0\le x\le x_0$,
lies in this quadratic chart. The regular level $K=c+\xi$ misses
the boundary and, by the sign of $K_y$, crosses the $y$-axis
only at $(0,\pm\sqrt{2\xi})$. Both crossings are transverse
and lie on the same circle, since each circle crosses the axis
an even number of times. This circle is invariant under negation,
and the indicated arc gives
\[
 P_K(c+\xi)\ge\int_0^{x_0}\frac{\dd x}{\sqrt{2\xi+x^2}}
                  \longrightarrow\infty\qquad(\xi\downarrow0).
\]
Hence the slope approaches $1/2$ from above and takes infinitely
many rational values.
\end{proof}

\begin{lemma}[The initial contact form]\label{lem:negative-start}
There is a smooth strongly convex radial graph $\Sigma_*$ whose
restricted form $\lambda_*=\ambient|_{\Sigma_*}$ satisfies the
hypothesis of Lemma~\ref{lem:torus-finite} and has resonant tori.
The numbers of simple orbits off these tori, in the order
$(E,\Hp,\Hm)$, are
\begin{equation}\label{eq:seed-count}
(n+1,n-1,n).
\end{equation}
For even $n$ the graph is centrally symmetric and the descended
form on the antipodal quotient also satisfies the hypothesis and
has resonant tori.
\end{lemma}

\begin{proof}
Use Lemma~\ref{cor:disk-power} with $d=1$, large even $L$ and
$H_a$ as above. The untouched axis is irrationally elliptic.
In \eqref{eq:inserted-form}, reversing the rotation $R_{2\pi Lt}$
recovers the characteristic equation of $H_a$. The section $t=0$ carries area
$\rho^2\Omega$. In the normalized angle $\theta$ on a regular
annulus this equals $\dd I\wedge\dd\theta$, where
$I'(s)=\rho^2 r^2P_F(s)>0$ for a disk of scale $r$ ($r=1$ outside).
Indeed, contraction of unscaled area by
$P_F(s)^{-1}\partial_\theta$ gives $-\dd s$.

Let $\ell=1$ or $2$ be the number of disk returns in
\eqref{eq:circle-slopes}. Transport by the characteristic field
for angular time $\ell u$, $0\le u\le1$. The only identification
is $(1,I,\theta)\sim(0,I,\theta+\omega(I))$. Indeed, a coincidence
requires an integer time difference, and when $\ell=2$ a single
turn reaches the disjoint partner annulus. The pulled-back
$\dd\lambda_*$ remains $\dd I\wedge\dd\theta$ by closedness and
vanishing contraction with $\partial_u$. The angular coordinate
$\psi=\theta+u\omega(I)$ is smooth across the seam by time
periodicity, and gives
\begin{equation}\label{eq:torus-suspension}
 \dd\lambda_*=\dd I\wedge(\dd\psi-\omega(I)\,\dd u).
\end{equation}
This verifies \eqref{eq:torus-chart} and the derivative condition
by Lemma~\ref{lem:circle-twist}. The list in \eqref{eq:seed-count}
now follows from Lemma~\ref{lem:halfturns} and the additional axis.

For even $n$, the antipodal map acts in these rotating coordinates
by $(t,w)\mapsto(t+1/2,-w)$. The evolution preserves each inserted
disk while the involution exchanges disks, so one representative
of each pair gives the quotient chart. Outside, $U$ is autonomous
and even. By the equivariant gradient trivialization each annulus
may be taken invariant or disjoint from its negative. In the
disjoint case again use one representative. In the invariant
case $\ell=1$ and $\psi$ is normalized flow time on the exterior
circle. Negation acts by a half-turn since the origin is a saddle.
Thus $(u,\psi)$ is translated by $(1/2,1/2)$.
The coordinates $u'=2u$, $v'=\psi-u$ identify precisely these pairs,
and the descended differential is
\[
 \dd I\wedge\big(\dd v'-(\omega(I)-1)\,\dd u'/2\big).
\]
The new slope is rational exactly when $\omega(I)$ is rational,
and its derivative $\omega'(I)/2$ is nonzero at each resonance.
Every closed orbit downstairs lifts to a closed orbit after at most
two turns. The differential of the covering identifies the transverse
linearized flows at corresponding times. A degenerate iterate of a
projected isolated orbit would therefore give a degenerate iterate
upstairs by doubling the return. Conversely the regular charts just
constructed carry all the other projected orbits. This proves the
assertion on the quotient.
\end{proof}

\subsection{A local splitting with control of the remaining tori}
\label{subsec:pendulum}
For the usual Morse--Bott perturbation at a fixed action bound
see \cite[Section~1.1.3]{Spano}. To repeat the splitting we also
need to locate the resonances beyond that bound. The derivative
of the planar period determines both the effect of a shear in
\Sec{realization} and the curvature of the regions used for
lattice counting in \Sec{sharpness}.

Consider a resonant torus of common least period $P$ in
\eqref{eq:torus-chart}. Complete its oriented primitive winding vector
to an integral basis of determinant one. Using the two columns of
this basis for the new angles $(t,\theta)$ gives a diffeomorphism
of the torus. In these angles write the coefficients of
$\dd t,\dd\theta$ in \eqref{eq:torus-chart} as $a_0(s),b_0(s)$.
At the central level $s_0$ we have $a_0(s_0)=0$, $b_0(s_0)\ne0$ and
$(a_0/b_0)'(s_0)\ne0$. Set $x=\int_{s_0}^s b_0(y)\,\dd y$ and choose
$\sigma\in\{1,-1\}$ and $h(0)=0$ with $\sigma h'(x)=a_0(s)/b_0(s)$
so that, after shrinking,
\begin{equation}\label{eq:primitive-torus}
 \dd\alpha=\dd x\wedge(\dd\theta+\sigma h'(x)\,\dd t),
 \qquad h'(0)=0,\qquad h''(x)>0 .
\end{equation}
The positive $t$-circle on the central torus is a simple orbit
with $\alpha(\partial_t)>0$.

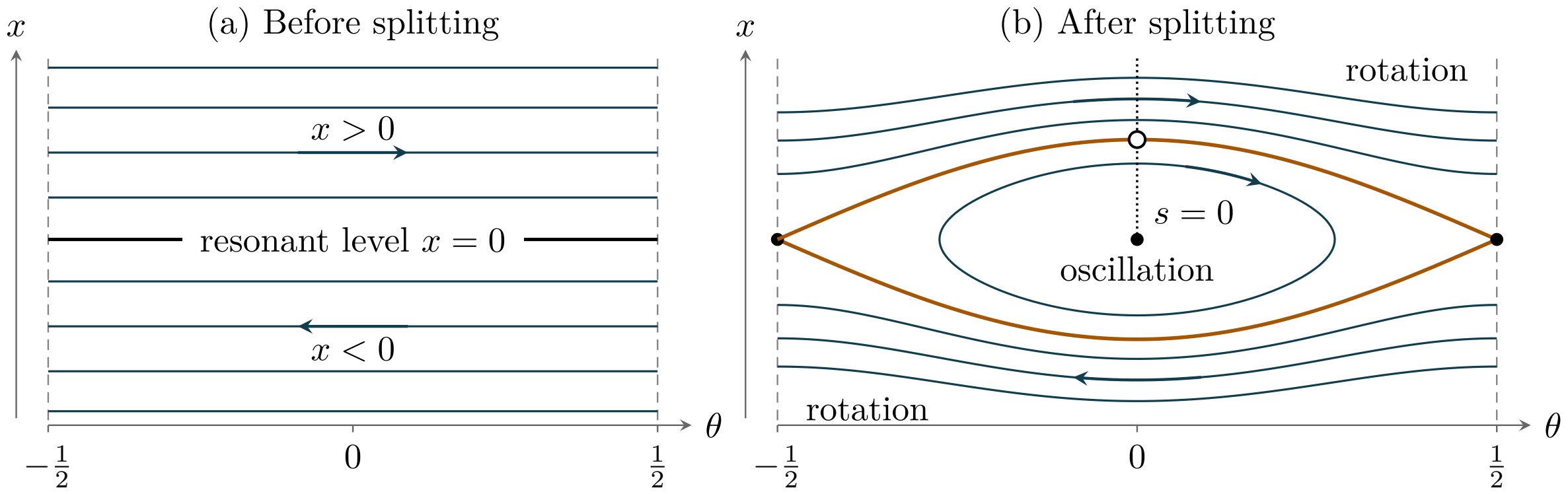
\begin{figure}[!htbp]
\centering
\begin{tikzpicture}[x=1cm,y=1cm,font=\small,
  level/.style={draw=linkink!78!black,line width=.6pt},
  sep/.style={draw=red!48!yellow!65!black,line width=1.05pt},
  seam/.style={black!48,densely dashed,line width=.45pt},
  guide/.style={black!60,line width=.45pt},>=stealth]
\foreach \origin/\w/\lab in {0/3.05/{(a) Before splitting},7.85/3.6/{(b) After splitting}}{
  \begin{scope}[shift={(\origin,0)}]
    \node at (0,2.15) {\lab};
    \foreach \side in {-1,1}
       \draw[seam] (\side*\w,-1.81) -- (\side*\w,1.81);
    \draw[guide,->] (-\w,-1.86) -- (\w+.34,-1.86)
      node[right,black] {$\theta$};
    \draw[guide,->] (-\w-.32,-1.79) -- (-\w-.32,1.90)
      node[above,black] {$x$};
    \foreach \p/\l in {-1/{-\tfrac12},0/{0},1/{\tfrac12}}
      \draw[guide] (\p*\w,-1.86) -- ++(0,-.07)
        node[below,black] {$\l$};
  \end{scope}
}
\foreach \s in {-1,1}{
  \foreach \h in {.42,.87,1.32,1.72}
    \draw[level] (-3.05,\s*\h) -- (3.05,\s*\h);
  \draw[level,->,line width=.82pt] (-.55*\s,\s*.87) -- (.55*\s,\s*.87);
  \node at (0,\s*1.105) {$x\ifnum\s=1 >\else <\fi 0$};
}
\draw[black,line width=.95pt] (-3.05,0) -- (3.05,0);
\node[fill=white,inner xsep=5pt,inner ysep=1pt] at (0,0) {resonant level $x=0$};
\begin{scope}[shift={(7.85,0)}]
  \foreach \s in {-1,1}{
    \foreach \z in {1.43,1.98,2.62}
      \draw[level] plot[domain=-90:90,samples=91,variable=\ang]
        ({3.6*\ang/90},{\s*sqrt(\z-sin(\ang)^2)});
    \draw[level,->,line width=.82pt] plot[domain=-16:16,samples=17,variable=\ang]
        ({\s*3.6*\ang/90},{\s*sqrt(1.98-sin(\ang)^2)});
    \draw[sep] plot[domain=-90:90,samples=91,variable=\ang]
        ({3.6*\ang/90},{\s*cos(\ang)});
    \fill (\s*3.6,0) circle[radius=1.85pt];
    \node at (\s*2.70,\s*1.70) {rotation};
  }
  \draw[level] plot[domain=0:360,samples=145,variable=\ang]
    ({3.6*asin(.76*sin(\ang))/90},{.76*cos(\ang)}) -- cycle;
  \draw[level,->,line width=.82pt] plot[domain=16:43,samples=15,variable=\ang]
    ({3.6*asin(.76*sin(\ang))/90},{.76*cos(\ang)});
  \fill (0,0) circle[radius=1.85pt];
  \node[below=1pt] at (0,0) {oscillation};
  \draw[densely dotted,black,line width=.65pt] (0,.05) -- (0,1.84);
  \draw[black,fill=white,line width=.75pt] (0,1) circle[radius=2.3pt];
  \node[anchor=west,inner sep=1pt] at (.12,.27) {$s=0$};
\end{scope}
\end{tikzpicture}
\caption{Level curves before and after splitting a resonant torus,
for $h=x^2/2$, $\sigma=-1$ and $\chi=1$ in the region shown.
Identify the vertical sides of each panel. In (b) the two outer
dots represent one saddle, the open circle marks the separatrix
crossing used in \Subsec{three-phases}, and the dotted line marks
the local section $\theta=0$, $x>0$ from which the planar flow time
$s$ is measured there.}
\label{fig:split}
\end{figure}

On a small interval $h(x)\le E_*$ choose a smooth cutoff
$0\le\chi\le1$ equal to one near zero and zero near both ends.
To separate the two new periods on the same side of $P$ and vary
them independently in \Sec{sharpness}, fix $9/5<a<2$ and set
\begin{equation}\label{eq:pendulum}
 H=h+\mu\chi(x)(a-\cos(2\pi\theta)),\qquad
 \widetilde\alpha=\alpha+\sigma(H-h)\,\dd t .
\end{equation}
Write $e_-=(a-1)\mu$, $e_+=(a+1)\mu$. Figure~\ref{fig:split}
shows how the two families of regular levels of $h$ give way to
two rotating families and one oscillating family for $H$.
With $V=\sigma(H_\theta\partial_x-H_x\partial_\theta)$ the
characteristic field in time $t$ is given by
\begin{equation}\label{eq:pendulum-field}
 \dd\widetilde\alpha=\dd x\wedge\dd\theta+\sigma\,\dd H\wedge\dd t,
 \qquad Z=\partial_t+V,\qquad \iota_Z\dd\widetilde\alpha=0 .
\end{equation}

\begin{lemma}[Periods on the regular levels]\label{lem:pendulum}
Fix the interval and cutoff above. For all sufficiently small
$\mu>0$ the interior regular levels of $H$ consist of two
rotating circles for $e_+<e<E_*$ and one
oscillating circle for $e_-<e<e_+$. The least period $\mathcal T(e)$
of $V$ is smooth on each branch and tends to infinity at $e_+$.
On either rotating branch $\mathcal T'<0$ and
$\mathcal T^{-1}\le\sup|H_x|$.
On the oscillating branch $\mathcal T'>0$ and
\begin{equation}\label{eq:pendulum-speeds}
 \sup_{e_-<e<e_+}\mathcal T(e)^{-1}=\sqrt{\mu h''(0)},\qquad
 \mathcal T'(e)\asymp_h\frac{1}{\sqrt\mu\,(e_+-e)} .
\end{equation}
The comparison constants depend only on $h$. The only other
periodic solutions in the interior are the equilibria $(0,0)$
and $(0,1/2)$.
\end{lemma}

\begin{proof}
Take $\mu<E_*/4$ so small that $H_{xx}>0$ throughout and
$\{h\le3\mu\}$ lies where $\chi=1$. This includes all levels
$H\le3\mu$, since $H\ge h$. For fixed $\theta$ the minimum at
$x=0$ has value $\mu(a-\cos(2\pi\theta))$ and the endpoints
have value $E_*$. Thus for $e_+<e<E_*$ there are two graphs.
For $e_-<e<e_+$ two arcs join at the turning angles with $x=0$
and $H_\theta\ne0$. At $e=e_-$ only the minimum remains, and at
$e=e_+$ both open arcs run from the saddle to itself, excluding
nonconstant periodic solutions. Regular periods depend smoothly
on the level as in Lemma~\ref{lem:circle-twist}.

On a rotating graph $x=x(e,\theta)$
we have $x_e=1/H_x$ and $|\dot\theta|=|H_x|$, so
\begin{equation}\label{eq:rotating-period}
 \mathcal T(e)=\int_0^1\frac{\dd\theta}{|H_x|},\qquad
 \mathcal T'(e)=-\int_0^1\frac{H_{xx}}{|H_x|^3}\,\dd\theta<0 .
\end{equation}
This gives the speed bound. Since $H_{xx}$ is bounded above
and away from zero, integration in $x$ gives
\[
 H_x^2\asymp e-H(0,\theta)=e-e_++2\mu\cos^2(\pi\theta).
\]
Thus the period diverges as $e\downarrow e_+$.

On the oscillating branch we transform the level curves into
circles. Here $\chi=1$ and we can take $|\theta|<1/2$. Put
\[
 y=\sgn(x)\sqrt{2h(x)},\qquad x=F(y),\qquad
 v=2\sqrt\mu\sin(\pi\theta).
\]
The first change is smooth with derivative $\sqrt{h''(0)}$ at
zero. On a fixed neighborhood of zero its inverse satisfies $F'>0$.
In these coordinates
\[
 H=e_-+\tfrac12(y^2+v^2),\qquad
 \dd x\wedge\dd\theta=\frac{G(y,v)}{2\pi\sqrt\mu}\,\dd y\wedge\dd v,
\]
where $G(y,v)=F'(y)g(v)$ and $g(v)=(1-v^2/(4\mu))^{-1/2}$.
On the circle of radius $s=\sqrt{2(e-e_-)}$ the angular speed
in absolute value is $2\pi\sqrt\mu/G$, since
$\iota_V(\dd x\wedge\dd\theta)=\sigma\,\dd H$. Thus
$\sqrt\mu\,\mathcal T(e)$ is the circular mean of $G$.
Differentiating this mean with $\dd s/\dd e=1/s$ and using
Green's formula on the disk $B_s$, we obtain
\begin{equation}\label{eq:oscillating-period}
 \begin{aligned}
 2\pi\sqrt\mu\,\mathcal T(e)
    &=\int_0^{2\pi} G(s\cos u,s\sin u)\,\dd u,\\
 2\pi\sqrt\mu\,\mathcal T'(e)
    &=s^{-2}\int_{B_s}\Delta G\,\dd y\,\dd v .
 \end{aligned}
\end{equation}
Since $s<2\sqrt\mu$, the density is smooth on the closed disk.
It is strictly subharmonic for small $\mu$, since $F'''/F'$ is
bounded and
\[
 \frac{\Delta G}{G}=\frac{F'''}{F'}+\frac{g''}{g},\qquad
 \frac{g''}{g}=\frac{4\mu+2v^2}{(4\mu-v^2)^2}\ge\frac1{4\mu}.
\]
Hence $\mathcal T$ increases strictly from
$F'(0)/\sqrt\mu=1/\sqrt{\mu h''(0)}$.

In fact $\Delta G\asymp_h g''$. Put $z=s^2/(4\mu)$ and $K=1-z\sin^2u$.
A second application of Green's formula gives
\[
 \frac{4\mu}{s^2}\int_{B_s}g''(v)\,\dd y\,\dd v
 =\int_0^{2\pi}\frac{\sin^2u}{K^{3/2}}\,\dd u
 =\frac1{1-z}\int_0^{2\pi}\frac{\cos^2u}{\sqrt K}\,\dd u .
\]
For the last equality integrate the derivative of
$\sin u\cos u/\sqrt K$ over a full turn. Since $\cos^2u\le K\le1$,
the integral $\int_0^{2\pi}\cos^2u/\sqrt K\,\dd u$ lies between
$\pi$ and $4$. Substituting in
\eqref{eq:oscillating-period} and using $2\mu(1-z)=e_+-e$ proves
\eqref{eq:pendulum-speeds}. The lower bound on $\mathcal T'$ gives
divergence at $e_+$.
\end{proof}

\begin{lemma}[Splitting one resonant torus]\label{lem:split-one}
Suppose $\alpha$ satisfies the hypothesis of
Lemma~\ref{lem:torus-finite}. Given a resonant torus of period
$P\le L$, any neighborhood of it and any $\eta>0$, one can choose
a closed product neighborhood inside the given one and perturb
$\alpha$ smoothly in its interior. The perturbation may be arbitrarily
small in any prescribed finite $C^m$ norm. The boundary tori are
aperiodic. In the product neighborhood there are exactly two
simple orbits off the resonant tori after the change, one irrationally elliptic
and one positive hyperbolic, of respective periods
$P+\sigma e_-$ and $P+\sigma e_+$ for any $a$ as above and
arbitrarily small admissible $\mu>0$.
Every other closed orbit there lies on a resonant torus as in
\eqref{eq:torus-chart} of least period greater than $L$.
The perturbed form satisfies the same hypothesis on $M$.

Let $D^-(T)$ count the original resonant tori in this neighborhood
apart from the central torus, and $D^+(T)$ the resonant tori there
afterwards, both with least period at most $T$. Then
\begin{equation}\label{eq:five-branches}
 D^-(L)=D^+(L)=0,\qquad D^-(T)+D^+(T)\le\eta T^2\quad (T>0).
\end{equation}
Omitting the boundary levels and the old center, the two old
regular branches and the three new regular branches each have a
slope coordinate $r$ ranging over a bounded open interval in $(0,\infty)$.
Each reduced $r=b/q$ on a branch gives exactly one torus there,
with least period $qW(r)$ for a smooth positive weight bounded
above and away from zero on that interval.
\end{lemma}

\begin{proof}
Use \eqref{eq:primitive-torus}. Fix
\[
 0<c<\tfrac12\min_{x=0}\alpha(\partial_t),\qquad
 0<\delta<\min\{c/L,\eta c^2/5\}.
\]
Choose $E_*>0$ so small that the closed product $h(x)\le E_*$
lies in the prescribed neighborhood, $|h'|<\delta/2$ and
$\alpha(\partial_t-\sigma h'\partial_\theta)>2c$. We may require
both boundary slopes to be irrational. Indeed, for the two roots
$x_\pm$ of $h(x)=E_*$, the functions $|h'(x_\pm)|$ have derivative
$h''(x_\pm)/|h'(x_\pm)|>0$ with respect to $E_*$. Thus only countably
many values need be avoided.

Fix the cutoff in \eqref{eq:pendulum} and take
$0<\mu<\min(1,P/4,E_*/4,c/3)$ small enough for
Lemma~\ref{lem:pendulum}, $|H_x|<\delta$, $\sqrt{\mu h''(0)}<\delta$ and
$\widetilde\alpha(Z)>c$ throughout. By \eqref{eq:pendulum-field}
the perturbed form is contact with Reeb field $Z/\widetilde\alpha(Z)$.
The difference from $\alpha$ is $\mu$ times a fixed smooth form
supported in the interior. Invariant boundary tori prevent crossing.

At the equilibria $(0,0),(0,1/2)$ the primitive $t$-circles
have the stated periods by \eqref{eq:pendulum}. The return to
$t=0$ is the time-one map of $V$. Its derivatives are
\[
 \exp\left(\sigma
 \begin{pmatrix}0&1\\-1&0\end{pmatrix}
 \begin{pmatrix}h''(0)&0\\0&\pm4\pi^2\mu\end{pmatrix}\right).
\]
Choose $\sqrt{\mu h''(0)}$ irrational, excluding only countably
many choices. The first matrix is irrationally elliptic and the
second positive hyperbolic. Lemma~\ref{lem:transverse} transfers
these types to the Reeb flow.

We compute the periods on all five branches at once. Write
$(\lambda,e)=(\alpha,h)$ before splitting and
$(\lambda,e)=(\widetilde\alpha,H)$ afterwards. Use normalized
planar flow time as the angle $\psi$, starting at $\theta=0$
on each rotating graph and at $\theta=0,x>0$ on the oscillating
circle. These sections are transverse since $e_x\ne0$ there.
On each old branch this gives
$\psi=-\sigma\sgn(h')\theta$ and $\mathcal T=1/|h'|$.
In all cases contraction with the planar field gives
$\dd x\wedge\dd\theta=-\sigma\mathcal T\,\dd e\wedge\dd\psi$, so
\begin{equation}\label{eq:regular-branch}
 \dd\lambda=\sigma\,\dd e\wedge(\dd t-\mathcal T(e)\,\dd\psi),
 \qquad Z_r=\partial_t+r\partial_\psi,\qquad r=1/\mathcal T(e).
\end{equation}
By strict convexity on the old branches and
Lemma~\ref{lem:pendulum} on the new ones, $0<r<\delta$ and
$\dd r/\dd e\ne0$ throughout.

On the whole tube we can write
\[
 \lambda=(P+\sigma e)\,\dd t+(B_*+x)\,\dd\theta+\dd S .
\]
Indeed, $\alpha-\sigma h\,\dd t-x\,\dd\theta$ is closed by
\eqref{eq:primitive-torus}, with periods $P$ and $B_*$ on the two
coordinate circles of the central torus. Splitting simply replaces
$h$ by $H$. Write $J_1(r)=\oint(B_*+x)\,\dd\theta$ along a planar circle
in the direction of the flow. A reduced slope $r=b/q$ closes
first after $q$ turns in $t$ and $b$ planar circuits, giving
\begin{equation}\label{eq:branch-weight}
 T_{\rm Reeb}=qW(r),\qquad W=P+\sigma e+rJ_1,\qquad W'=J_1 .
\end{equation}
At fixed $t$ orient the annulus between two levels $e_1<e_2$
of one branch by $\dd e\wedge\dd\psi$. Its upper boundary has
the flow orientation. Integrating
$\dd((B_*+x)\,\dd\theta)=-\sigma\mathcal T\,\dd e\wedge\dd\psi$
gives
\[
 J_1(r(e_2))-J_1(r(e_1))
 =-\sigma\int_{e_1}^{e_2}\mathcal T(e)\,\dd e .
\]
Thus the terms in $e'(r)$ cancel in $W'$ since $r\mathcal T=1$.
Irrational slopes have no returns.
For rational slopes $W$ is the average of $\lambda(Z_r)$ over
$q$ turns in $t$. Thus the bounds $c\le\lambda(Z_r)\le C$ in the
original tube coordinates give $c\le W\le C$ on the whole branch
by continuity.
On all five branches $1\le b<\delta q$ gives $qW(r)>c/\delta>L$. For
$Q_T=\floor*{T/c}$ each branch contributes at most
$\sum_{q=1}^{Q_T}\floor*{\delta q}\le\delta Q_T(Q_T+1)/2
\le\delta T^2/c^2$, proving \eqref{eq:five-branches}.
Every resonant torus misses the aperiodic boundary and lies
entirely inside or outside. Those outside retain their charts
after shrinking, and \eqref{eq:regular-branch} supplies all
charts inside by Lemma~\ref{lem:pendulum}.
\end{proof}

\subsection{Successive splittings and the complete list}
\label{subsec:successive-splittings}
To ensure that every orbit of the limiting form appears in our
list, we stabilize the list below each integer period bound $j$ in
turn. Since a single stage $j$ may involve several splittings or
none, we index individual splittings separately by $i$.

\begin{proposition}[Exhaustion after successive splittings]\label{prop:split-limit}
Suppose a smooth contact form $\alpha_0$ on a closed three-manifold
$M$ satisfies the hypothesis of Lemma~\ref{lem:torus-finite} and
has at least one resonant torus. In every $C^\infty$ neighborhood
of $\alpha_0$ there is a smooth contact form $\alpha_\infty$
satisfying \eqref{eq:nd}. Its simple orbits are precisely the
disjoint union
\begin{equation}\label{eq:split-union}
 \orbits(\alpha_\infty)=\mathcal I_0\ \sqcup\
       \bigsqcup_{i\ge1}\{\gamma_i^{\rm e},\gamma_i^+\},
\end{equation}
where $\mathcal I_0$ consists of the initial simple orbits off the
resonant tori, with their original periods and linearized returns.
Each pair comes from a single splitting and consists of an
irrationally elliptic orbit and a positive hyperbolic orbit.

Given $\eta_i>0$ at each step, possibly chosen from the preceding
data, one can arrange \eqref{eq:five-branches} with $\eta=\eta_i$
at the $i$th operation. If $P_i$ is the period of its central torus immediately
before that operation, both new periods differ from $P_i$ by less
than one. The sequence $P_i$ tends to infinity. With the stages
below, an operation at stage $j$ has $j-1<P_i\le j$ and both
new periods exceed $j-1$.
\end{proposition}

\begin{proof}
At stage $j\ge1$, split all resonant tori of period at most $j$ for
$\alpha_{j-1}$ (finite and disjoint by Lemma~\ref{lem:torus-finite})
by applying Lemma~\ref{lem:split-one} in disjoint tubes with any
$L\ge j$ and $\eta=\eta_i$, numbering operations consecutively.
Since all new resonant tori have period $>L$, the resulting form
$\alpha_j$ is nondegenerate through $j$, and inductively
$j-1<P_i\le j$. Taking $3\mu_i<\min(1,P_i-j+1)$ gives the stated
bounds on the new periods. The operation can remove other tori
of period $>j$, but every periodic orbit meeting a tube before
splitting lies on a resonant torus. Thus the form retains all its
jets along previously isolated orbits, and the isolated list grows
by precisely the new pairs.

As in Lemma~\ref{lem:disk-centers}, we use nested neighborhoods
to keep each finite list fixed in the limit. Here we can increase
the order of the norm at each stage. Take a closed $C^{m_0}$ ball
$\mathcal B_0$ about $\alpha_0$ among smooth forms, with $m_0\ge2$,
consisting of contact forms in the prescribed neighborhood.
Use norms that include all lower derivatives.

At stage $j$ choose the tubes for the prescribed $\eta_i$ and
take the amplitudes small enough that $\alpha_j$ lies in the
interior of $\mathcal B_{j-1}$. It suffices to divide the available
$C^{m_0+j-1}$ tolerance among the finitely many tubes. Take a closed
$C^{m_0+j}$ ball $\mathcal B_j$ about $\alpha_j$ of radius less
than $2^{-j}$ inside both the interior of $\mathcal B_{j-1}$ and
the continuation neighborhood of \Prop{window} for period bound $j$.

The sequence is Cauchy in every fixed $C^m$ norm, so it converges
smoothly to a form $\alpha_\infty$ in all the balls. All jets
along each previously isolated orbit persist. Thus
Corollary~\ref{cor:exhaustion} gives
\begin{equation}\label{eq:split-lists}
 \mathcal L_j(\alpha_\infty)=\mathcal L_j(\alpha_j)
                       \qquad(j\ge1).
\end{equation}
For any closed orbit of $\alpha_\infty$, choosing an integer $j$ at
least as large as its period identifies both its underlying simple
orbit and its multiplicity from \eqref{eq:split-lists}, including
returns exactly at $j$. Hence \eqref{eq:nd} holds and no additional
orbits occur.

There must be a first splitting because an initial resonant torus
has finite period, and after any proposed last splitting the
unchanged collar of its tube has nonconstant slope $-\sigma h'$ and
hence a rational level, forcing another splitting. Since only
finitely many operations occur per stage and $P_i>j-1$ at stage $j$,
we have $P_i\to\infty$.
\end{proof}

\subsection{Return to a strongly convex radial graph}\label{subsec:strict-radial}
\begin{lemma}[Strict identification with a radial graph]\label{lem:strict-radial}
Let $\gamma=r_0^2\stdform$ for a smooth positive radial function $r_0$
with strongly convex graph. For each $m\ge2$, if a smooth form
$\beta$ on $\sphere$ is sufficiently close to $\gamma$ in $C^{m+1}$,
there are a smooth positive function $r$ and a diffeomorphism $F$
from $\sphere$ onto its strongly convex radial graph such that
$F^*\ambient=\beta$. As $\beta\to\gamma$ in $C^{m+1}$ one can
take $r\to r_0$ in $C^m$. If both forms are antipodally invariant,
$r$ can be taken even and $F$ equivariant.
\end{lemma}

\begin{proof}
The whole path $\gamma_s=(1-s)\gamma+s\beta$, $0\le s\le1$, is
contact for sufficiently close forms. Solve the pointwise system
\[
 \gamma_s(W_s)=0,\qquad
 \iota_{W_s}\dd\gamma_s+\dot\gamma_s=b_s\gamma_s .
\]
Restriction to $\ker\gamma_s$ determines $W_s$ uniquely, and
$b_s=\dot\gamma_s(R_{\gamma_s})$. Smooth dependence on first jets
gives $W_s,b_s\to0$ in $C^m$ uniformly in $s$. The flow $\Phi_s$
of $W_s$ starting at the identity therefore tends to $\id$ in
$C^m$ by the variational equations and Gronwall. Cartan's formula
gives $\partial_s(\Phi_s^*\gamma_s)=(b_s\circ\Phi_s)\Phi_s^*\gamma_s$,
so $\Phi_1^*\beta=g\gamma$ for
$g=\exp(\int_0^1 b_s\circ\Phi_s\,\dd s)\to1$ in $C^m$.
For $r=r_0\sqrt g$ and $F_r(x)=r(x)x$, \eqref{eq:radial} gives
\begin{equation}\label{eq:strict-radial}
 F_r^*\ambient=g\gamma,\qquad
 F=F_r\circ\Phi_1^{-1},\qquad F^*\ambient=\beta .
\end{equation}
Strong convexity persists by $C^2$ openness. In the symmetric
case uniqueness makes $W_s$ and $\Phi_s$ equivariant, and
$b_s,g,r$ even.
\end{proof}

\begin{proof}[Proof of \Prop{negative} for $n\ge1$]
Use $\Sigma_*$ and $\lambda_*$ of Lemma~\ref{lem:negative-start}.
For odd $n$ take $M=\Sigma_*$ and $p=\id$. For even $n$ take
$p\colon\Sigma_*\to M=\Sigma_*/\{\pm1\}$ to be the quotient map.
In either case let $p^*\alpha_0=\lambda_*$ and apply
\Prop{split-limit} on $M$ to obtain $\alpha_\infty$ arbitrarily
close to $\alpha_0$ in the smooth topology.

The Reeb flow lifts under $p$. For a double cover a simple orbit
with period $P$ and transverse return $Q$ requires $d=1$ or $2$
turns to restore the starting sheet. It gives $2/d$ simple lifts
of period $dP$ and return conjugate to $Q^d$ by the differential
of $p$. Every simple orbit upstairs arises this way.

The initial isolated orbits recover precisely \eqref{eq:seed-count}
upstairs since their jets persist (for even $n>0$, each of the $n/2$
projected negative hyperbolic centers has two lifts), while the
infinitely many new pairs in \eqref{eq:split-union} contribute only
irrationally elliptic and positive hyperbolic orbits, both types
being preserved under squaring. Pulling $p^*\alpha_\infty$ back by
the original radial parametrization and applying
Lemma~\ref{lem:strict-radial} yields a nondegenerate strongly convex
graph with the required counts and, for even $n$, central symmetry,
since \eqref{eq:strict-radial} preserves periods and returns.
\end{proof}


\section{Symmetric realizations near ellipsoids}\label{sec:realization}
In the antipodal quotient of the ellipsoid model, successive
splittings give the case $\Hm=0$ of \Prop{negative}. For the five
families below we split just one torus. A shear at three phases
of each long oscillation of integer period produces three quotient
orbits of different types with the same least period.

\begin{proposition}[Five infinite families near ellipsoids]\label{prop:three}
Let $A,B,L_0>0$. Every $C^\infty$ neighborhood of the radial
function $r_0$ of $\partial\Ell(A,B)$ contains a smooth even positive
function whose strongly convex graph satisfies \eqref{eq:nd}.
The two coordinate circles are irrationally elliptic with periods
$A,B$, respectively. If $A/B\notin\Q$, every nonaxial period
exceeds $L_0$.

For each sufficiently large integer $m$, the antipodal quotient
of this graph carries three simple nonaxial orbits
of types $E,\Hp,\Hm$ with a common least period $\tau_m$. The sequence
$\tau_m$ is strictly increasing and $\tau_m=mP_*+O(1)$ for some $P_*>0$.
For even $m$ the three orbits lift to three exchanged pairs of the
same respective types, all of least period $\tau_m$. For odd $m$ they
lift to one invariant elliptic and two invariant positive hyperbolic
orbits, all of least period $2\tau_m$.

In particular, for some $c>0$ and all large $T$, each of the five
families realizes at least $cT$ distinct values of the least
period in $(0,T]$.
\end{proposition}

\subsection{The ellipsoid model and the quotient}\label{subsec:quotient-map}
Let $p\colon\sphere\to M=\mathbb{RP}^3$ be the antipodal quotient.
Off the axes write $t=\arg z_1/(2\pi)$, $\theta=\arg z_2/(2\pi)$,
$x=B|z_2|^2\in(0,B)$. Together with $x$ the angles $u=2t$,
$v=\theta-t$ in $\T$ give coordinates downstairs since the kernel
of the angle change consists of $(0,0)$ and $(1/2,1/2)$.
Put $r_*=(A/B-1)/2$ and set
\[
 \alpha_0=F(x)\,\dd u+x\,\dd v,\qquad
 F(x)=A/2-r_*x+\tfrac{\eps}{2}x(1-x/B).
\]
For $L(z)=(\sqrt{A/\pi}\,z_1,\sqrt{B/\pi}\,z_2)$,
$p^*\alpha_0=L^*\ambient+\eps x(1-x/B)\,\dd t$. The correction
is smooth and vanishes as a covector on both axes since
$(1-x/B)\,\dd t=|z_1|^2\dd t$. For small $\eps>0$ this gives
a contact form with Reeb field $(\partial_u+r\partial_v)/W_0(r)$
off the axes, where
\begin{equation}\label{eq:sharp-form}
 r=-F'(x)=r_*+\eps(x/B-1/2),\qquad
 W_0=F-xF'=A/2+\eps x^2/(2B).
\end{equation}
Upstairs the field is
$(\partial_t+(1+2r)\partial_\theta)/(2W_0)$. Since $\dd x$ vanishes
on $T\sphere$ at the axes, their periods are $A,B$ and the transverse
rotations in the other complex coordinate are $A/B-\eps$ and
$1/(A/B+\eps)$ turns. Choose $\eps$ so that both endpoints of
$J=(r_*-\eps/2,r_*+\eps/2)$ are irrational. Both rotations are then
irrational, excluding degenerate iterates also downstairs by doubling.
The remaining periodic orbits downstairs lie on tori of reduced slope
$a/q\in J$, with least period $qW_0(a/q)$ and twist $c=\eps/B>0$.

\begin{lemma}[Transfer with fixed axes]\label{lem:axes-transfer}
Given the neighborhood and $L_0$ in \Prop{three}, take $\eps$ as
above sufficiently small. For any smooth form $\beta$ on $M$
sufficiently close to $\alpha_0$ in the smooth topology with the same
two-jets along both axes, $p^*\beta$ admits a strict equivariant
identification with a smooth even strongly convex radial graph in
that neighborhood. It carries the axes to the original coordinate
circles with the periods and transverse multipliers just computed.
If $A/B\notin\Q$, no other orbit upstairs has period $\le L_0$.
\end{lemma}

\begin{proof}
For $F_{r_0}(z)=r_0(z)z$, the equivariant diffeomorphism
$\Phi=L^{-1}\circ F_{r_0}$ fixes the axes pointwise.
Then $\Phi^*p^*\beta$ is as close as desired to
$\Phi^*L^*\ambient=r_0^2\stdform$ and agrees with it as a covector
on the axes. Hence $W_s,b_s$ in Lemma~\ref{lem:strict-radial}
vanish there, so the isotopy fixes the axes and $g=1$ there.
The prescribed two-jets fix the axial fields and linearizations
before strict identification. For irrational $A/B$, apply
\Prop{window} to $L^*\ambient$ through any fixed
$D>\max(A,B,L_0)$ outside its spectrum. By Lemma~\ref{lem:axes}
the axes already account for the entire continued list.
\end{proof}

\begin{proof}[Proof of \Prop{negative} for $n=0$]
Choose $\eps$ as in Lemma~\ref{lem:axes-transfer}. Off the axes we
have $\dd\alpha_0=\dd x\wedge(\dd v-r(x)\,\dd u)$ with
$r'(x)=\eps/B>0$, so resonant tori occur because $J$ contains
rational slopes, while the only isolated simple orbits are the two
irrationally elliptic axes in the quotient; hence \Prop{split-limit}
applies on $M$.

The construction in the proof of \Prop{split-limit} preserves all
jets along the axes, and by \eqref{eq:split-union} the remaining
simple orbits of $\alpha_\infty$ form infinitely many pairs, each
consisting of an irrationally elliptic orbit and a positive
hyperbolic orbit. As in the case $n\ge1$, an orbit with transverse
return $Q$ has either two simple lifts with return $Q$ or one with
return $Q^2$ up to conjugacy, and both types persist under squaring.
Taking $\alpha_\infty$ sufficiently close to $\alpha_0$ and applying
Lemma~\ref{lem:axes-transfer} therefore yields the required smooth
centrally symmetric strongly convex graph with
$(E,\Hp,\Hm)=(\infty,\infty,0)$ satisfying \eqref{eq:nd}.
\end{proof}

\subsection{Nondegeneracy relative to a closed invariant set}
\label{subsec:relative-reeb}
We shall prescribe infinitely many orbits at once. To apply
the local argument of Lemma~\ref{lem:primitive-perturb} away from
them, we must also control the closed orbits in their closure.
For a related induction for twist maps see
\cite[Proposition~29.5]{Gole}.

\begin{lemma}[Relative nondegeneracy]\label{lem:relative-reeb}
Let $\alpha$ be a smooth contact form on a closed three-manifold
$M$ and $K$ a closed invariant set for its Reeb flow. Suppose that
every closed orbit in $K$ is nondegenerate in every iterate.
Among smooth contact forms agreeing with $\alpha$ through order
two on $K$, those satisfying \eqref{eq:nd} are dense and residual
in the smooth topology.
\end{lemma}

\begin{proof}
The prescribed two-jets fix the Reeb field and its derivative
on $K$. The admissible contact forms are an open subset of a
closed affine subspace of the smooth one-forms, hence a Baire
space. By Lemma~\ref{lem:flow}, periods have a common lower
bound $\tau>0$ near any admissible form.
Nondegeneracy through $D$ is open by \Prop{window}. We show that
an arbitrarily small perturbation extends it from $D$ to $2D$.

In a Reeb flow box disjoint from $K$, transport area coordinates
$z$ from a transverse disk. The form becomes $\dd s+\lambda(z)$,
where $\dd\lambda=\dd z_1\wedge\dd z_2$. Adding a small compactly
supported term $U\,\dd s$ gives $\iota_{\dot z}\dd\lambda=\dd_z U$
in time $s$. With a time cutoff of integral one and a spatial cutoff
equal to one near $z=0$, the functions $z_1,z_2$ give independent
translations. The quadratic $-\vartheta|z|^2/2$ inserts a rotation
$R_\vartheta$ with the same cutoffs and preserves the parametrized
central trajectory.

First take the finitely many simple orbits outside $K$ of period
at most $D$. Choose disjoint boxes, each traversed once by its
orbit and missed by the others. For the return matrix $P$ at
entry, the rotation gives
\[
 \tr(PR_\vartheta)=\tr(P)\cos\vartheta+
                  (P_{12}-P_{21})\sin\vartheta .
\]
Since $\det P=1$, the coefficients cannot both vanish. Thus
arbitrarily small rotations avoid the finitely many forbidden
traces $2\cos(2\pi k/j)$, $k=0,\ldots,j-1$, for iterates $j$ of
period at most $2D$.
All periods on the list through $D$ stay fixed, so \Prop{window}
excludes new returns through $D$.

Every remaining degenerate return $(x,t)$ through $2D$ is simple,
since a multiple traversal would come from the list through $D$.
It misses $K$. Use the two translations in a box traversed once
away from $x$. They give independent endpoint variations modulo
the flow direction, since the remaining flow derivative is
invertible on this quotient and a change of travel time adds
only a flow component. Varying $t$ supplies the flow direction.

The degenerate returns form a compact subset of $M\times[\tau,2D]$,
so finitely many pairs of translations suffice. For their joint
parameters $a$ and the resulting Reeb flow $\flow_a$, the map
\[
 (a,x,t)\longmapsto(x,\flow_a^t(x))
\]
is transverse to the diagonal at $a=0$ for all returns through
$2D$. At nondegenerate returns the derivatives in $(x,t)$ alone
suffice. Indeed, modulo the flow direction the derivative of
$\flow_a^t(x)-x$ in local coordinates is the transverse return
minus the identity (Lemma~\ref{lem:transverse}). By compactness,
for small $a$ all returns through $2D$ lie in an open set of
transversality in the full domain $t>0$. On this open set apply
Sard's theorem to the projection of the coincidence manifold
onto parameter space. Arbitrarily small regular parameters give
transversality with $a$ fixed, including at returns of period
exactly $2D$.

Starting at $D=\tau/2$ and doubling gives density through every
fixed bound locally, hence globally. Baire's theorem now applies
to the intersection over integer bounds.
\end{proof}

\subsection{Three phases on one resonant torus}\label{subsec:three-phases}

\begin{proof}[Proof of \Prop{three}]
Choose $\eps$ as in Lemma~\ref{lem:axes-transfer} and a reduced
slope $\ell/q\in J$ with $q$ odd. Split this torus of period $P$
by Lemma~\ref{lem:split-one}, keeping the resulting form
$\widetilde\alpha$ as close to $\alpha_0$ as desired. In the tube
we now use the primitive coordinates $(t,x,\theta)$ of
\eqref{eq:primitive-torus}. A turn in $t$ has winding vector
$(q,\ell)$ in $(u,v)$.

\emph{Selecting the oscillations.}
Fix the splitting. By Lemma~\ref{lem:pendulum} each sufficiently
large real $m$ determines a unique oscillating level $e(m)$ with
$\mathcal T(e(m))=m$. As $m\to\infty$, $e(m)\uparrow e_+$ and
\begin{equation}\label{eq:phase-bound}
 0<c_1\le(e_+-e(m))\mathcal T'(e(m))\le c_2<\infty .
\end{equation}
For integer $m$ each trajectory on this torus closes first after
$m$ turns in $t$, since the planar motion then completes its first
circuit. We select three orbits on each such torus and change
their linearized returns while preserving their periods.

\emph{A single shear.}
At the separatrix crossing $\theta=0$, $x>0$ marked in
Figure~\ref{fig:split}, take $s$ to be signed planar flow time
from this section and put
$I=-\sigma H$. Since $\iota_V(\dd x\wedge\dd\theta)=-\dd I$,
\[
 \dd x\wedge\dd\theta=\dd I\wedge\dd s,\qquad
 \dd\widetilde\alpha=\dd I\wedge(\dd s-\dd t).
\]
Take a small rectangle about $(0,-\sigma e_+)$ in $(s,I)$.
Each sufficiently long oscillation traverses it once, as it
crosses $\theta=0$, $x>0$ just once. Choose smooth functions
$\eta(s),\kappa(I)$ supported in the respective open intervals,
with $\int\eta=1$ and $\kappa=1$ near $-\sigma e_+$.

Let $b$ be a smooth function on $\T$ supported in $(-1/8,1/8)$
and equal to $w^2/2$ near $w=0$. Add $U\,\dd t$ to
$\widetilde\alpha$, extending by zero, where
\begin{equation}\label{eq:phase-shear}
 \begin{aligned}
 U&=\sigma\delta\,\eta(s)\kappa(I)
       \sum_{j=0}^2 k_j(H)b(t-s-j/3),\\
 (k_0,k_1,k_2)&=(1,-1,H-e_+).
 \end{aligned}
\end{equation}
The perturbation is $\delta$ times a fixed smooth form independent
of $m$. For small $\delta>0$ the form remains contact and the
positive characteristic direction still has increasing $t$.
In time $t$ the equations are $\dot s=1-U_I$, $\dot I=U_s$.

For each sufficiently large integer $m$ take the three trajectories
on $H=e(m)$ crossing $s=0$ at $t=j/3\bmod1$. They are distinct
since each crosses once per circuit. Along the unperturbed passage
$t-s=j/3\bmod1$, so $U$ and $\dd U$ vanish on each trajectory.
Thus the shear preserves their Reeb parametrizations. Since the
three translates of $b$ have disjoint supports, the only spatial
second derivative that can be nonzero along the passage is
$U_{ss}=\sigma\delta\,k_j(e(m))\eta(s)$.

Take entry and exit at fixed $t$-phases just outside the support
of $\eta$, with elapsed angular time $\Delta$. The linearized
passage adds $\sigma\delta k_j(e(m))$ times the $s$-variation to
the $I$-variation. The remaining segment misses the support of the perturbation. On a
local real lift near this segment (whose neighborhood may shrink
with $m$), the map over time $m-\Delta$ is
$(s,I)\mapsto(s+m-\Delta-\mathcal T(-\sigma I),I)$, subtracting
one planar period. By Lemma~\ref{lem:transverse} the transverse
return is therefore conjugate to
\[
 Q_{m,j}=
 \begin{pmatrix}1&\sigma\mathcal T'(e(m))\\0&1\end{pmatrix}
 \begin{pmatrix}1&0\\\sigma\delta k_j(e(m))&1\end{pmatrix}.
\]
Its trace is $2+\delta k_j(e(m))\mathcal T'(e(m))$.
For $j=2$ the factor $e(m)-e_+$ in \eqref{eq:phase-shear}
compensates for the growth of $\mathcal T'$. Indeed, by
\eqref{eq:phase-bound} the trace lies in $(1,2)$ for
$0<\delta<1/c_2$. Each trace is affine in $\delta$ with nonzero
slope. Excluding countably many parameters avoids every value
$2\cos(2\pi r)$, $r\in\Q$, for all these integer $m$ at once.
Fix such a $\delta$ as small as desired. The traces for $j=0,1$
tend to $+\infty,-\infty$, respectively. Thus for every sufficiently
large integer $m$ we obtain the three types $\Hp,\Hm,E$.

\emph{Preserving the selected orbits.}
Let $K$ be the closure of the selected triples together with
the axes and the saddle orbit. By continuity $U=\dd U=0$ on
the closure of the triples, so both flows preserve $K$ and agree
there. Accumulation points as $m\to\infty$ lie on $H=e_+$.
Every such limit point off the saddle belongs to a nonperiodic
homoclinic trajectory of the split flow. Even where such a
trajectory meets the shear box, the two fields agree on $K$.
The shear misses the positive hyperbolic saddle. Thus every closed
orbit in $K$ is nondegenerate in every iterate.
Apply Lemma~\ref{lem:relative-reeb} to obtain a smooth
nondegenerate form $\beta$ arbitrarily close to
$\widetilde\alpha+U\,\dd t$ with the same two-jets on $K$.

\emph{Periods and lifts.}
For each $m$ the three orbits retain the common least Reeb period
of the torus of slope $1/m$. By \eqref{eq:branch-weight},
\[
 \tau_m=mW(1/m)=m(P+\sigma e(m))+J_1(1/m).
\]
On an oscillation the total variation of $\theta$ is at most two,
so $W'=J_1$ is bounded. Hence $W$ has a Lipschitz extension to
zero with $W(0)=P+\sigma e_+=:P_*>0$, giving $\tau_m=mP_*+O(1)$.
For real $m$ the interpolating function $mW(1/m)$ has derivative
$W(1/m)-W'(1/m)/m=P+\sigma e(m)>0$.

An oscillation has zero winding in $\theta$, so the increments
in $(u,v)$ are $(qm,\ell m)$. Since $u$ is twice the first
upstairs angle and $v$ is the difference of the two upstairs
angles, the sheet changes exactly when $qm$ is odd. Thus for even
$m$ each orbit has two exchanged lifts with unchanged period and
return type. For odd $m$ each has one invariant lift of twice the
period with the return squared, giving one elliptic and two
positive hyperbolic orbits. Every other lift is nondegenerate
in every iterate by the same covering rule.

Taking the splitting, shear and relative perturbation successively
small allows us to apply Lemma~\ref{lem:axes-transfer}. The strict
equivariant identification preserves all these periods and types.
Since $\tau_m$ increases strictly and $\tau_m=mP_*+O(1)$, the
even indices give $T/(2P_*)+O(1)$ distinct least periods up to
$T$ for each exchanged type, and the odd indices give
$T/(4P_*)+O(1)$ for each invariant type among the selected orbits.
\end{proof}

\subsection{Conclusion of the classification}\label{subsec:sufficient}

\begin{proof}[Proof of \Thm{realization} and sufficiency in \Thm{classification}]
Lemma~\ref{lem:axes} and Propositions~\ref{prop:elliptic},
\ref{prop:negative} and~\ref{prop:three} realize the four families
in \eqref{eq:list} with the stated regularity.
\end{proof}

\subsection{Consequences of central symmetry}\label{subsec:symmetry-counts}
\begin{proof}[Proof of Corollary~\ref{cor:symmetric}]
By Lemma~\ref{lem:chosen-core}, every shortest orbit is invariant
and irrationally elliptic, so when there are only two simple orbits
the involution fixes both images; moreover, by \Subsec{types}, every
negative hyperbolic orbit has a distinct antipodal partner of the
same period. Combined with \Thm{classification}, this yields the
stated restrictions on the triples, while an irrational ellipsoid
and Propositions~\ref{prop:elliptic}, \ref{prop:negative}
and~\ref{prop:three} provide all the asserted realizations, including
every decomposition $m=a+2b$ with $a\ge1$ and $b\ge0$.

For the growth assertion, suppose $\#\orbits\ge3$ and choose a
shortest orbit $K$, which is an invariant elliptic unknot of index
three by Lemma~\ref{lem:chosen-core}. By \eqref{eq:link-count} and
\eqref{eq:quotient-counts}, quotient level $2k$ yields at least
$b_K\phi(2k)$ exchanged pairs of each index sign for all large $k$,
while for all large odd $k$, quotient level $k$ yields at least
$b_K\phi(k)$ invariant positive hyperbolic orbits; in both cases the
lifts have linking number $k$ with $K$. Summing over $k\le T/C_K$
gives, for large $T$ and some $c>0$,
\[
 \min\{N_{H_+,2}(T),N_{H_+,1}(T),N_{E,1}(T)+N_{H_-,1}(T)\}
 \ge cT^2 ,
\]
since $\sum_{k\le x}\phi(k)\sim3x^2/\pi^2$ as in
Lemma~\ref{lem:surface-sum} and $\phi(2k)\le2\phi(k)$ bounds the
even part by at most half the leading term. If $E$ or $\Hm$ is
finite, the remaining exchanged type alone admits this lower bound,
and for $E<\infty$ equation \eqref{eq:link-identity} gives
$\bar h_n=\bar p_n$ at every large odd level.
\end{proof}


\section{Sharpness of the quadratic bounds}\label{sec:sharpness}
We return to the construction with $\Hm=0$ in \Subsec{quotient-map}.
Each splitting creates an elliptic and a positive hyperbolic orbit
with slightly different periods. Disjoint intervals between paired
periods control the discrepancy at every cutoff. To obtain the
common quadratic term with error $o(T)$ we count the tori removed
or created at each step and sum the changes over all splittings.

\subsection{Counting lifts of resonant circles}\label{subsec:model}
Let $P$ be the least period of a circle on a resonant torus
downstairs, and let $d\in\{1,2\}$ be the number of traversals
needed to close a lift. All simple orbits on this torus have the
same oriented winding, hence the same $d$. We give the torus weight
\begin{equation}\label{eq:lift-weight}
             w_T(P,d)=\frac2d\,\mathbf 1_{\{dP\le T\}} .
\end{equation}
This counts the simple lifts of one circle of period $P$ up to time $T$.
In any product chart the sheet change along a loop is a fixed linear
functional on its winding vector modulo two. Thus for a primitive
vector $(q,b)$, the value $d=d_\kappa$ depends only on
$\kappa=(q,b)\bmod 2\in(\Z/2)^2\setminus\{0\}$.

Consider a bounded slope interval $J$ with least period $qW(b/q)$ at
each reduced $b/q\in J$, $q>0$. For a continuous weight $W\ge c>0$ put
\[
 \Omega=\{(u,ur):r\in J,\ 0<u\le 1/W(r)\},\qquad
 |\Omega|=\tfrac12\int_J W(r)^{-2}\,\dd r .
\]
A reduced slope $b/q$ contributes precisely when the primitive
point $(q,b)$ lies in $(T/d_\kappa)\Omega$, where
$\kappa=(q,b)\bmod 2$. Write $F_\kappa(s)$ for the number of
primitive points of class $\kappa$ in $s\Omega$. The weighted
count on this branch is $\sum_\kappa(2/d_\kappa)F_\kappa(T/d_\kappa)$.
Let $G_\kappa(s)$ count all lattice points of class $\kappa$ in
$s\Omega$. With $\mu_{\rm M}$ the M\"obius function we have
\begin{equation}\label{eq:weighted-tori}
 F_\kappa(s)=\sum_{m\ {\rm odd}}\mu_{\rm M}(m)G_\kappa(s/m),
 \qquad
 \frac14\sum_{m\ {\rm odd}}\frac{\mu_{\rm M}(m)}{m^2}
     =\frac{1}{4(1-2^{-2})\zeta(2)}=\frac{2}{\pi^2}.
\end{equation}
Here and below $m$ is positive. Common divisors are odd, and
division by an odd integer preserves the class.

Take $\eps$ small as in Lemma~\ref{lem:axes-transfer}, with
$0\notin\overline J$ for $A\ne B$. The argument below works
for almost every such $\eps$. On the initial branch
$J$ the three classes have degrees $1,2,2$ since the sheet changes
precisely for odd $q$.
For the region $\Omega_0$ defined by $J,W_0$, put
\begin{equation}\label{eq:initial-count}
 A_{0,d}=\frac{2|\Omega_0|}{\pi^2}\sum_{\kappa:\,d_\kappa=d}
                    \frac{2}{d^3},\qquad
 A_0=A_{0,1}+A_{0,2}=\frac{5|\Omega_0|}{\pi^2}.
\end{equation}
The coefficients $A_{0,1},A_{0,2}$ equal $4A_0/5,A_0/5$
respectively. We justify the asymptotics below.

\subsection{Choosing the splittings}\label{subsec:ledger}
At step $i$, first choose the threshold $T_i$ of \Subsec{leading}
using the earlier counts. Then impose the upper bounds on $\eta_i$
from that subsection before choosing the tube and its parameters.

In \Prop{split-limit} take $\delta_i=2^{-i}$ and
$0<\eta_i\le\zeta A_0\delta_i$ with $0<\zeta\le1/8$. At operation
$i$ write $P_i,d_i,\sigma_i$ for the center period, lifting degree
and sign in \eqref{eq:primitive-torus}. Use parameter $a_i$ in
\eqref{eq:pendulum}. Both new orbits follow primitive $t$-circles
and retain $d_i$. Their lifted periods are the endpoints of the
closed interval $I_i$ given by
\begin{equation}\label{eq:lifted-endpoints}
d_i(P_i+\sigma_i(a_i-1)\mu_i),\qquad
       d_i(P_i+\sigma_i(a_i+1)\mu_i).
\end{equation}
Require $6\mu_i<\delta_i$, $d_i\sqrt{\mu_i h''(0)}<1$ and
\[
 4\mu_i\big(1+\sup\{w(t):t\ge0,\ |t-d_iP_i|\le1\}\big)<\delta\delta_i .
\]
Exclude every nonzero polynomial relation between the two
endpoints over the countable field generated by $A,B$ and all
earlier endpoints. Lemma~\ref{lem:slope-average} verifies that
these exclusions are compatible with the lattice estimates.

We can keep the $I_i$ pairwise disjoint and free of all remaining
lifted torus periods. First split an initial degree-two torus of
period $P_1$ using $L_*=2\lceil P_1\rceil+1$ and less than half
the prescribed norm bound. Count this preliminary splitting as
operation $i=1$ and impose all the bounds above at this step; use
the resulting form as the initial form for the induction in the
proof of \Prop{split-limit}, taking its initial ball $\mathcal B_0$
inside the prescribed neighborhood.
At stage $j$ split all remaining centers with $P_i\le j$ and use
$L=\max\{L_*,2j+1\}$. Inductively
$d_iP_i\le2j$ avoids all earlier intervals. Only finitely many
current lifted torus periods are $\le L$ by Lemma~\ref{lem:torus-finite}.
For small $\mu_i$, the interval $I_i$ avoids these values and
the earlier intervals, since it lies strictly to one side of
$d_iP_i$ even if several tori share that value. All intervals
chosen through this step lie below $L$ and all new resonant tori
have period $>L$ downstairs. This proves the induction.

\begin{lemma}[Control of the period function]\label{lem:period-control}
On each of the five branches at operation $i$ one can arrange
$J=(0,R)$ and a continuous extension of $W$ to $[0,R]$ with
\begin{equation}\label{eq:small-variation}
 0<R\le\delta_i,\quad W\ge P_i/2\ge c_*>0,\quad
 \operatorname{Var}_{[0,R]}(1/W)\le\delta_i,\quad (r/W)'>0 .
\end{equation}
Here $R$ is irrational, $W$ is Lipschitz, $W-rW'\ge3P_i/4$
and $W''\ne0$ on $(0,R)$, and $c_*$ is independent of $i$.
\end{lemma}

\begin{proof}
By Lemma~\ref{lem:pendulum} the new slopes tend to zero at the
saddle, as do the old slopes $|h'|$ at the center. Strict
monotonicity gives $J=(0,R)$ on each branch. The other endpoint
$R$ is irrational by the choices in Lemma~\ref{lem:split-one},
at the boundary for rotations and at the elliptic center for
oscillations, where $R=\sqrt{\mu h''(0)}$.

Fix the primitive basis and a preliminary tube. With $P=P_i$,
\eqref{eq:branch-weight} gives
\[
 W-rW'=P+\sigma e,\qquad
 (r/W)'=(P+\sigma e)/W^2,\qquad W''=-\sigma e'(r)/r\ne0 .
\]
In one planar circuit the total variation of the lifted angle
$\theta$ is one on a rotating circle and at most two on an
oscillating circle.
Thus $|J_1|\le K$ with $K$ fixed by the preliminary tube, possibly
depending on $i$. By shrinking the tube and then choosing $\mu$ small
as in Lemma~\ref{lem:split-one}, we can make $|e|<P/4$ and all five
values of $R$ arbitrarily small. Require $RK<P/4$,
$4RK/P^2\le\delta_i$ and $R\le\delta_i$. The identities above give
$W\ge P/2$, Lipschitz extension to both ends and the asserted variation
bound. Since $P_i\to\infty$, we may take $c_*=\frac12\inf_i P_i>0$.
These choices leave all smallness and irrationality conditions
in \Prop{split-limit} available.
\end{proof}

\subsection{Averaging the boundary slopes}\label{subsec:slope-average}
The lattice count involves two rounding errors, one for each end
of a horizontal slice of $\Omega$. We control both by averaging
the slopes of the two boundary curves. Near the saddle, where the
curved boundary can be very flat, the parameter $a$ in
\eqref{eq:pendulum} lets us vary its slope without changing the
planar motion.

On each of the five branches in Figure~\ref{fig:split} the curved
boundary of $\Omega$ is
$(1/W(r),r/W(r))$, $0<r<R$. Its height increases from zero to
$Y=R/W(R)$ by \eqref{eq:small-variation}. At normalized height
$y=r/(YW(r))$ let $g(y)$ be the horizontal coordinate and
$\Phi(y)$ its derivative with respect to the actual height $Yy$.
With $P=P_i$ and $U=W-rW'=P+\sigma e$ we have
\[
 g(y)=1/W,\qquad \Phi(y)=-W'/U,\qquad
 g'(y)=Y\Phi(y),\qquad \Phi'(y)=-YW^3W''/U^3 .
\]
Here $W,U\asymp P$ uniformly. Since $RK<P/4$ and $\Phi$ is monotone,
$\|g'\|_\infty+\operatorname{Var}(g')\ll1/P$, using one-sided limits.

To measure how often a slope is close to a rational number, put
\[
 \mathfrak d(v)=\sum_{k\ge1}\frac{1}{k^2\|kv\|_{\R/\Z}^{1/3}} .
\]
Here $\|\cdot\|_{\R/\Z}$ is distance to $\Z$, and we allow
the value $+\infty$. On any interval of length $L$ the average
of $\mathfrak d$ is $O(1+L^{-1/3})$.
Indeed, the average of $\|kv\|_{\R/\Z}^{-1/3}$ is
$O(1+(kL)^{-1/3})$ by integration over full periods and a
remainder. The same average bound for $\mathfrak d$ holds up to
a constant after a monotone change of variable with bounded
ratio of maximum to minimum absolute derivative, with $L$ the
image length.

\begin{lemma}[Choice of splitting parameters]\label{lem:slope-average}
At operation $i$ one can arrange on all five branches
\begin{equation}\label{eq:slope-avoidance}
 R\left(\mathfrak d(1/R)+\int_0^1\mathfrak d(\Phi(y))\,\dd y\right)
 \le C_i .
\end{equation}
The constant depends only on the fixed data and preliminary tube.
All five slope intervals may be arbitrarily short.
\end{lemma}

\begin{proof}
Use $E_*=\rho^2$, a fixed cutoff profile in $x/\rho$ supported
in $h<\rho^2$ and equal to one near zero, and $\mu=\lambda^2$.
Average with normalized Lebesgue measure on
\[
 \rho_0<\rho<2\rho_0,\qquad
 \lambda_0<\lambda<2\lambda_0,\qquad 9/5<a<2 .
\]
Take $\rho_0$ small and then $\lambda_0$ sufficiently small
depending on $\rho_0$. We can meet all the open smallness
conditions, since the $C^m$ cost is $O_i(\lambda^2\rho^{-m})$
for each prescribed order. In particular $H_{xx}\asymp_i1$ and
$\chi=1$ on $\{h\le4\mu\}$. Constants below are independent
of both scales.

On old and rotating branches $R=|h'(x_\pm)|$ at $h(x_\pm)=\rho^2$,
so $R\asymp_i\rho$ and $|\partial_\rho(1/R)|\asymp_i\rho^{-2}$.
On the oscillating branch $R=\lambda\sqrt{h''(0)}$. Thus the
average of $\mathfrak d(1/R)$ is $O_i(1)$ in either case.

For the curved boundary $|\Phi|\ll_i1$ and
$|\Phi'|\asymp_i R|W''|$. On the old branches $|W''|=1/h''$.
On the new branches set $t=|e-e_+|$. For $t\ge\mu$ we have
$|W''|=\mathcal T^3/|\mathcal T'|\gg_i1$. Indeed, on rotations
$H_x^2\asymp_i t$ gives $\mathcal T\asymp_i t^{-1/2}$ and
$|\mathcal T'|\asymp_i t^{-3/2}$ by \eqref{eq:rotating-period}.
On oscillations \eqref{eq:pendulum-speeds} gives
$\mathcal T\gg_i\lambda^{-1}$ and $|\mathcal T'|\ll_i\lambda^{-3}$.
On all these portions changing variables from $y$ to $\Phi$ gives
$R\int\mathfrak d(\Phi(y))\,\dd y\ll_i1$.

It remains to treat $0<t<\mu$. Here $H<4\mu$, so $\chi=1$ and
\[
 h(x)=e-e_++\mu(1+\cos(2\pi\theta)).
\]
At fixed $e-e_+$ the circle and its planar flow are independent
of $a$. By strict monotonicity on each branch, the range of $r$
is fixed as $a$ varies, and fixing $r$ fixes both $J_1$ and
$e-e_+$. Here $r\ll_i\lambda$ by \eqref{eq:pendulum-speeds}
and $|H_x|\ll_i\lambda$.
Moreover $|J_1|\gg_i\lambda$. On a rotating graph $x$ has constant
sign, is $O_i(\lambda)$ and has magnitude $\gg_i\lambda$ for
$|\theta|<1/6$. Hence if $B_*=0$ the integral of $x$ suffices,
and otherwise $|J_1|\ge |B_*|/2$ for small $\lambda$.
On an oscillation $|J_1|$ is the area enclosed by the circle,
which contains a rectangle $|\theta|<1/6$, $|x|<c_i\lambda$
for some $c_i>0$.

Change variables back to $r$, using $R\,\dd y\ll_i\dd r$.
At fixed $(\rho,\lambda,r)$ we have $\partial_a e=\mu$, while
$J_1(r)$ is independent of $a$. Writing
$\widehat\Phi_a(r)=\Phi_a(y_a(r))=-J_1(r)/U_a(r)$, we obtain
\[
 \partial_a\widehat\Phi_a(r)=\sigma\mu J_1(r)/U_a(r)^2,\qquad
 |\partial_a\widehat\Phi_a(r)|\gg_i\lambda^3 .
\]
Since $U\asymp P$, the ratio of the supremum to the infimum of
the absolute derivative over $9/5<a<2$ is uniformly bounded.
The average of $\mathfrak d(\widehat\Phi_a(r))$ over $a$ is therefore
$O_i(\lambda^{-1})$. Integrating over the common $r$-interval
of length $O_i(\lambda)$ gives the desired bound by Tonelli's theorem.

Summing over the five branches and applying Markov's inequality
gives \eqref{eq:slope-avoidance} on a set of positive measure.
In particular all endpoints $R$ are irrational. The map from
$(a,\lambda)$ to the two lifted periods in
\eqref{eq:lifted-endpoints} has absolute Jacobian
$4d_i^2\lambda^3$, so the countably many polynomial exclusions
remove only a null set.
\end{proof}

For $\Omega_0$ extend
$W_0=A/2+B(r-r_*+\eps/2)^2/(2\eps)$ to the convex hull of
$J\cup\{0\}$. There $W_0''=B/\eps$ and
\[
 W_0-rW_0'=A/2+\tfrac B{2\eps}\big((r_*-\eps/2)^2-r^2\big)
 \ge\tfrac12\min(A,B).
\]
Reflect negative slopes, preserving parity. Add the two intervals
from zero when $0\in J$ and subtract the shorter from the longer
otherwise. The zero ray contributes at most $(1,0)$ among primitive
points. The two functions $1/|r_*\pm\eps/2|$ have nonzero
derivative wherever defined, so $\mathfrak d$ is finite at both
for almost every admissible $\eps$. The curved pieces satisfy
\eqref{eq:slope-avoidance} with fixed constants by the same
change of variable to $\Phi$, since $W_0''>0$.

\subsection{Counting primitive points}\label{subsec:primitive-points}
We need a sublinear error on each fixed branch and a bound
uniform over the branches created at all later steps.

\begin{lemma}[Lattice estimates]\label{lem:weighted-tori}
For each nonzero parity class $\kappa$, put
$E_\kappa(s)=F_\kappa(s)-2s^2|\Omega|/\pi^2$.
One can choose the splitting parameters so that
\begin{equation}\label{eq:uniform-lattice}
 E_\kappa(s)=o(s),\qquad
 |E_\kappa(s)|\le C\frac{s}{P_i}\min\{1,M\},\qquad M=sY,\quad Y=R/W(R).
\end{equation}
The first estimate holds as $s\to\infty$ on each fixed branch
and on $\Omega_0$. In the second estimate, a single constant $C$
works for all splitting branches and all $s>0$.
At each operation all five values of $Y$ may be made arbitrarily small.
\end{lemma}

\begin{proof}
Use the parameters of Lemma~\ref{lem:slope-average}. For the
initial pieces take $P=1$ and allow fixed constants.

\emph{Slicing.}
The slice of $s\Omega$ at $0<b\le M$ is $(b/R,sg(b/M)]$.
With $L(y)=g(y)-y/W(R)$ we have
$s^2|\Omega|=sM\int_0^1L\,\dd y\ll sM/P$, proving the bound for
$M<1$ since there are no points. Suppose $M\ge1$.
For $\kappa=(\alpha,\beta)\in\{0,1\}^2$ sum over $1\le b=2j+\beta\le M$,
writing $\sum'$ for this sum. Counting $q\equiv\alpha\bmod2$
gives the difference of the floors of
$u_b=(sg(b/M)-\alpha)/2$ and $v_b=(b/R-\alpha)/2$. With
$\mathcal R(s)=\sum'(\{v_b\}-\{u_b\})$ this gives
\begin{equation}\label{eq:lattice-slice}
 G_\kappa(s)=\tfrac14s^2|\Omega|-\frac{s}{4W(0)}\mathbf1_{\{\beta=0\}}
 +O\big(s/(MP)\big)+\mathcal R(s).
\end{equation}
Indeed, $\sum'(1-b/M)=M/4-\mathbf1_{\{\beta=0\}}/2+O(1/M)$.
The zero extension of $L(y)-g(0)(1-y)$ from $[0,1]$ is continuous
with derivative of variation $O(1/P)$. Its sum differs from $M/2$
times its integral by $O(1/(MP))$, since on each mesh interval the
integrated error of linear interpolation is bounded by the squared
mesh $4/M^2$ times the variation of the derivative there.

\emph{Rounding.}
For either $w_b=u_b$ or $w_b=v_b$ write
$S_k=\sum'\exp(2\pi i k w_b)$. The derivative of $kw_{2j+\beta}$
in $j$ is $k\Psi(y)$, where $y=(2j+\beta)/M$ and $\Psi$ is
$\Phi$ or $1/R$. Put $\Delta=M^{-3/4}/4$. By
\eqref{eq:slope-avoidance},
\[
 |\{y:\|k\Psi(y)\|_{\R/\Z}<\Delta\}|
 \le k^2\Delta^{1/3}\int_0^1\mathfrak d(\Psi(y))\,\dd y
 \ll_i k^2 M^{-1/4}/R .
\]
By monotonicity and bounded variation of $\Psi$ the exceptional
set and its complement have $O_i(k)$ components. For $\Psi=1/R$
the set is empty or all of $[0,1]$, and the same measure bound
applies. In either case there are $O_i(k^2M^{3/4}/R+k)$ exceptional
mesh points. On each complementary interval the phase derivative
lies in $[n+\Delta,n+1-\Delta]$ for some integer $n$.
The phase differences $d_j$ are its averages over successive
unit intervals, so they vary monotonically within the same bounds.
For $z_j=\exp(2\pi i k w_{2j+\beta})$ sum
$z_j=(z_j-z_{j+1})/(1-\exp(2\pi i d_j))$ by parts up to the last term.
The reciprocal has size and variation $O(1/\Delta)$ by the
cotangent formula. Thus
\[
 |S_k|\ll_i k^2 M^{3/4}/R+k/\Delta\ll_i k^2 M^{3/4}/R .
\]

With $Q=\floor*{M^{1/12}}$, the sum of the centered fractional
parts of either sequence is
$O(M/\sqrt Q+\sum_{k\le Q}|S_k|/k)$.
Indeed, average $\{w_b\pm t\}-1/2$ over $0\le t\le Q^{-1/2}$.
The plus average minus $1/(2\sqrt Q)$ and the minus average plus
$1/(2\sqrt Q)$ bound $\{w_b\}-1/2$ from below and above, even
at integers. The averages have zero mean and Fourier coefficients
$O(\min\{1/|k|,\sqrt Q/k^2\})$ by integration, so the absolute tail
contributes $O(M/\sqrt Q)$. Since $M^{3/4}Q^2\le M^{11/12}$,
combining this bound with the trivial estimate gives
\[
 |\mathcal R(s)|\ll\min\{M,(C_i/R)M^{23/24}\}.
\]
Here $C_i$ may be larger than in \eqref{eq:slope-avoidance}
but is still independent of both scales. Enlarge $C_i$ to cover all
five branches before choosing $\rho_0$ and $\lambda_0$, and shrink
those scales so that $C_iR\le1$ throughout the parameter box. Since
$PY\ll R$, the geometric mean of the two bounds gives
\[
 \frac P s|\mathcal R(s)|\ll\sqrt{C_iR}\,M^{-1/48}\ll M^{-1/48}.
\]
For the initial pieces only the fixed-constant estimate is needed.

\emph{Inversion.}
We separate the linear boundary term before applying M\"obius
inversion. With $s=z/Y$ define
\[
 H_\kappa(z)=\frac P s\left(G_\kappa(s)-\tfrac14s^2|\Omega|\right)
        +c_\kappa\mathbf1_{\{z\ge1\}},\qquad
 c_\kappa=\frac{P}{4W(0)}\mathbf1_{\{\beta=0\}} .
\]
By \eqref{eq:lattice-slice} and the empty slices for $z<1$,
$|H_\kappa(z)|\ll\min\{z,z^{-1/48}\}$. The constants are uniform on
splitting branches. On each fixed branch $H_\kappa$ has bounded variation
on compact subintervals of $(0,\infty)$, since the step function
$G_\kappa(z/Y)$ has only finitely many jumps there and the
remaining factors have bounded variation.

By \eqref{eq:weighted-tori}, with both sums over odd $m$,
\[
 \frac P s E_\kappa(s)=
 \sum_{m\ge1}\frac{\mu_{\rm M}(m)}m H_\kappa(M/m)
 -c_\kappa\sum_{m\le M}\frac{\mu_{\rm M}(m)}m .
\]
Write $A(v)=\sum_{m\le v,\ m\ {\rm odd}}\mu_{\rm M}(m)/m$.
Since the odd primes have divergent reciprocal sum, $A(v)\to0$
by \cite[Theorem~1.3 in the arXiv version]{Tao}. In the first sum
each block $2^j\le M/m<2^{j+1}$ contributes
$O(\min\{2^j,2^{-j/48}\})$ in absolute value, since $\sum 1/m$
on the block is bounded. This gives the uniform estimate in
\eqref{eq:uniform-lattice}, including the factor $M$ for $M<1$.
For a fixed branch and fixed $j$, partial summation bounds the
absolute value of the signed block by
\[
 2\sup_{v\ge M/2^{j+1}} |A(v)|\,
 \big(\|H_\kappa\|_\infty+\operatorname{Var} H_\kappa\big)
\]
with both terms in parentheses taken on $[2^j,2^{j+1}]$.
Only the supremum over $v$ depends on $M$, and it tends to zero.
Summability over $j$ gives $o(s)$.
\end{proof}

\subsection{Counting the centers}\label{subsec:leading}
Give each resonant torus the sign $\nu$ it would have in
\eqref{eq:primitive-torus}. This is the sign of $a_0'(s_0)$ since
$\sigma h''(0)=a_0'(s_0)/b_0(s_0)^2$. Retain the chart in which each
torus first appears until the torus is removed, shrinking it away from
intervening tubes. The sign is intrinsic: in the section $t=0$ of
\eqref{eq:primitive-torus}, the return germ is
$(x,\theta)\mapsto(x,\theta-\sigma h'(x))$, so with
$\omega=\dd x\wedge\dd\theta$ and $v=(u,w)$ its derivative $M$ on
the central torus satisfies
\[
 \omega\bigl(v,(M-I)v\bigr)=-\sigma h''(0)u^2.
\]
The sign of this nonzero semidefinite quadratic form is preserved
under symplectic conjugacy of transverse returns, so any two such
charts assign the same sign to the same resonance. Initially
$a_0'=-q\eps/B<0$. In the old tube coordinates a neighboring torus
has $a_0'=\sigma qh''$ for either winding in $\theta$. On a new
branch \eqref{eq:regular-branch} gives $a_0=\sigma(q-b\mathcal T)$
with $b>0$. Thus by Lemma~\ref{lem:pendulum} rotations keep the
parent sign and oscillations reverse it. In particular each branch
has constant sign, also on unchanged collars.

\emph{From all resonances to the centers.}
Fix $(d,\nu)$ and suppress these subscripts. Let $R_i(T)$ be
the total weight \eqref{eq:lift-weight} of the resonant tori
of this class present after operation $i$. In its tube let
$\Delta_i(T)$ be the weight on the three new branches minus
that on the two old branches. This leaves out exactly the center.
Thus $R_i-R_{i-1}$ equals $\Delta_i$ less the center weight
if the center belongs to the class. By the end of stage
$\lceil T\rceil$ no torus below the cutoff remains and all later
terms vanish by \eqref{eq:five-branches}. Telescoping gives
\begin{equation}\label{eq:tail}
 B_{d,\nu}(T):=\sum_{i:\,(d_i,\sigma_i)=(d,\nu)}w_T(P_i,d_i)
       =R_0(T)+\sum_{i\ge1}\Delta_i(T),
\end{equation}
even when successive tubes overlap.

By Lemma~\ref{lem:weighted-tori},
$R_0=\mathbf1_{\{\nu=-1\}}A_{0,d}T^2+o(T)$ and
$\Delta_i=\ell_{i,d,\nu}T^2+o_i(T)$. Each step involves at most
fifteen parity classes, so the uniform lattice bound and
\eqref{eq:five-branches} at $T/d$ give
\[
 |\Delta_i-\ell_{i,d,\nu}T^2|\le CT/P_i,\qquad
 \sum_\nu|\Delta_i(T)|\le 2\eta_i T^2/d^3 .
\]
Consequently,
\[
 A_{d,\nu}:=\mathbf1_{\{\nu=-1\}}A_{0,d}+\sum_i\ell_{i,d,\nu},
 \qquad \sum_\nu|\ell_{i,d,\nu}|\le2\eta_i/d^3,\qquad
 |A_d-A_{0,d}|\le2\zeta A_0/d^3.
\]
Since $|\Omega_0|\le2\eps/A^2$, choosing $\eps$ small gives
$A_1+A_2<\delta$.

Only one step at a time needs the uniform lattice bound.
Before operation $i$ choose a threshold $T_i$ so large that for
$T\ge T_i$ the absolute errors in $R_0$ and the first $i-1$
operations sum to at most $2^{-i}T$ in each class. This is
possible by the fixed-branch estimates, and we may take
$T_i\uparrow\infty$. Now impose $4\eta_i T_i\le2^{-i}$. For $T_i\le T<T_{i+1}$, the
fixed-branch bound on the first $i-1$ steps, the uniform bound on
step $i$ and the tail bound with $T<T_{i+1}\le T_j$ give
\[
 \frac{|B_{d,\nu}(T)-A_{d,\nu}T^2|}{T}
 \le 2^{-i}+\frac{C}{P_i}+4T\sum_{j>i}\eta_j
 \le 2^{1-i}+\frac{C}{P_i}\longrightarrow0
\]
as $i\to\infty$, since $P_i\to\infty$. Thus \eqref{eq:tail} yields
\begin{equation}\label{eq:common-coeff}
 B_{d,\nu}(T)=A_{d,\nu}T^2+o(T).
\end{equation}

\emph{Strict ratio and positivity.}
On each branch the sheet homomorphism
$H_1(\T^2;\Z)\to\Z/2$ is constant. A nonzero homomorphism gives
degrees $1,2,2$ on the three parity classes. By
\eqref{eq:weighted-tori} their equal densities and the weights
$2/d^3$ give a coefficient ratio of $4:1$ between degrees one
and two. Hence only branches with zero homomorphism contribute
to $A_{1,\nu}-4A_{2,\nu}$, and the absolute change in this
difference at step $i$ is at most $2\eta_i$.

Rotating branches inherit the parent homomorphism up to a change
of basis. On an oscillating branch the planar circle contracts
in the tube, so the homomorphism vanishes exactly when $d_i=1$.
Since $d_1=2$, after the preliminary splitting the coefficients
for sign $\nu$ are $(4c_\nu,c_\nu)$ with both $c_\nu>0$.
Indeed, the oscillating branch has positive area and sign $+1$,
while $c_{-1}\ge A_{0,2}-\eta_1/4>0$.
Choose the remaining bounds so that $S_*=\sum_{i>1}\eta_i$
satisfies $S_*<2c_\nu$ and
$2S_*<\delta(c_\nu-S_*/4)$ for both signs. Then
\[
 A_{1,\nu}\ge4c_\nu-2S_*>0,\qquad
 A_{2,\nu}\ge c_\nu-S_*/4>0,\qquad
 |A_{1,\nu}-4A_{2,\nu}|\le2S_*<\delta A_{2,\nu}.
\]

To make the last difference strictly positive, whenever $d_i=1$
let $b_i>0$ be the degree-one coefficient of its oscillating
branch and require $2\sum_{j>i}\eta_j<b_i/2$. It suffices to
impose $\eta_j\le2^{-j-3}b_i$ for each earlier such $i$ when
choosing $\eta_j$. All these conditions are upper bounds.

Fix $\nu$. By \eqref{eq:common-coeff} and $A_{1,-\nu}>0$ there
is a first center with $d_i=1$ and $\sigma_i=-\nu$. Until then
every branch of sign $\nu$ has nonzero sheet homomorphism.
At step $i$ the oscillating branch alone has sign $\nu$ among
the five branches, so the difference increases from zero to $b_i$.
Later steps change it by less than $b_i/2$, proving
$4<A_{1,\nu}/A_{2,\nu}<4+\delta$.

\subsection{Periods, indices and knot types}\label{subsec:pair-types}
\begin{proof}[Proof of \Thm{sharpness}]
Apply Lemma~\ref{lem:axes-transfer} to the limit of
\Prop{split-limit}. By \eqref{eq:split-union}, each nonaxial
antipodal class arises from one member of a split pair, with $2/d_i$
lifts (exchanged for $d_i=1$ and invariant for $d_i=2$), and the
covering differential conjugates each lifted return to the $d_i$th
power of the quotient return, preserving both types and
\eqref{eq:nd}. The endpoint exclusions guarantee algebraic
independence because each polynomial relation involves only finitely
many steps.

By \eqref{eq:lifted-endpoints}, $T_{\rm e}-T_+=-2d_i\sigma_i\mu_i$,
so $\nu=\sigma_i$. Fix $d,\nu$ and let $U(T)$ count either the
elliptic members of period at most $T$, the positive hyperbolic
members of period at most $T$, or the pairs with both periods at
most $T$ among the corresponding pairs upstairs. Since both period
shifts tend to zero, for each fixed $h>0$ and all sufficiently large
$T$ we have
\[
 B_{d,\nu}(T-h)-O_h(1)\le U(T)\le B_{d,\nu}(T+h)+O_h(1),
\]
whence \eqref{eq:common-coeff} yields
$\limsup_{T\to\infty}|U(T)-A_{d,\nu}T^2|/T\le 2A_{d,\nu}h$.
Letting $h\downarrow0$ proves the first estimate in
\eqref{eq:asymptotic}, and summing the individual orbit counts over
$\nu$ (restoring the two axial contributions only for
$(\sigma,d)=(E,2)$) proves the second.

On $I_i$ with its right endpoint removed, $D_{d_i}=2\sigma_i/d_i$
and the other difference vanishes, while both vanish elsewhere.
Disjointness and recurrence of both signs in each degree therefore
imply \eqref{eq:signed-limits}, and since each interval has length
$2d_i\mu_i$, its contribution to \eqref{eq:pair-error} is less than
$\delta\delta_i$ by construction.

\emph{Pairing by transverse knot type.}
The $t$-circles at $x=0$, $0\le\theta\le1/2$ in \eqref{eq:pendulum}
form an annulus joining the new orbits.
On this annulus $\alpha(\partial_t)>2c$ before splitting, so
$\widetilde\alpha(\partial_t)>c$ afterwards since $3\mu_i<c$.
Choose each ball $\mathcal B_j$ in \Prop{split-limit}, including
$\mathcal B_0$, to preserve positive transversality on all such
annuli constructed through stage $j$. This is an open condition
on finitely many compact annuli. The tubes at each stage are
disjoint, and the limit belongs to every ball.

The preimage of each annulus consists of $2/d_i$ annuli covering
it with degree $d_i$. Their circle foliations pair the lifts equivariantly by
transverse isotopies preserved under strict transfer and radial
projection, so each pair shares the same oriented knot type, genus
and self-linking number. Restricting the nonaxial counts to any set
of transverse knot types therefore keeps or discards whole pairs.
Since $T$ belongs to at most one interval $I_i$, the restricted
discrepancies have absolute values at most $|D_d(T)|$ in degree $d$
and $|D(T)|$ in total.

\emph{The index difference.}
Write $L=\lk(K_{\rm e},K_+)$,
$s=\operatorname{sl}(K_{\rm e})=\operatorname{sl}(K_+)$ and
$\vartheta_i=d_i\sqrt{\mu_i h''(0)}\in(0,1)$. Project
$(\partial_x,\partial_\theta)$ along the flow to the contact
planes at both ends of the lifted annulus. By
\eqref{eq:pendulum-field} this gives a symplectic frame.
Its linking is $L$ at each end, since an inward push along
the annulus is isotopic to the opposite end in the complement
of the core. Reversing the push direction at one end changes the
frame by a constant half-turn.

In this frame the transverse path is the constant-coefficient
flow in Lemma~\ref{lem:split-one} over $d_i$ circuits. Changing
time adds only a flow component to the variation. The saddle
path fixes a ray, while a positive diagonal change of basis
reduces the elliptic path to rotation through
$-\sigma_i\vartheta_i$ turns. The later splittings preserve
these paths and strict transfer transports the frames.
The annulus frame winds $L-s$ times relative to the global frame
\eqref{eq:frame}. The global translation numbers are therefore
$L-s$ and $L-s-\sigma_i\vartheta_i$, respectively, so
Lemma~\ref{lem:parity} gives
\begin{equation}\label{eq:pair-cz}
 \CZ(K_+)=2(L-s),\qquad \CZ(K_{\rm e})=2(L-s)-\sigma_i ,
\end{equation}
yielding the claimed index difference.

\emph{Torus knots.}
Every initial torus with $dP\le T-1$ has been removed by stage
$\lceil T\rceil$. Those first removed as noncentral tori have
total weight at most $2\zeta A_0 T^2/d^3$ in degree $d$ by
\eqref{eq:five-branches}. Since $A_{0,d}>2\zeta A_0/d^3$, at
least a constant times $T^2$ initial tori of each degree are
centers at first removal. Both lifted members then have period
at most $T$ by \eqref{eq:lifted-endpoints}.

For an initial slope $b/q$, \Subsec{quotient-map} gives the windings upstairs
$(m,n)=(dq/2,d(q+2b)/2)$. These are coprime because $(q,b)$ is
primitive with $d=1$ for even $q$ and $d=2$ otherwise. Taking
$\eps<A/B$ keeps $n/m=1+2b/q$ in a compact subinterval of
$(0,\infty)$, so apart from finitely many slopes we have $m,n>1$,
giving the positive torus knot $T(m,n)$ on the original coordinate
torus. The final identification on the radial sphere is isotopic to
the identity by Lemmas~\ref{lem:strict-radial}
and~\ref{lem:axes-transfer} (the normalized positive diagonal map
also deforms to the identity). For such a knot $K$,
\[
 \frac{\Delta_K(t)}{1-t}=\frac{1-t^{mn}}{(1-t^m)(1-t^n)}
\]
by multiplying the symmetric Laurent polynomial in
\cite[Example~2.4.2]{OSS} by $t^{(m-1)(n-1)/2}$ so that
$\Delta_K(0)=1$. By uniqueness of the exponents
in products of $1-t^k$ (as in \Subsec{alex}), the two negative
exponents recover $\{m,n\}$. Each ordering determines the
slope, so at most two initial tori of a given degree yield the
same knot type. This proves the lower bound, and \eqref{eq:asymptotic}
gives the upper bound.
\end{proof}

For the graphs just constructed the total count is quadratic
and $M_k=0$ at every level. Thus \eqref{eq:eventual} gives
$E_k=P_k$ for all sufficiently large $k$ for each fixed core.
We now locate the level at which changing the core within a pair
changes the signed count.

\begin{corollary}[The paired orbits in \Thm{sharpness}]\label{cor:torus}
\corbookmark{The paired orbits in Theorem E}
For each pair of \Thm{sharpness} put $L=\lk(K_{\rm e},K_+)$ and
write $B_k(K)=E_k-P_k$ for the signed count relative to $K$.
Then $r_{K_+}=L$, the rotation $r_{K_{\rm e}}$ lies strictly
between $L$ and $L+\sgn(T_{\rm e}-T_+)$, and
\[
 B_k(K_+)-B_k(K_{\rm e})=2\mathbf1_{\{k=L\}}\qquad(k\ge1).
\]
For each lifting degree we can select pairs with both periods
at most $T$ realizing $\Theta(T^2)$ distinct nontrivial positive
torus knot types $T(m,n)$ such that
\begin{equation}\label{eq:torus-levels}
 B_k(K)=\mathbf1_{\{k=m\}}+\mathbf1_{\{k=n\}}
                  \ \pm\ \mathbf1_{\{k=mn\}}\qquad(k\ge1),
\end{equation}
with the minus sign for $K_{\rm e}$ and the plus sign for $K_+$.
Their indices are $2(m+n)+1$ and $2(m+n)$, respectively.
\end{corollary}
\begin{proof}
The frame calculation for \eqref{eq:pair-cz} gives
$r_{K_+}=L$ and $r_{K_{\rm e}}=L-\sigma_i\vartheta_i$.
The two cores have the same Alexander polynomial. Since
$\Hm=0$, uniqueness of the exponents in \eqref{eq:alex} makes
$-B_k(K)+s_k$ the same for both cores. Their boundary corrections
in \eqref{eq:link-general} are $2\mathbf1_{\{k=L\}}$ for $K_+$
and zero for $K_{\rm e}$, giving the difference.

Take the pairs on the initial tori selected above. Their two
parallel $(m,n)$ curves have linking number $mn$. Indeed, pushing
them to opposite sides of the torus makes them homologous in
the two solid tori to $m$ and $n$ times the respective axes,
which link once positively. Now the displayed Alexander formula
gives \eqref{eq:torus-levels}. Finally
$s=2g_K-1=\deg\Delta_K-1=mn-m-n$ and $\sigma_i=-1$ give the
indices by \eqref{eq:pair-cz}.
\end{proof}


\bookmarksetup{startatroot}
\section*{Index of notation}
\label{index:notation}
\begingroup
\footnotesize
\renewcommand{\arraystretch}{0.88}
\begin{center}
\begin{tabular*}{\linewidth}{@{\extracolsep{\fill}}llr@{}}
\toprule
Symbol & Meaning & Section \\
\midrule
$\orbits,\period{\gamma},\returnmatrix{\gamma}$ & Simple orbits, least period, transverse return & \ref{subsec:classification}\\
$E,\Hp,\Hm$ & Elliptic, positive and negative hyperbolic counts & \ref{subsec:classification}\\
$\poscount,\othercount,\Ntot$ & Counts by index sign (negative, positive) and total & \ref{subsec:growth}\\
$\Dy U,Z,X_w,Y_w$ & Dyadic sum, corrected count and weighted counts & \ref{subsec:growth}\\
$N_{\sigma,d},D_d(T)$ & Counts by type and lifting degree, corrected difference & \ref{subsec:sharp-intro}\\
$E_k,P_k,M_k$ & Counts at linking number $k$ with a fixed simple orbit $K$ & \ref{subsec:linking}\\
$r_K,s_k,A_K$ & Zero-linking rotation, stable cycles and homology action & \ref{subsec:linking}\\
$\Delta_K,c_k(A_K)$ & Alexander polynomial and normalized M\"obius transform & \ref{subsec:linking}, \ref{subsec:alex}\\
$h(K)$ & Minimum entropy in the free isotopy class of the monodromy & \ref{subsec:alex-intro}, \ref{subsec:alex-pieces}\\
$I_{K,Q},\mathcal R_k^\pm$ & Rotation interval and linking ratios by index sign & \ref{subsec:linking}, \ref{subsec:link-disk}\\
$\Delta_L$ & Multivariable Alexander polynomial & \ref{subsec:multi}\\
$\bar e_n,\bar p_n,\bar h_n$ & Quotient counts by least cycle length & \ref{subsec:linking}\\
$\alpha,\xi,\mathfrak t_r$ & Radial pullback, contact planes and global frame & \ref{subsec:radial}\\
$\goodpos(T),\goodother(T)$ & Good covers of even and odd Conley--Zehnder index & \ref{subsec:three-counts}\\
\midrule
$D,Q,M_Q$ & Action bound, short link and real blow-up & \ref{subsec:limits}\\
$C_\nu,C,C'$ & Positive currents, limit and nonvertical part & \ref{subsec:limits}\\
$S,f,\tau,\taumin,\taumax$ & Fiber, first return, return time and its bounds & \ref{subsec:return}\\
$S_A,f_A,h$ & Blow-up at marked points, induced map and power & \ref{subsec:marking}\\
$e_n,p_n,h_n,o_n,s_n$ & Interior cycles by type, positive-index cycles and boundary cycles & \ref{subsec:surface-indices}\\
$\kappa_{\rm ell},\CH^s(V),i_V(s,t)$ & Ellipsoid ratio, filtered homology and structure map & \ref{sec:action}, \ref{subsec:filtered}\\
$\mathsf X,\mathsf Y,\mathsf H$ & Cumulative counts by least cycle length & \ref{subsec:equal}\\
$B_n,P_n^*$ & Divisor-summed cycle counts for a prescribed core & \ref{subsec:alex}, \ref{subsec:alex-pieces}\\
\midrule
$\mathcal T(e),r,W(r)$ & Planar period, slope and mean Reeb time per turn & \ref{subsec:pendulum}\\
$u,v,x$ & Quotient angles and action coordinate & \ref{subsec:quotient-map}\\
$e(m),\tau_m$ & Oscillation level and common period in the quotient & \ref{subsec:three-phases}\\
$d,w_T,\kappa$ & Lifting degree, weight and winding class modulo two & \ref{subsec:model}\\
$P_i,d_i,I_i$ & Center period, lifting degree and lifted period interval & \ref{subsec:ledger}\\
$B_{d,\nu},C_{d,\nu},A_{d,\nu}$ & Weighted center count, pair count and leading coefficient & \ref{subsec:leading}\\
\bottomrule
\end{tabular*}
\end{center}
\endgroup

\bookmarksetup{startatroot}
\subsection*{Declaration on the use of generative AI}
The authors formulated the problems, developed the main ideas,
and directed the research. Under their guidance, generative AI
tools were used to explore proof strategies, assist in developing
mathematical arguments, check technical details, and prepare the
manuscript.

The authors are currently conducting an independent, line-by-line
verification of the mathematical arguments. Comments and corrections
are welcome.

\begingroup
\raggedright
\renewcommand{\bibliofont}{\footnotesize\linespread{0.98}\selectfont\interlinepenalty=10000}

\bookmarksetup{startatroot}

\endgroup
\end{document}